\documentclass[11pt]{article}
\usepackage[T1]{fontenc}
\usepackage{lmodern}
\usepackage[a4paper,margin=27mm]{geometry}
\usepackage{amsmath,amssymb,amsthm,mathtools,bm}
\usepackage{enumitem,microtype,booktabs,array,multirow}
\usepackage{placeins,float}
\usepackage{tikz}
\usetikzlibrary{arrows.meta}
\usepackage[numbers,sort&compress]{natbib}
\usepackage{hyperref}
\definecolor{ConceptRed}{HTML}{1E5085}
\definecolor{ReferenceGreen}{HTML}{1E5085}
\definecolor{EquationBlue}{HTML}{1E5085}
\definecolor{CitationGreen}{HTML}{08765F}
\hypersetup{colorlinks=true,linkcolor=ReferenceGreen,citecolor=CitationGreen,urlcolor=black}
\newcommand{\concepttag}[1]{\tag*{(#1)}}
\DeclareRobustCommand{\conceptref}[1]{\textup{\hyperref[#1]{\textcolor{ConceptRed}{\ref*{#1}}}}}
\renewcommand{\eqref}[1]{\textup{\hyperref[#1]{\textcolor{EquationBlue}{(\ref*{#1})}}}}
\newcommand{\keyestimate}[1]{%
  \begingroup
  \setlength{\fboxrule}{0.45pt}%
  \setlength{\fboxsep}{5.35pt}%
  \fcolorbox{EquationBlue!58}{EquationBlue!3}{\quad$\displaystyle #1$\quad}%
  \endgroup}
\newcommand{\lyapunovbox}[1]{%
  \tikz[baseline=(f.base)]{%
    \node[inner xsep=15pt,inner ysep=5.8pt,outer sep=0pt,
          fill=EquationBlue!5] (f) {$\displaystyle #1$};
    \draw[EquationBlue!80,line width=1.4pt] (f.south west)--(f.north west);}}
\newcommand{\doi}[1]{doi: \href{https://doi.org/#1}{\begingroup\urlstyle{rm}\nolinkurl{#1}\endgroup}}
\numberwithin{equation}{section}
\newtheorem{theorem}{Theorem}[section]
\newtheorem{lemma}[theorem]{Lemma}
\newtheorem{proposition}[theorem]{Proposition}
\newtheorem{corollary}[theorem]{Corollary}
\theoremstyle{definition}
\newtheorem{definition}[theorem]{Definition}
\newtheorem{assumption}[theorem]{Assumption}
\newtheorem{example}{Example}[section]
\theoremstyle{remark}
\newtheorem{remark}[theorem]{Remark}
\newtheorem*{remark*}{Remark}
\newcommand{\R}{\mathbb R}
\newcommand{\B}{\mathbb B}
\newcommand{\ip}[2]{\langle #1,#2\rangle}
\newcommand{\norm}[1]{\lVert #1\rVert}
\DeclareMathOperator{\dom}{dom}
\DeclareMathOperator{\epi}{epi}
\DeclareMathOperator{\gph}{gph}
\DeclareMathOperator{\conv}{conv}
\DeclareMathOperator{\dist}{dist}
\DeclareMathOperator{\ran}{ran}
\DeclareMathOperator{\parr}{par}
\DeclareMathOperator{\lin}{lin}
\DeclareMathOperator{\prox}{prox}
\DeclareMathOperator{\Proj}{Proj}
\DeclareMathOperator*{\argmin}{arg\,min}

\DeclareMathOperator{\St}{St}
\DeclareMathOperator{\Sym}{Sym}
\setlist[enumerate]{leftmargin=*,itemsep=3pt}
\allowdisplaybreaks[2]
\title{\fontsize{16}{19}\selectfont Fixed-Parameter ADMM for Nonconvex Nonsmooth Optimization}
\author{%
  Han Lin\thanks{School of Mathematical Sciences, University of Science and Technology of China (\texttt{hlin21@mail.ustc.edu.cn}, \texttt{yangjiale@mail.ustc.edu.cn}, \texttt{shxchen@ustc.edu.cn}).}%
  \and
  Jiale Yang\footnotemark[1]%
  \and
  Shixiang Chen\footnotemark[1]%
  \and
  Shiqian Ma\thanks{Department of Applied Mathematics and Statistics, Johns Hopkins University (\texttt{sqma@jhu.edu}).}%
}
\date{}
\hypersetup{pdftitle={Fixed-Parameter ADMM for Nonconvex Nonsmooth Optimization},pdfauthor={Han Lin, Jiale Yang, Shixiang Chen, Shiqian Ma}}
\begin{document}
\maketitle
\begin{abstract}
\looseness=-1
We establish convergence guarantees for fixed-penalty alternating direction
methods of multipliers (ADMM) in nonconvex nonsmooth composite optimization.
Our main sufficient condition is graph subtransversality (ST) at
Karush--Kuhn--Tucker (KKT) graph points, a local error bound that allows
nonunique multipliers. Combining ST with a residual-augmented Lyapunov
function and weighted summation by parts, we control cumulative dual ascent
despite the nonsmoothness of both blocks. For two ADMM splittings, covering
exact and single-step gradient updates, we establish KKT stationarity of
every cluster point and an $\mathcal O(\epsilon^{-2})$ iteration complexity
for sufficiently large fixed penalties. The Kurdyka--{\L}ojasiewicz property
of the original objective at a single primal cluster point further yields
whole-sequence convergence and explicit rates. Finally, we show that relaxing
(ST) to H\"older subtransversality of any order $\alpha\in(0,1)$ can lead to
nonconvergence even for exact ADMM.
\end{abstract}
\par
\section{Introduction}\label{sec:intro}
We study the alternating direction method of multipliers (ADMM) with a fixed
penalty parameter for the constrained composite optimization problem
\begin{equation}\label{eq:composite-model}
\min_{x\in\R^n}\ \varphi(x):=f(x)+h(Ax)+\delta_{\mathcal C}(x),
\end{equation}
where $\delta_{\mathcal C}$ is the indicator function of $\mathcal C$.
The set $\mathcal C\subset\R^n$ is nonempty, closed, and uniformly prox-regular
(possibly nonconvex), $A:\R^n\to\R^m$ is linear, $f:\R^n\to\R$ has a globally
$L_f$-Lipschitz continuous gradient, and $h:\R^m\to\R$ is finite, globally
$L_h$-Lipschitz, and uniformly prox-regular. It is also assumed that
$\varphi$ has bounded sublevel sets. We consider two
splitting strategies for~\eqref{eq:composite-model}. The \emph{partial
splitting} separates the nonsmooth term $h$ via $z=Ax$ while retaining the
constraint $x\in\mathcal C$ in the first block; the \emph{full splitting}
further separates the constraint by introducing a copy variable $y=x$, leaving
only the smooth function $f$ in the first block (see~\conceptref{eq:partial-splitting}
and~\conceptref{eq:full-splitting} in Section~\ref{sec:first-order}). Both
splittings fit the two-block template
\begin{equation}\label{eq:constrained-intro}
\min_{x,z}\ \mathcal F(x)+\mathcal H(z)
\qquad\text{s.t.}\quad \mathcal Bx-z=0,
\end{equation}
with proper lower semicontinuous functions $\mathcal F,\mathcal H$ and a linear
map $\mathcal B$.\par
A central difficulty in analyzing fixed-parameter ADMM
on~\eqref{eq:constrained-intro} is that each multiplier update
$\lambda^k=\lambda^{k-1}+\rho r^k$ (with feasibility residual
$r^k=\mathcal Bx^k-z^k$) increases the augmented Lagrangian by
$\ip{\lambda^k-\lambda^{k-1}}{r^k}=\rho\norm{r^k}^2$. When $\mathcal H$ is smooth, \citet{WangYinZeng2019}
and \citet{ZhangMaZhang2020} control multiplier increments through the
Lipschitz continuity of the gradient with respect to the last
block. In both splittings of~\eqref{eq:composite-model},
however, $\mathcal H$ can be nonsmooth; its optimality condition then gives only
a subgradient inclusion, which need not yield a bound on multiplier increments
in terms of primal steps. On manifolds {(see
\citet{ChenMaSoZhang2024} for a survey of nonsmooth manifold optimization and
related algorithms)}, recent methods address this obstacle in
three ways: \citet{LiMaSrivastava2025} apply Moreau smoothing to the second
block with Riemannian gradient steps, attaining $\mathcal O(\epsilon^{-4})$
complexity with accuracy-dependent smoothing and penalty parameters;
\citet{DengJinHuWang2025} employ an increasing penalty and a separate dual step
size to reach an $\epsilon$-approximate Karush--Kuhn--Tucker (KKT) point in
$\mathcal O(\epsilon^{-3})$ iterations; and \citet{SiDengHuang2026} establish
an $\mathcal O(\epsilon^{-2})$ bound for a split Riemannian method under a
normal compatibility condition using a tangent-space predictor
in the multiplier update. We ask when fixed-parameter two-block ADMM with the standard
multiplier update guarantees KKT cluster-point convergence and
$\mathcal O(\epsilon^{-2})$ complexity despite a nonsmooth second block
$\mathcal H$.\par
\begin{example}[Row-sparse dimension reduction and PCA]\label{ex:intro-manifold}
The coordinate-independent sparse sufficient dimension reduction model of
\citet{ChenZouCook2010} solves
\[
\min_{X\in\R^{n\times r}}\quad
-\tfrac12\operatorname{tr}(X^\top S X)
+\sum_{i=1}^n\omega_i\norm{X_{i:}}_2
\qquad\text{s.t.}\quad X^\top \Theta X=I_r,
\]
with symmetric $S\in\R^{n\times n}$, symmetric positive definite
$\Theta\in\R^{n\times n}$ ($\Theta\succ 0$), $1\le r<n$, weights $\omega_i>0$, and the
generalized Stiefel manifold
$\mathcal C=\St_{\Theta}(n,r):=\{X\in\R^{n\times r}:X^\top \Theta X=I_r\}$.
Following the splitting orthogonality constraints (SOC) method
of \citet{LaiOsher2014} and the two-copy construction of
\citet{OzolinsLaiCaflischOsher2013}, taking $x=P$, $z=(X,Q)$,
$\mathcal BP=(P,P)$, and
$\mathcal H(X,Q)=\delta_{\mathcal C}(X)+\sum_{i=1}^n\omega_i\norm{Q_{i:}}_2$
places both nonsmooth terms in $\mathcal H$. The same problem also admits a
manifold ADMM (MADMM) splitting~\citep{KovnatskyGlashoffBronstein2016}, which
keeps the constraint in the first block. The original SOC and MADMM papers do not prove convergence of these methods.
\end{example}
\begin{example}[Facility location with forbidden regions]\label{ex:intro-weber}
Following \citet[Section~4.1]{OguzEtAl2016}, we consider
the single-facility Weber problem with circular forbidden regions
\[
\min_{x\in\mathcal C}\ \sum_{j=1}^{N_{\mathrm{site}}}\omega_j\norm{x-a_j}_2,
\qquad
\mathcal C=\mathcal Q_0\setminus\bigcup_{\ell=1}^{s}\B_{r_\ell}(c_\ell),
\]
where $\mathcal Q_0$ is a closed rectangle, the closed disks
$\overline\B_{r_\ell}(c_\ell)$ ($r_\ell>0$) are pairwise disjoint inside
$\operatorname{int}\mathcal Q_0$, and the sites $a_j$ ($\omega_j>0$) are distinct
(Section~\ref{sec:app-weber}). Setting $\mathcal F=\delta_{\mathcal C}$,
$\mathcal Bx=(x,\ldots,x)$, and
$\mathcal H(z)=\sum_{j=1}^{N_{\mathrm{site}}}\omega_j\norm{z_j-a_j}_2$ casts this
as~\eqref{eq:constrained-intro}. To our knowledge, no prior
work has established convergence of fixed-parameter ADMM for this splitting.
\end{example}
\begin{example}[Dual principal component pursuit on the sphere]\label{ex:intro-dpcp}
The dual principal component pursuit (DPCP) model for robust
subspace recovery~\citep[eq.~(9)]{TsakirisVidal2018} solves
\[
\min_{x\in\mathbb S^{n-1}}\ \norm{Ax}_1,
\]
where the rows of $A\in\R^{m\times n}$ are data vectors,
$\mathcal C=\mathbb S^{n-1}$, $f=0$, and $h(z)=\norm{z}_1$. Both splittings
cast this model as~\eqref{eq:constrained-intro}; here $A$ can be arbitrary, and
KKT multipliers may be non-unique even when $A$ has full column rank
(Section~\ref{sec:app-dpcp}).
\end{example}
Even when ADMM multipliers stay uniformly bounded, bounded multipliers can
oscillate across active faces of $\mathcal C$ and $h$, so boundedness alone
cannot prevent persistent dual ascent. This raises a direct geometric question:
given a primal--dual tuple $(x,n,z,\lambda)$ satisfying the separate first-order
inclusions $n\in N_{\mathcal C}(x)$ and $\lambda\in\partial h(z)$ near a KKT
graph point, can we perturb all four components jointly onto the coupling
subspace $Ax=z$ while preserving both inclusions, at a distance proportional to
the feasibility residual $\norm{Ax-z}$? Writing
$\Gamma:=\{(x,n,z,\lambda):n\in N_{\mathcal C}(x),\ \lambda\in\partial h(z)\}$
and $\mathcal E:=\{(x,n,z,\lambda):Ax=z\}$, this property is precisely local
\emph{subtransversality}~\citep{DrusvyatskiyIoffeLewis2015,KrugerLukeThao2017} of $\{\Gamma,\mathcal E\}$ at each
KKT graph point $\bar p=(\bar x,\bar n,A\bar x,\bar\lambda)\in\Gamma\cap\mathcal E$
satisfying $\nabla f(\bar x)+\bar n+A^*\bar\lambda=0$:
there exist $\kappa,\delta>0$ such that
\begin{equation}\concepttag{ST}\label{eq:eb}
\dist(p,\Gamma\cap\mathcal E)\le\kappa\norm{Ax-z}
\quad\text{for all }p=(x,n,z,\lambda)\in\Gamma\text{ with }\norm{p-\bar p}<\delta.
\end{equation}%
Thus~\conceptref{eq:eb} allows joint primal--dual correction even with nonunique KKT multipliers.\par
\begin{table}[t]
\centering
\footnotesize
\setlength{\tabcolsep}{0pt}
\renewcommand{\arraystretch}{1.2}
\caption{Two fixed-parameter ADMM splittings for~\eqref{eq:composite-model}.
For initialization, see Theorem~\ref{thm:main-admm}.}
\label{tab:main-results}
\begin{tabular*}{\textwidth}{@{\extracolsep{\fill}}llll@{}}
\toprule
\textbf{Splitting} & \textbf{$x$-update} & \textbf{Map $A$} & \textbf{Fixed parameter} \\
\midrule
Partial splitting
  & Projected or retraction gradient
  & Any linear map
  & $\rho\ge\rho_*$ \\
(MADMM)
  & Stationary (nonincreasing)
  & Full column rank
  & (Thm.~\ref{thm:main-admm}\textup{(a)}) \\
\midrule
Full splitting
  & Euclidean gradient step
  & Any linear map
  & $\rho\ge\rho_*$ \\
(SOC)
  & Exact / stationary
  & Any linear map
  & (Thm.~\ref{thm:main-admm}\textup{(b)}) \\
\bottomrule
\end{tabular*}
\end{table}\par
Our convergence analysis rests on two complementary mechanisms. First, we bound the
multipliers as long as the iterates ($x^k$ in the partial splitting and $y^k$
in the full splitting) remain in a fixed sublevel set of $\varphi$.
{Second, \emph{graph subtransversality}~\conceptref{eq:eb} controls dual
ascent whenever $\rho\norm{\mathcal Bx^k-z^{k-1}}$ is small. Combined with
uniform multiplier boundedness, weighted \emph{summation by parts} extends this local
estimate to bound cumulative dual ascent.}
The resulting Lyapunov estimate prevents the iterates from leaving
the sublevel set and yields
bounded trajectories, square-summable increments and
residuals, KKT stationarity of every cluster point, and an
$\mathcal O(\epsilon^{-2})$ best-iterate splitting KKT complexity for both
splittings (Table~\ref{tab:main-results}).
{Moreover, if the original
objective $\varphi$ satisfies the
Kurdyka--{\L}ojasiewicz~\conceptref{eq:kl-half} property with exponent $\theta\in[0,1)$ at a
primal cluster point, we obtain whole-sequence convergence and explicit rates
for the iterates and KKT residuals under the same penalty threshold.}\par
\looseness=-1 Beyond the convergence theorem, we provide verifiable criteria
for~\conceptref{eq:eb} by linking lifted constraint nondegeneracy~{\conceptref{eq:cnd}}
and graph metric regularity~{\conceptref{eq:mr}} under $C^{1,1}$ cone
reducibility~{\citep[cf.][]{BonnansShapiro2000}}. We validate the framework on
Examples~\ref{ex:intro-manifold}--\ref{ex:intro-dpcp} {and give three counterexamples.
As Figure~\ref{fig:regularity-inclusions} shows,~\conceptref{eq:eb} is strictly weaker
than~\conceptref{eq:mr}, yet the exponent $1$ in~\conceptref{eq:eb} is sharp. Even}
H\"older subtransversality~{\conceptref{eq:holder-st}} of every order $0<\alpha<1$
at all KKT graph points cannot guarantee asymptotic feasibility of exact partial-splitting ADMM from a fixed feasible start with zero multiplier.\par
\begingroup
\setlength{\intextsep}{5pt}
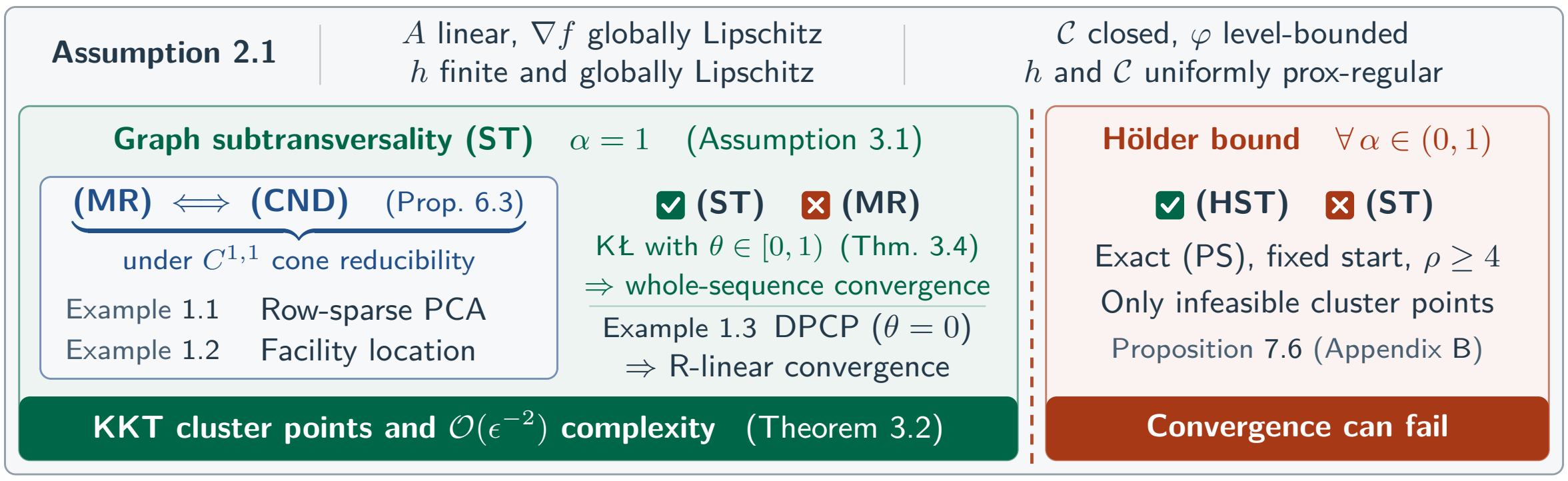
\begin{figure}[H]
\centering
\begin{tikzpicture}[x=1pt,y=1pt,inner sep=0pt,outer sep=0pt,
  every node/.style={font=\footnotesize\sffamily,text=bodyInk},
  box/.style={rounded corners=3pt,line width=.55pt},
  head/.style={font=\footnotesize\sffamily\bfseries},
  detail/.style={font=\scriptsize\sffamily},
  start/.style={anchor=west},
  yes/.pic={\fill[stInk,rounded corners=1.4pt] (-4,-4) rectangle (4,4);
    \draw[white,line width=1.1pt,line cap=round,line join=round]
    (-2.1,.05)--(-.55,-1.65)--(2.2,1.8);},
  no/.pic={\fill[hoInk,rounded corners=1.4pt] (-4,-4) rectangle (4,4);
    \draw[white,line width=1.05pt,line cap=round]
    (-1.8,-1.8)--(1.8,1.8) (-1.8,1.8)--(1.8,-1.8);}]
\definecolor{bodyInk}{HTML}{233848}
\definecolor{mrInk}{HTML}{204F89}
\definecolor{stInk}{HTML}{006648}
\definecolor{hoInk}{HTML}{A73916}
\definecolor{faintInk}{HTML}{496073}
\colorlet{ReferenceGreen}{bodyInk}
\colorlet{ConceptRed}{bodyInk}
\path[box,fill=bodyInk!4,draw=bodyInk!48] (0,0) rectangle (440,132);
\node[head] at (45,118.5) {Assumption~\ref{ass:standing}};
\draw[bodyInk!30] (89,110)--(89,127) (254,110)--(254,127);
\node at (171.5,124) {$A$ linear, $\nabla f$ globally Lipschitz};
\node at (171.5,113) {$h$ finite and globally Lipschitz};
\node at (347,124) {$\mathcal C$ closed, $\varphi$ level-bounded};
\node at (347,113) {$h$ and $\mathcal C$ uniformly prox-regular};
\path[box,draw=stInk!60,fill=stInk!7] (4,4) rectangle (286,104);
\path[box,draw=hoInk!65,fill=hoInk!6] (294,4) rectangle (436,104);
\draw[hoInk!90,line width=.9pt,dash pattern=on 3pt off 2.4pt] (290,3)--(290,105);
\path[box,fill=stInk] (4,4) rectangle (286,22);
\path[box,fill=hoInk] (294,4) rectangle (436,22);
\begin{scope}
\colorlet{ReferenceGreen}{white}
\node[head,text=white] at (145,13) {KKT cluster points and $\mathcal O(\epsilon^{-2})$ complexity \enspace\mdseries (Theorem~\ref{thm:main-admm})};
\node[head,text=white] at (365,13) {Convergence can fail};
\end{scope}
\begin{scope}
\colorlet{ConceptRed}{stInk}
\colorlet{ReferenceGreen}{stInk}
\node[head,text=stInk] at (145,94) {Graph subtransversality~\conceptref{eq:eb}\quad $\alpha=1$\quad\mdseries (Assumption~\ref{ass:eb})};
\end{scope}
\node[head,text=hoInk] at (365,94) {H\"older bound\quad $\forall\,\alpha\in(0,1)$};
\path[box,draw=mrInk!62,fill=mrInk!4] (10,27) rectangle (156,84);
\begin{scope}
\colorlet{ConceptRed}{mrInk}
\colorlet{ReferenceGreen}{mrInk}
\node[head,text=mrInk] at (83,68.2) {$\underbrace{\text{\conceptref{eq:mr}}\;\Longleftrightarrow\;\text{\conceptref{eq:cnd}}\quad\text{\scriptsize\mdseries(Prop.~\ref{prop:cone-equivalence})}}_{\text{\scriptsize\mdseries\hyperref[sec:cone-reducibility]{under $C^{1,1}$ cone reducibility}}}$};
\end{scope}
\node[start,detail,text=faintInk] at (17,46) {Example~\ref{ex:intro-manifold}};
\node[start,detail,text=faintInk] at (17,34.5) {Example~\ref{ex:intro-weber}};
\node[start] at (72,46) {\hyperref[cor:l21-stiefel]{Row-sparse PCA}};
\node[start] at (72,34.5) {\hyperref[cor:weber]{Facility location}};
\pic at (188,76) {yes};
\pic at (229,76) {no};
\node[start,head] at (195,76) {\conceptref{eq:eb}};
\node[start,head] at (236,76) {\conceptref{eq:mr}};
\begin{scope}
\colorlet{ReferenceGreen}{stInk}
\node[detail,text=stInk] at (221,64)
  {\hyperref[eq:kl-half]{K{\L}} with $\theta\in[0,1)$\enspace (Thm.~\ref{thm:linear})};
\node[text=stInk,font=\fontsize{8.5}{9.5}\selectfont\sffamily] at (221,53)
  {$\Rightarrow$ whole-sequence convergence};
\end{scope}
\draw[stInk!32,line width=.4pt] (165,47.5)--(277,47.5);
\node at (221,41) {{\scriptsize Example~\ref{ex:intro-dpcp}}\enspace\hyperref[prop:dpcp]{DPCP} ($\theta=0$)};
\node at (221,30) {$\Rightarrow$ \hyperref[thm:linear]{R-linear convergence}};
\pic at (329,76) {yes};
\pic at (377,76) {no};
\node[start,head] at (336,76) {\conceptref{eq:holder-st}};
\node[start,head] at (384,76) {\conceptref{eq:eb}};
\node at (365,61) {Exact \conceptref{eq:partial-splitting}, fixed start, $\rho\ge4$};
\node at (365,48) {Only infeasible cluster points};
\node[detail,text=faintInk] at (365,35) {Proposition~\ref{prop:cone-reducibility-counterexample} (Appendix~\ref{app:cone-reducibility-counterexample})};
\end{tikzpicture}\par
\setlength{\abovecaptionskip}{4pt}
\caption{\footnotesize \textcolor{EquationBlue}{Summary of our main results.}}
\label{fig:regularity-inclusions}
\end{figure}
\endgroup\par
The remainder of the paper is organized as follows.
Section~\ref{sec:setting} introduces notation, standing assumptions, the two
splittings, and shared first-order relations.
Section~\ref{sec:main-results} states the graph subtransversality assumption
and the main convergence {results}.
Section~\ref{sec:bounds} proves algorithm-dependent boundedness and first-order
estimates, and Section~\ref{sec:convergence} {bounds cumulative
dual ascent and proves Theorems~\ref{thm:main-admm} and~\ref{thm:linear}}.
Section~\ref{sec:sufficient} relates lifted constraint
nondegeneracy, metric regularity, and subtransversality,
Section~\ref{sec:applications} presents the three
applications and summarizes the counterexamples, and
Section~\ref{sec:conclusion} concludes.\par
\section{Problem Setting and ADMM Splittings}\label{sec:setting}
We work in finite-dimensional Euclidean spaces, writing $\ip{\cdot}{\cdot}$ and
$\norm{\cdot}$ for the ambient Euclidean inner product and norm (the Frobenius
inner product and norm, also written $\norm{\cdot}_F$, on matrix spaces) as
well as for the induced operator norm of linear maps. When the spectral norm of
a matrix must be distinguished from its Frobenius norm, we write
$\norm{\cdot}_{\rm op}$. We denote open and closed balls by $\B_r(u)$ and
$\overline\B_r(u)$, and the closed unit ball by $\B$. For a linear map $L$, we
write $L^*$, $\ran L$, $\ker L$, and $\sigma_{\min}(L)$ for its adjoint, range,
kernel, and smallest singular value, and $L^{-1}S:=\{u:Lu\in S\}$ for the
preimage of a set $S$. For a $C^1$ map $G$, $DG(\bar u)$ denotes its
differential at $\bar u$, and $G$ is a \emph{submersion at $\bar u$} if
$DG(\bar u)$ is surjective. For a set $D$, we write $\operatorname{int}D$,
$\operatorname{span}D$, $D^\perp$, $\parr D:=\operatorname{span}(D-D)$,
$\dist(u,D):=\inf_{v\in D}\norm{u-v}$, and (for nonempty closed $D$)
$\Proj_D(u):=\argmin_{v\in D}\norm{v-u}$. For a convex cone $Q$,
$\lin Q:=Q\cap(-Q)$ is its lineality space and
$Q^\circ:=\{v:\ip{v}{d}\le 0\text{ for all }d\in Q\}$ is its polar cone.\par
For a proper lower semicontinuous function $F:\mathsf U\to\R\cup\{+\infty\}$,
its domain, epigraph, and proximal mapping ($\nu>0$) are
$\dom F:=\{u:F(u)<+\infty\}$, $\epi F:=\{(u,\tau):\tau\ge F(u)\}$, and
$\prox_{\nu F}(w):=\argmin_u\{F(u)+\tfrac{1}{2\nu}\norm{u-w}^2\}$.
We identify a singleton projection or proximal set with its
unique element.
Following \citet[Definition~8.3 and Proposition~8.12]{RockafellarWets1998},
for $u\in\dom F$ the
regular subdifferential $\widehat\partial F(u)$ consists of all $\xi$ satisfying
$\liminf_{v\to u,\,v\ne u}(F(v)-F(u)-\ip{\xi}{v-u})/\norm{v-u}\ge 0$, and the
limiting subdifferential $\partial F(u)$ consists of all limits $\xi$ of
sequences $\xi_j\in\widehat\partial F(u_j)$ with $u_j\to u$ and $F(u_j)\to F(u)$
(with $\widehat\partial F(u)=\partial F(u)=\emptyset$ for
$u\notin\dom F$; both agree with the convex subdifferential when $F$ is convex). For a closed
set $D$, $\delta_D$ is its indicator function, $T_D(u)$ is its Bouligand
tangent cone, $\widehat N_D(u):=\widehat\partial\delta_D(u)$ is its regular
normal cone, and $N_D(u):=\partial\delta_D(u)$ is its limiting normal cone. The
graph of a set-valued map $\mathcal T$ is
$\gph\mathcal T:=\{(u,v):v\in\mathcal T(u)\}$.\par
A nonempty closed set $\mathcal C\subset\R^n$ is \emph{uniformly prox-regular
with radius $r_{\mathcal C}>0$}~\citep[Theorem~4.1]{PoliquinRockafellarThibault2000}
if the first inequality in~\eqref{eq:support-inequalities} below holds (for all
$x,x'\in\mathcal C$ and $n\in N_{\mathcal C}(x)$). A finite continuous function
$h:\R^m\to\R$ is \emph{uniformly prox-regular} if there exist $\eta>0$ and
$c\ge 0$ such that
$h(z')\ge h(z)+\ip{\lambda}{z'-z}-\tfrac{c}{2}\norm{z'-z}^2$ whenever
$\lambda\in\widehat\partial h(z)$ and $\norm{z'-z}<\eta$.\par
\subsection{Standing assumptions and prox-regularity}\label{sec:standing}
Unless stated otherwise, the following standing assumption is in force
throughout the paper.\par
\begin{assumption}[Standing assumptions]\label{ass:standing}
In~\eqref{eq:composite-model}, $A:\R^n\to\R^m$ is linear; $\mathcal C\subset\R^n$
is nonempty, closed, and uniformly prox-regular with radius $r_{\mathcal C}>0$;
$f:\R^n\to\R$ has a globally $L_f$-Lipschitz continuous gradient; and
$h:\R^m\to\R$ is finite, globally $L_h$-Lipschitz, and uniformly prox-regular.
The objective $\varphi$ in~\eqref{eq:composite-model} is level-bounded,
meaning that every sublevel set $\{x:\varphi(x)\le a\}$, $a\in\R$, is bounded.
\end{assumption}
Under Assumption~\ref{ass:standing}, the following global bounds hold for some $\mu_h\ge 0$.
\begin{equation}\label{eq:support-inequalities}
\begin{aligned}
\ip{n}{x'-x}&\le\frac{\norm{n}}{2r_{\mathcal C}}\norm{x'-x}^2,
&&x,x'\in\mathcal C,\quad n\in N_{\mathcal C}(x),\\
h(z')&\ge h(z)+\ip{\lambda}{z'-z}-\frac{\mu_h}{2}\norm{z'-z}^2,
&&z,z'\in\R^m,\quad \lambda\in\partial h(z).
\end{aligned}
\end{equation}
The first inequality is the normal-cone characterization of uniform
prox-regularity \citep[Theorem~4.1 and Corollary~4.6]{PoliquinRockafellarThibault2000},
which also implies $\widehat N_{\mathcal C}=N_{\mathcal C}$ and single-valued
metric projection on $\{w:\dist(w,\mathcal C)<r_{\mathcal C}\}$. For the
second inequality, global $L_h$-Lipschitz continuity gives
$\norm{\lambda}\le L_h$ for all $\lambda\in\partial h(z)$
\citep[Theorem~9.13]{RockafellarWets1998}. Passing to limits along
$\gph\widehat\partial h$ extends the local prox-regularity bound (with
constants $c,\eta$) to $\partial h(z)$; when $\norm{z'-z}\ge\eta$, Lipschitz
continuity yields
$h(z')-h(z)-\ip{\lambda}{z'-z}\ge -2L_h\norm{z'-z}\ge-(2L_h/\eta)\norm{z'-z}^2$,
so~\eqref{eq:support-inequalities} holds with $\mu_h:=\max\{c,4L_h/\eta\}$
(and $\mu_h=0$ when $h$ is convex). In particular,
$\widehat\partial h=\partial h$, the function $h+\tfrac{\mu_h}{2}\norm{\cdot}^2$
is convex, and for every $\rho>\mu_h$ the proximal subproblem for $h/\rho$ is
strongly convex and admits a unique global minimizer characterized by
first-order stationarity. Likewise, global $L_f$-Lipschitz continuity of
$\nabla f$ gives
$f(x')\ge f(x)+\ip{\nabla f(x)}{x'-x}-\tfrac{L_f}{2}\norm{x'-x}^2$ for all
$x,x'\in\R^n$ \citep[Lemma~1.2.3]{Nesterov2018}.\par
\subsection{Fixed-parameter two-block ADMM and KKT conditions}\label{sec:first-order}
The two splitting strategies of Section~\ref{sec:intro}
write~\eqref{eq:composite-model} explicitly as
\begin{align}
\tikz[overlay]{%
  \coordinate (splitNW) at (-15pt,1.6em);
  \coordinate (splitSE) at (.86\displaywidth,-4.88em);
  \fill[EquationBlue!5] (splitNW) rectangle (splitSE);
  \draw[EquationBlue!80,line width=1.4pt] (splitNW) -- (splitNW |- splitSE);}%
\text{\emph{Partial splitting:}}&\quad
\min_{x,z}\ \underbrace{f(x)+\delta_{\mathcal C}(x)}_{\text{first block}}
+\underbrace{h(z)}_{\text{second block}}
&&\text{s.t.}\quad Ax=z,
\concepttag{PS}\label{eq:partial-splitting}\\
\text{\emph{Full splitting:}}&\quad
\min_{x,y,z}\ \underbrace{f(x)}_{\text{first block}}
+\underbrace{\delta_{\mathcal C}(y)+h(z)}_{\text{second block}}
&&\text{s.t.}\quad x=y,\quad Ax=z,
\concepttag{FS}\label{eq:full-splitting}
\end{align}
both of which fit the unified two-block template~\eqref{eq:constrained-intro}
as summarized in Table~\ref{tab:splittings}.
In~\eqref{eq:constrained-intro}, $z$ and $\lambda$ denote the entire second block and its multiplier.
In the explicit full splitting, $(y,\gamma)$ and $(z,\lambda)$ correspond
to $\mathcal C$ and $h$, respectively.\par
\begin{table}[htb]
\centering
\small
\renewcommand{\arraystretch}{1.15}
\caption{Two-block representations~\eqref{eq:constrained-intro} of~\eqref{eq:composite-model}.}
\label{tab:splittings}
\begin{tabular}{@{}lllll@{}}
\toprule
\textbf{Splitting} & $\mathcal F(x)$ & \textbf{Second block and $\mathcal H$} & $\mathcal Bx$ & \textbf{Multiplier} \\
\midrule
Partial splitting & $f(x)+\delta_{\mathcal C}(x)$ & $z,\quad h(z)$ & $Ax$ & $\lambda$ \\
Full splitting & $f(x)$ & $(y,z),\quad \delta_{\mathcal C}(y)+h(z)$ & $(x,Ax)$ & $(\gamma,\lambda)$ \\
\bottomrule
\end{tabular}
\end{table}\par
{}For $\rho>0$, the augmented Lagrangian and KKT residual of~\eqref{eq:constrained-intro} are
\begin{equation}\label{eq:aug-lagrangian}
\begin{aligned}
\mathcal L_\rho(x,z,\lambda)
 &=\mathcal F(x)+\mathcal H(z)+\ip{\lambda}{\mathcal Bx-z}
   +\tfrac{\rho}{2}\norm{\mathcal Bx-z}^2,\\
\mathrm{res}(x,z,\lambda)
 &=\max\bigl\{\norm{\mathcal Bx-z},\;
   \dist(-\mathcal B^*\lambda,\partial\mathcal F(x)),\;
   \dist(\lambda,\partial\mathcal H(z))\bigr\}.
\end{aligned}
\end{equation}
A point $(x,z,\lambda)$ is a \emph{KKT point of the splitting} if
$\mathrm{res}(x,z,\lambda)=0$, i.e., $\mathcal Bx=z$,
$-\mathcal B^*\lambda\in\partial\mathcal F(x)$, and
$\lambda\in\partial\mathcal H(z)$. Eliminating $z=Ax$ in the partial
splitting, or $z=Ax$, $y=x$, and $\gamma=n$ in the full splitting,
yields the same \emph{primal KKT set} of~\eqref{eq:composite-model}:
\begin{equation}\label{eq:primal-kkt-set}
\mathcal S:=\bigl\{x\in\mathcal C:\ \exists\,n\in N_{\mathcal C}(x),\;
\lambda\in\partial h(Ax)\ \text{such that}\ \nabla f(x)+n+A^*\lambda=0\bigr\}.
\end{equation}
By~\eqref{eq:support-inequalities}, Lipschitz continuity of $h$, and the Fermat,
sum, and chain rules
\citep[Theorems~10.1 and~10.6 and Corollary~10.9]{RockafellarWets1998}, every
local minimizer of~\eqref{eq:composite-model} belongs to $\mathcal S$. Since $\varphi$ is lower
semicontinuous and level-bounded, it attains its minimum and $\mathcal S\ne\emptyset$.\par
Each iteration of fixed-parameter two-block ADMM
on~\eqref{eq:constrained-intro} advances through the sequence
\[
(x^k,z^k,\lambda^k)
\xrightarrow{\;x\text{-update}\;}
(x^{k+1},z^k,\lambda^k)
\xrightarrow{\;z\text{-update}\;}
(x^{k+1},z^{k+1},\lambda^k)
\xrightarrow{\;\lambda\text{-update}\;}
(x^{k+1},z^{k+1},\lambda^{k+1}),
\]
according to the first-order optimality conditions
\begin{equation}\label{eq:algorithm}
\begin{aligned}
e^{k+1}&\in\partial_x\mathcal L_\rho(x^{k+1},z^k,\lambda^k),\\
0&\in\partial_z\mathcal L_\rho(x^{k+1},z^{k+1},\lambda^k),\\
\lambda^{k+1}&=\lambda^k+\rho(\mathcal Bx^{k+1}-z^{k+1}),
\end{aligned}
\end{equation}
where $e^{k+1}$ is the $x$-stationarity error. Define the increments and feasibility residuals
\begin{align}
\Delta x^k&:=x^{k+1}-x^k, &
\Delta z^k&:=z^{k+1}-z^k,
\label{eq:primal-increments}\\
\tilde r^k&:=\mathcal Bx^{k+1}-z^k\ \text{(intermediate residual)}, &
r^k&:=\mathcal Bx^k-z^k\ \text{(primal residual)}.
\label{eq:residuals}
\end{align}
From~\eqref{eq:aug-lagrangian} and~\eqref{eq:algorithm}, the multiplier update
alone increases the augmented Lagrangian by
$\mathcal L_\rho(x^{k+1},z^{k+1},\lambda^{k+1})-\mathcal L_\rho(x^{k+1},z^{k+1},\lambda^k)
=\ip{\lambda^{k+1}-\lambda^k}{r^{k+1}}=\rho\norm{r^{k+1}}^2$.
The two inclusions in~\eqref{eq:algorithm} give the following first-order relations
\begin{equation}\label{eq:first-order-relations}
\hspace{-15.7pt}%
\raisebox{0pt}[\dimexpr\height-6.5pt\relax][\dimexpr\depth-6.5pt\relax]{\lyapunovbox{
\begin{aligned}
\xi^{k+1}&=-\mathcal B^*(\lambda^k+\rho\tilde r^k)+e^{k+1}\in\partial\mathcal F(x^{k+1}),
&\qquad \norm{e^{k+1}}&\le L_e\norm{\Delta x^k},\\
\lambda^{k+1}&=\lambda^k+\rho r^{k+1}\in\partial\mathcal H(z^{k+1}),&&
\end{aligned}
}}\hspace{-15pt}
\end{equation}
where the relative error bound $\norm{e^{k+1}}\le L_e\norm{\Delta x^k}$
holds for $k\ge k_0(\rho)$ in the representation of Section~\ref{sec:bounds}, as
shown in Lemma~\ref{lem:first-order-bounds} and Section~\ref{sec:proof-main-theorem}. In particular, at the intermediate
state $(x^{k+1},z^k,\lambda^k)$ ($k\ge 1$), both inclusions
$\xi^{k+1}\in\partial\mathcal F(x^{k+1})$ and $\lambda^k\in\partial\mathcal H(z^k)$
already hold, while the remaining two KKT residuals are governed directly by
$\tilde r^k$:
\[
\mathcal Bx^{k+1}-z^k=\tilde r^k,
\qquad
\xi^{k+1}+\mathcal B^*\lambda^k=-\rho\mathcal B^*\tilde r^k+e^{k+1}.
\]
Thus $\tilde r^k$ helps detect proximity to a KKT graph point.
On bounded subsets of the two subgradient graphs, small $\rho\norm{\tilde r^k}$
and $\norm{e^{k+1}}$ place $(x^{k+1},\xi^{k+1},z^k,\lambda^k)$ near such a point.\par
\subsection{Two concrete ADMM splittings}\label{sec:splittings}
We specify the updates for each splitting in Table~\ref{tab:splittings}.
Section~\ref{sec:bounds} shows that all schemes satisfy~\eqref{eq:algorithm}--\eqref{eq:first-order-relations}
after an equivalent augmentation for gradient steps.\par
\paragraph{Partial splitting.}
Under the partial splitting~\conceptref{eq:partial-splitting}
(Table~\ref{tab:splittings}), we
allow any of the following $x$-update rules (with
$\phi_k(x):=f(x)+\ip{\lambda^k}{Ax-z^k}+\tfrac{\rho}{2}\norm{Ax-z^k}^2$,
$g^k:=\nabla\phi_k(x^k)$, and $\alpha:=(\rho\tau_{\mathcal B})^{-1}$ for a
fixed $\tau_{\mathcal B}>0$ satisfying $\tau_{\mathcal B}\ge\norm{A}^2$ in the gradient steps):
\begin{itemize}[leftmargin=*,nosep]
\item \emph{Stationary $x$-update:} any $x^{k+1}\in\mathcal C$ satisfying
\[
0\in\partial_x\mathcal L_\rho(x^{k+1},z^k,\lambda^k),\qquad
\mathcal L_\rho(x^{k+1},z^k,\lambda^k)\le\mathcal L_\rho(x^k,z^k,\lambda^k)
\]
(in particular, any global or non-increasing local minimizer), giving
$e^{k+1}=0$ in~\eqref{eq:algorithm}.
\item \emph{Projected gradient step:}
\begin{equation}\label{eq:direct-pg}
x^{k+1}\in\Proj_{\mathcal C}(x^k-\alpha g^k).
\end{equation}
\item \emph{Manifold retraction step:} when $\mathcal C$ is a closed $C^2$
embedded submanifold (with tangent space
$T_x\mathcal C=T_{\mathcal C}(x)$ and tangent bundle $T\mathcal C$) with a
global $C^2$ retraction
$\mathrm{Retr}:T\mathcal C\to\mathcal C$
\citep[Definition~4.1.1]{AbsilMahonySepulchre2008} satisfying
$\mathrm{Retr}_x(0)=x$ and $D\mathrm{Retr}_x(0)=\mathrm{Id}_{T_x\mathcal C}$,
\begin{equation}\label{eq:direct-retraction}
v^k=-\alpha\Proj_{T_{x^k}\mathcal C}(g^k),\qquad
x^{k+1}=\mathrm{Retr}_{x^k}(v^k).
\end{equation}
\end{itemize}
In all three schemes, $z^{k+1}$ satisfies the stationarity condition
$0\in\partial_z\mathcal L_\rho(x^{k+1},z^{k+1},\lambda^k)$, followed by the
dual update in~\eqref{eq:algorithm}; note that for $\rho>\mu_h$ the
$z$-subproblem is strongly convex, so this condition uniquely yields the
global minimizer $z^{k+1}=\prox_{h/\rho}(Ax^{k+1}+\lambda^k/\rho)$.\par
\paragraph{Full splitting.}
For~\conceptref{eq:full-splitting} (Table~\ref{tab:splittings}), we allow either of the following $x$-updates.
\begin{itemize}[leftmargin=*,nosep]
\item \emph{Stationary $x$-update:} $x^{k+1}$ satisfies
\[
\nabla_x\mathcal L_\rho\bigl(x^{k+1},(y^k,z^k),(\gamma^k,\lambda^k)\bigr)=0
\]
(giving $e^{k+1}=0$ in~\eqref{eq:algorithm}; for $\rho>L_f$, this is the
unique global minimizer).
\item \emph{Euclidean gradient step:} with fixed
$\tau_{\mathcal B}\ge 1+\norm{A}^2$ and $\alpha:=(\rho\tau_{\mathcal B})^{-1}$,
\begin{equation}\label{eq:copy-grad}
x^{k+1}=x^k-\alpha g^k,\qquad
g^k:=\nabla_x\mathcal L_\rho\bigl(x^k,(y^k,z^k),(\gamma^k,\lambda^k)\bigr).
\end{equation}
\end{itemize}
For the second block, the update decouples into separate $y$- and $z$-updates.
The $z$-update satisfies the same stationarity condition
$0\in\partial h(z^{k+1})-\lambda^k+\rho(z^{k+1}-Ax^{k+1})$ as above, which
uniquely yields $z^{k+1}=\prox_{h/\rho}(Ax^{k+1}+\lambda^k/\rho)$ for
$\rho>\mu_h$. For the $y$-update, set $w_y^{k+1}:=x^{k+1}+\gamma^k/\rho$. The dual update gives
$w_y^{k+1}-y^{k+1}=\gamma^{k+1}/\rho$. To keep this normal within the
prox-regularity radius $r_{\mathcal C}$, we impose the localized stationarity condition
\begin{equation}\label{eq:copy-local-normal}
y^{k+1}\in\mathcal C,\qquad
w_y^{k+1}-y^{k+1}\in N_{\mathcal C}(y^{k+1}),\qquad
\norm{w_y^{k+1}-y^{k+1}}<r_{\mathcal C}.
\end{equation}
By uniform prox-regularity of $\mathcal C$,
condition~\eqref{eq:copy-local-normal} uniquely selects
$y^{k+1}=\Proj_{\mathcal C}(w_y^{k+1})$ whenever
$\dist(w_y^{k+1},\mathcal C)<r_{\mathcal C}$, which is ensured along the
trajectory by Lemma~\ref{lem:multiplier-bounded}. The iteration concludes with
the dual update for $(\gamma^{k+1},\lambda^{k+1})$ in~\eqref{eq:algorithm}.\par
\section{Subtransversality and Main Results}\label{sec:main-results}
\subsection{Subtransversality at KKT graph points}\label{sec:subtransversality}
Recalling $\Gamma=\gph N_{\mathcal C}\times\gph\partial h$ and
$\mathcal E=\{p=(x,n,z,\lambda):Ax=z\}$ from Section~\ref{sec:intro}, the
nested sets below (where $n\in N_{\mathcal C}(x)$ entails $x\in\mathcal C$)
successively impose the block inclusions, coupling feasibility, and KKT
conditions of~\eqref{eq:composite-model}:
\begin{equation}\label{eq:graph-sets}
\begin{aligned}
\Gamma &= \bigl\{(x,n,z,\lambda):\ n\in N_{\mathcal C}(x),\ \lambda\in\partial h(z)\bigr\}
&&\text{(block inclusions)},\\[2pt]
\Gamma\cap\mathcal E &= \left\{(x,n,z,\lambda):\
  \begin{aligned}
  &n\in N_{\mathcal C}(x),\ \lambda\in\partial h(z),\\[-2pt]
  &Ax=z
  \end{aligned}\right\}
&&\text{(coupling feasibility)},\\[2pt]
\Gamma_\star &= \left\{(x,n,z,\lambda):\
  \begin{aligned}
  &n\in N_{\mathcal C}(x),\ \lambda\in\partial h(z),\\[-2pt]
  &Ax=z,\ \nabla f(x)+n+A^*\lambda=0
  \end{aligned}\right\}
&&\text{(KKT conditions)}.
\end{aligned}
\end{equation}
We impose the following local geometric regularity condition on $\Gamma_\star$.\par
\begin{assumption}[Subtransversality at KKT graph points]\label{ass:eb}
At every KKT graph point $\bar p\in\Gamma_\star$, there exist
constants $\kappa,\delta>0$ such that~\conceptref{eq:eb} holds:
\[
\dist(p,\Gamma\cap\mathcal E)\le\kappa\norm{Ax-z}
\qquad\text{for all }p=(x,n,z,\lambda)\in\Gamma\cap\B_\delta(\bar p).
\]
\end{assumption}
The distance inequality underlying subtransversality dates back to the work of
\citet{Dolecki1982} on tangent cones to intersections. In convex feasibility
problems, \citet{BauschkeBorwein1996} studied this property under the name of
linear regularity to establish linear convergence of projection methods.
The term \emph{subtransversality} was introduced by
\citet*{DrusvyatskiyIoffeLewis2015} in connection with metric subregularity.
The formulation~\conceptref{eq:eb} follows from the equivalent one-sided
characterization of \citet*[Proposition~1, eq.~(10)]{KrugerLukeThao2017}.\par
In our analysis, subtransversality serves a different purpose. It allows us
to restore coupling feasibility while preserving both block subgradient
inclusions, thereby providing the geometric estimate needed to control
cumulative dual ascent.\par
{As we will see in Section~\ref{sec:one-step}, the} multiplier update increases $\mathcal L_\rho$ by
$\rho\norm{r^{k+1}}^2$. To control this increase, we compare the two block
subgradients with those at a common feasible point. At the intermediate state
$(x^{k+1},z^k,\lambda^k)$ ($k\ge 1$), both subgradient inclusions hold, but
$\mathcal Bx^{k+1}=z^k$ may fail. Section~\ref{sec:two-facts} shows
that~\conceptref{eq:eb} allows us, near a splitting KKT graph point, to restore this
equality while preserving both inclusions at a cost of order $\norm{\tilde r^k}$.
This correction lets us apply the {prox-regularity} inequalities of both blocks
to bound the dual ascent (Lemma~\ref{lem:local-small-residual}).\par
\begin{remark*}[{Relation to regularity and error-bound conditions in splitting methods}]
{Subtransversality and partial error bounds also arise in convex
splitting analyses, where they serve to establish linear convergence. For
convex conic feasibility problems,
\citet[Theorems~1 and~4]{PenaVeraZuluaga2021} use subtransversality of the
primal and dual cone pairs to prove linear convergence of Douglas--Rachford
splitting. For convex ADMM, \citet[eq.~(5.2)]{LiuYuanZengZhang2018} leverage
second-block optimality to formulate a partial error bound on the distance to
the KKT solution set. In our nonconvex composite setting, \conceptref{eq:eb} bounds
the distance from $p\in\Gamma$ to the feasible graph $\Gamma\cap\mathcal E$
by a multiple of $\norm{Ax-z}$ near each KKT graph point.}
\end{remark*}
\subsection{\texorpdfstring{{Global convergence and complexity}}{Global convergence and complexity}}\label{sec:main-theorem}
We now state our unified convergence guarantee for both fixed-parameter ADMM
splittings; its proof is developed in
Sections~\ref{sec:bounds} and~\ref{sec:convergence} and completed in
Section~\ref{sec:proof-main-theorem}.\par
\begin{theorem}[Fixed-parameter ADMM convergence]\label{thm:main-admm}
Suppose Assumptions~\ref{ass:standing} and~\ref{ass:eb} hold, and fix one of
the following two splittings together with an $x$-update rule
from Section~\ref{sec:splittings}:
\begin{enumerate}[label=\textup{(\alph*)},nosep]
\item \textbf{\upshape Partial splitting.} Use~\conceptref{eq:partial-splitting} with the stationary $x$-update (assuming $A$ has full column rank), the projected gradient step~\eqref{eq:direct-pg}, or the manifold
retraction step~\eqref{eq:direct-retraction} (with arbitrary linear $A$). Start
from any $(x^0,z^0,\lambda^0)$, requiring $x^0\in\mathcal C$
for~\eqref{eq:direct-pg} and~\eqref{eq:direct-retraction}.
\item \textbf{\upshape Full splitting.} The
full splitting~\conceptref{eq:full-splitting} with arbitrary linear $A$, using either the stationary
$x$-update or the Euclidean gradient step~\eqref{eq:copy-grad}. Fix any
$H_0\ge 0$; for a sufficiently small radius $\beta_A>0$, start from any
$(x^0,y^0,z^0,\gamma^0,\lambda^0)$ satisfying
\begin{equation}\label{eq:copy-basin}
y^0\in\mathcal C,\qquad
\norm{\lambda^0}\le H_0,\qquad
\norm{z^0-Ay^0}+\frac{\norm{\gamma^0}}{\rho}\le\beta_A,
\end{equation}
with $x^0=y^0$ for~\eqref{eq:copy-grad} and arbitrary $x^0$
for the stationary $x$-update.
\end{enumerate}
If $\mathcal C$ is unbounded, fix $B_0>0$ and additionally require
$x^0\in\mathcal C$ and $\norm{(x^0,z^0,\lambda^0)}\le B_0$ in~\textup{(a)},
and $\norm{y^0}\le B_0$ in~\textup{(b)}.
Then there exists a penalty threshold $\rho_*>0$ such that,
for every fixed $\rho\ge\rho_*$ and every initialization
specified above, the resulting trajectory is well defined and bounded. In the
unified two-block notation of Table~\ref{tab:splittings}, the iterates satisfy
\begin{equation}\label{eq:square-summable}
\sum_{k=1}^{\infty}\bigl(\norm{x^k-x^{k-1}}^2+\norm{z^k-z^{k-1}}^2
+\norm{\lambda^k-\lambda^{k-1}}^2+\norm{r^k}^2\bigr)<\infty,
\end{equation}
and every cluster point is a KKT point of the corresponding
splitting. Moreover, with $\mathrm{res}_j:=\mathrm{res}(x^j,z^j,\lambda^j)$
from~\eqref{eq:aug-lagrangian}, there exists $C_{\rho,\mathrm{seq}}\ge 0$ such
that {the best-iterate KKT residual satisfies}
\begin{equation}\label{eq:best-iterate-bound}
\min_{1\le j\le k}\mathrm{res}_j\le\frac{C_{\rho,\mathrm{seq}}}{\sqrt{k}}
\qquad\text{for all }k\ge 1.
\end{equation}
In particular, an $\epsilon$-KKT iterate of the splitting
($\mathrm{res}_j\le\epsilon$) is reached within $\mathcal O(\epsilon^{-2})$
iterations.
\end{theorem}
The threshold $\rho_*$ is uniform over the stated initializations and
all choices of admissible updates for the fixed scheme. It may depend on $H_0$
in~\textup{(b)} and, for unbounded $\mathcal C$, on $B_0$.
The radius $\beta_A$ depends only on $A$, $r_{\mathcal C}$, and
(for~\eqref{eq:copy-grad}) $\tau_{\mathcal B}$. The constant $C_{\rho,\mathrm{seq}}$
in~\eqref{eq:best-iterate-bound} may depend on $\rho$ and on the trajectory.\par
\subsection{\texorpdfstring{{Convergence rates under the {K{\L}} property}}{Convergence rates under the K{\L} property}}\label{sec:linear-rate}
{We now relate convergence of the entire primal--dual sequence to
the local behavior of the original objective at one primal cluster point.}\par
\begin{definition}[{{K{\L}} exponent~\citep[Definition~2.3]{LiPong2018}}]\label{def:kl-half}
{A proper lower semicontinuous function
$\varphi:\R^n\to\R\cup\{+\infty\}$ has the \emph{Kurdyka--{\L}ojasiewicz ({K{\L}})
property~\citep{AttouchBolteRedontSoubeyran2010} with exponent $\theta\in[0,1)$} at $\bar x\in\dom\partial\varphi$ if
there exist constants $c_{\textup{{K{\L}}}},\delta_{\textup{{K{\L}}}},\nu_{\textup{{K{\L}}}}>0$ such that}
\begin{equation*}\concepttag{K{\L}}\label{eq:kl-half}
{\bigl(\varphi(u)-\varphi(\bar x)\bigr)^\theta
\le c_{\textup{{K{\L}}}}\,\dist\bigl(0,\partial\varphi(u)\bigr)}
\end{equation*}
{for all $u\in\dom\partial\varphi$ satisfying
$\norm{u-\bar x}<\delta_{\textup{{K{\L}}}}$ and
$\varphi(\bar x)<\varphi(u)<\varphi(\bar x)+\nu_{\textup{{K{\L}}}}$.}
\end{definition}
\begin{theorem}[{Convergence rates under the {K{\L}} property}]\label{thm:linear}
{Consider a trajectory covered by Theorem~\ref{thm:main-admm} with
$\rho\ge\rho_*$, and let $\bar{\bm v}=(\bar x,\bar z,\bar\lambda)$ be a cluster
point of $\bm v^k:=(x^k,z^k,\lambda^k)$ in the unified two-block notation of
Table~\ref{tab:splittings}. Suppose the original objective
$\varphi$ has the {K{\L}} property at $\bar x$ with
exponent $\theta\in[0,1)$ (Definition~\ref{def:kl-half}). Then $\{\bm v^k\}$
converges to $\bar{\bm v}$ with finite trajectory length
($\sum_{k=1}^{\infty}\norm{\bm v^k-\bm v^{k-1}}<\infty$). If $\theta\le 1/2$,
there exists
$q\in(0,1)$ such that}
\begin{equation}\label{eq:linear-rate}
{\norm{\bm v^k-\bar{\bm v}}+\mathrm{res}_k=\mathcal O(q^k).}
\end{equation}
{If $\theta>1/2$, the primal--dual error and the KKT residuals
at the last and best iterates satisfy}
\begin{equation}\label{eq:kl-sublinear}
{\norm{\bm v^k-\bar{\bm v}}=\mathcal O\bigl(k^{-\frac{1-\theta}{2\theta-1}}\bigr),\quad
\mathrm{res}_k=\mathcal O\bigl(k^{-\frac{1}{2(2\theta-1)}}\bigr),\quad
\min_{1\le j\le k}\mathrm{res}_j=\mathcal O\bigl(k^{-\frac{\theta}{2\theta-1}}\bigr).}
\end{equation}
\end{theorem}
{Theorem~\ref{thm:linear} uses the same penalty threshold $\rho_*$
as Theorem~\ref{thm:main-admm}, while the rate constants and contraction factor
may depend on $\rho$ and the trajectory. The {K{\L}} assumption is imposed directly
on the original objective $\varphi$ at $\bar x$, and the proof is given in
Section~\ref{sec:proof-linear}.}\par
\section{Multiplier Boundedness and First-Order Estimates}\label{sec:bounds}
Because the gradient steps~\eqref{eq:direct-pg},
\eqref{eq:direct-retraction}, and~\eqref{eq:copy-grad} use the scalar step size
$\alpha=(\rho\tau_{\mathcal B})^{-1}$ with $\tau_{\mathcal B}>0$
satisfying $\tau_{\mathcal B}\ge\norm{\mathcal B}^2$,
we use an equivalent isotropic splitting. Set
$K_{\mathcal B}:=(\tau_{\mathcal B}I-\mathcal B^*\mathcal B)^{1/2}\succeq 0$.
Keeping the first block $x$ unchanged, augment the second block of the unified
model~\eqref{eq:constrained-intro} to $\tilde z:=(z,u)$ with an auxiliary
variable $u\in\R^n$ and multiplier $\tilde\lambda:=(\lambda,\lambda_u)$:
\begin{equation}\label{eq:isotropic-splitting}
\min_{x,\,\tilde z=(z,u)}\ \mathcal F(x)+\widetilde{\mathcal H}(\tilde z)
\qquad\text{s.t.}\quad
\widetilde{\mathcal B}x=\tilde z,
\end{equation}
where $\widetilde{\mathcal H}(z,u):=\mathcal H(z)$ and
$\widetilde{\mathcal B}x:=(\mathcal Bx,\,K_{\mathcal B}x)$, so
$\widetilde{\mathcal B}^*\widetilde{\mathcal B}
=\mathcal B^*\mathcal B+K_{\mathcal B}^2=\tau_{\mathcal B}I$.\par
\begin{lemma}[Equivalent isotropic splitting for gradient steps]\label{lem:isotropic-splitting}
In any run that uses exclusively a gradient first-block update
(\eqref{eq:direct-pg}, \eqref{eq:direct-retraction}, or~\eqref{eq:copy-grad})
with parameter $\tau_{\mathcal B}>0$ satisfying $\tau_{\mathcal B}\ge\norm{\mathcal B}^2$,
applying the same update to the augmented
splitting~\eqref{eq:isotropic-splitting} initialized with
$(u^0,\lambda_u^0):=(K_{\mathcal B}x^0,0)$ leaves all original primal and dual
iterates unchanged at every step, preserves~\eqref{eq:copy-basin} and the
constants $L_h,\mu_h$ in~\eqref{eq:support-inequalities}, and satisfies
$\widetilde{\mathcal B}^*\widetilde{\mathcal B}=\tau_{\mathcal B}I$.
\end{lemma}
\begin{proof}
The $(u,\lambda_u)$-updates in~\eqref{eq:algorithm}
for~\eqref{eq:isotropic-splitting} are
\[
u^{k+1}=K_{\mathcal B}x^{k+1}+\frac{\lambda_u^k}{\rho},\qquad
\lambda_u^{k+1}=\lambda_u^k+\rho(K_{\mathcal B}x^{k+1}-u^{k+1})=0,
\]
so by induction $u^k=K_{\mathcal B}x^k$ and $\lambda_u^k=0$ for all $k\ge 0$.
Consequently, at every $x^k$,
\[
\nabla_x\Bigl(\ip{\lambda_u^k}{K_{\mathcal B}x-u^k}
+\tfrac{\rho}{2}\norm{K_{\mathcal B}x-u^k}^2\Bigr)\Big|_{x=x^k}
=K_{\mathcal B}^*\bigl(\lambda_u^k+\rho(K_{\mathcal B}x^k-u^k)\bigr)=0,
\]
leaving $g^k$ and all original iterates in~\eqref{eq:direct-pg},
\eqref{eq:direct-retraction}, and~\eqref{eq:copy-grad} unchanged. In the full splitting,
$x^0=y^0$ implies $u^0=K_{\mathcal B}y^0$ and preserves~\eqref{eq:copy-basin}.
The extension $(z,u)\mapsto h(z)$ preserves the Lipschitz constant $L_h$ and the prox-regularity constant $\mu_h$ in~\eqref{eq:support-inequalities}.
\end{proof}
For stationary $x$-updates, however, we analyze the original
splitting~\eqref{eq:constrained-intro} directly: with $u^k=K_{\mathcal B}x^k$
and $\lambda_u^k=0$, the auxiliary penalty term
$\tfrac{\rho}{2}\norm{K_{\mathcal B}x-u^k}^2=\tfrac{\rho}{2}\norm{K_{\mathcal B}(x-x^k)}^2$
in~\eqref{eq:isotropic-splitting} contributes
$\rho K_{\mathcal B}^2(x^{k+1}-x^k)$ at $x^{k+1}$ and would alter the
stationarity condition. Henceforth $\mathcal B$ denotes the coupling operator
used in the analysis ($\widetilde{\mathcal B}$
from~\eqref{eq:isotropic-splitting} for gradient runs, and the original
operator from Table~\ref{tab:splittings} for stationary-update runs).
Throughout, $K_{\mathcal B}$ is computed from the original
coupling in Table~\ref{tab:splittings} and is kept fixed. For gradient updates,
we also suppress the tildes on the augmented second block, its objective, and
its multiplier, and compute residuals in this representation. In every
case $\sigma:=\sigma_{\min}(\mathcal B)>0$: by
Lemma~\ref{lem:isotropic-splitting}
($\mathcal B^*\mathcal B=\tau_{\mathcal B}I$) for gradient runs, by full column
rank of $A$ for the stationary $x$-update in the partial splitting, and by
$\mathcal B^*\mathcal B=I+A^*A\succeq I$ for the stationary $x$-update in the
full splitting.\par
We now turn to boundedness. Let $x_{\mathcal C}^k$ denote $x^k$ in~\conceptref{eq:partial-splitting}
and $y^k$ in~\conceptref{eq:full-splitting}.
We choose $H$ to bound the first $k_0$ objective values and define the sublevel set $K$ by
\begin{equation*}\concepttag{H}\label{eq:initial-level}
 \varphi(x_{\mathcal C}^j)\le H\quad(1\le j\le k_0),\qquad
 K:=\{x:\varphi(x)\le H+1\}.
\end{equation*}
By Assumption~\ref{ass:standing}, $K$ is compact.
Let $J$ be the first index $j\ge1$ for which $x_{\mathcal C}^j$ lies outside $K$,
\begin{equation*}\concepttag{Exit}\label{eq:exit}
 J:=\inf\{j\ge1:x_{\mathcal C}^j\notin K\},\qquad \inf\emptyset:=\infty.
\end{equation*}
In the full splitting,~\eqref{eq:copy-basin} allows $\norm{\gamma^0}$ to grow
linearly with $\rho$. Using $x_{\mathcal C}^k\in K$ for $1\le k<J$,
the next lemma bounds the full multiplier uniformly in $\rho$ from step
$k_0=\mathcal O(\log\rho)$ through step~$J$.
Under the hypotheses of Theorem~\ref{thm:main-admm},
Section~\ref{sec:proof-main-theorem} proves $J=\infty$.\par
\begin{lemma}[Uniform bounds on primal iterates and multipliers]\label{lem:multiplier-bounded}
Suppose Assumption~\ref{ass:standing} holds. Fix a scheme and
consider all initial points allowed by
Theorem~\ref{thm:main-admm}, with $H_0$ and $B_0$ fixed where applicable.
There exist $H\in\R$, $\rho_b>0$, $R\ge0$, a compact product
$K_{\rm pr}=K_x\times K_z$, and, for the full splitting, $\beta_A>0$
with the following property. For each $\rho\ge\rho_b$, there is an integer
$k_0=k_0(\rho)\ge3$ with $k_0(\rho)=\mathcal O(\log\rho)$ such that every
admissible trajectory is well defined through step $J$ in~\conceptref{eq:exit},
with unique projections in~\eqref{eq:copy-local-normal}, and satisfies
\[
\begin{gathered}
 J>k_0,\qquad \varphi(x_{\mathcal C}^{k_0})\le H,\\
 (x^k,z^k)\in K_{\rm pr},\qquad \norm{\lambda^k}\le R
 \qquad(k_0-2\le k\le J).
\end{gathered}
\]
The multiplier bound $R$ and the set $K_{\rm pr}$ are independent
of $\rho$, $J$, and the particular initialization.
\end{lemma}
\begin{proof}
Take $\rho_b>\max\{1,\mu_h,2L_f,2L_f/\sigma^2\}$, increasing it below as needed.
For $\rho\ge\rho_b$, the $h$-subproblem has a unique minimizer by
Section~\ref{sec:standing}. By the $z$-stationarity condition in
Section~\ref{sec:splittings} and the dual update in~\eqref{eq:algorithm}, we
have $\lambda^k\in\partial h(z^k)$ and hence $\norm{\lambda^k}\le L_h$ at
each completed step $k\ge 1$ by global $L_h$-Lipschitz continuity of $h$
\citep[Theorem~9.13]{RockafellarWets1998}.\par
\textbf{Proof of partial splitting.}
Set $k_0=4$, $R=L_h$. For $\rho\sigma^2>L_f$, the stationary subproblem is coercive and attains its minimum. If $x^k\in\mathcal C$, nonincrease and $L_f$-smoothness of $f$ give
\[
\begin{aligned}
0\ge\phi_k(x^{k+1})-\phi_k(x^k)
&\ge \ip{g^k}{\Delta x^k}+\tfrac{\rho}{2}\norm{A\Delta x^k}^2
-\tfrac{L_f}{2}\norm{\Delta x^k}^2\\
&\ge -\norm{g^k}\norm{\Delta x^k}
+\tfrac{\rho\sigma^2-L_f}{2}\norm{\Delta x^k}^2.
\end{aligned}
\]
Hence $(\rho\sigma^2-L_f)\norm{\Delta x^k}\le 2\norm{g^k}$.
For the projected step, comparison with $x^k$ gives
$\norm{\Delta x^k}\le 2\alpha\norm{g^k}$. Thus a uniform bound on
$x^k$ and $g^k/\rho$ yields one on $x^{k+1}$. This also holds for
retraction steps by continuity on a compact tangent disk bundle.\par
If $\mathcal C$ is bounded, take $H=\max_{\mathcal C}\varphi$.
Otherwise $B_0$ bounds $x^0$ and gives a uniform bound on $g^0/\rho$.
For $k\ge1$, using $\rho(Ax^k-z^k)=\lambda^k-\lambda^{k-1}$ and
$\norm{\lambda^0}\le B_0$, we obtain
\[
\begin{aligned}
 g^k&=\nabla f(x^k)+A^*(\lambda^k+\rho(Ax^k-z^k))
 =\nabla f(x^k)+A^*(2\lambda^k-\lambda^{k-1}),\\
 \norm{g^k}&\le\norm{\nabla f(0)}+L_f\norm{x^k}
 +\norm{A}\bigl(2L_h+\max\{B_0,L_h\}\bigr).
\end{aligned}
\]
Induction gives a uniform bound $H$ on $\varphi(x^j)$ for $1\le j\le k_0$.
In either case $J>k_0$. For finite $J$, the same estimate
at $x^{J-1}\in K$ bounds $x^J$. For $2\le k\le J$,
$\rho\norm{Ax^k-z^k}\le 2L_h$, so the primal pairs, including any auxiliary
coordinates, lie in a fixed compact product.\par
\textbf{Proof of full splitting.}
Write $\mathcal Bx=(x,Ax)$ (when needed, absorbing the
auxiliary coordinate of Lemma~\ref{lem:isotropic-splitting} into $A$, $z$, and
$\lambda$ as $(A,K_{\mathcal B})$, $(z,u)$, and $(\lambda,0)$ with objective
$(z,u)\mapsto h(z)$), let
$\mathcal Z$ be the ambient space of $z$, and set $\bm z^k:=(y^k,z^k)$ and
$\bm\lambda^k:=(\gamma^k,\lambda^k)$. To bound $\gamma^k$, define after the
$x$-update the joint proximal center
\[
w^{k+1}:=(w_y^{k+1},w_z^{k+1})=\mathcal Bx^{k+1}+\bm\lambda^k/\rho,\qquad
D_{k+1}:=\dist\bigl(w^{k+1},\mathcal B(\mathcal C)\bigr).
\]
Since $\mathcal B(\mathcal C)=\{(y,Ay):y\in\mathcal C\}$, we have
$\dist(w_y^k,\mathcal C)=\inf_{y\in\mathcal C}\norm{w_y^k-y}\le\inf_{y\in\mathcal C}\norm{w^k-\mathcal By}=D_k$
for every $k\ge 1$. Whenever $D_k<r_{\mathcal C}$,
\eqref{eq:copy-local-normal} uniquely selects $y^k=\Proj_{\mathcal C}(w_y^k)$
\citep[Theorem~4.1]{PoliquinRockafellarThibault2000}, and the dual update
in~\eqref{eq:algorithm} gives
\[
w^k=\bm z^k+\bm\lambda^k/\rho,\qquad
\frac{\norm{\gamma^k}}{\rho}=\norm{w_y^k-y^k}=\dist(w_y^k,\mathcal C)\le D_k.
\]
We will establish a contraction recursion
\begin{equation}\label{eq:copy-D-recursion}
D_1\le\delta_A,\qquad
D_{k+1}\le\theta_A D_k+\frac{C_b}{\rho}\quad(1\le k<J)
\end{equation}
with uniform constants $\theta_A\in(0,1)$, $\delta_A\in(0,r_{\mathcal C})$,
and $C_b>0$, which simultaneously preserves $D_k\le\delta_A<r_{\mathcal C}$
and drives $\norm{\gamma^k}\le\rho D_k$ to a uniform bound.\par
\emph{Local contraction.}
The update for $w^k$ is a perturbed Douglas--Rachford step for
$\mathcal B(\mathcal C)=(\mathcal C\times\mathcal Z)\cap\ran\mathcal B$.
Let $\Pi:=\Proj_{\ran\mathcal B}$ and $\Pi^\perp:=I-\Pi$. Since
$\Pi^\perp\mathcal B=0$, decomposing $w^{k+1}=\mathcal Bx^{k+1}+\bm\lambda^k/\rho$
along $\ran\mathcal B$ and its orthogonal complement yields
\begin{equation}\label{eq:copy-decomp}
w^{k+1}=\Pi\bm z^k+\Pi^\perp\bm\lambda^k/\rho+\Pi(w^{k+1}-\bm z^k).
\end{equation}
For $\rho>\max\{1,2L_f\}$, set $\tilde x^k:=x^{k+1}$ for the stationary
step and $\tilde x^k:=x^k$ for~\eqref{eq:copy-grad} (using
$\mathcal B^*\mathcal B=\tau_{\mathcal B}I$ from
Lemma~\ref{lem:isotropic-splitting}). Both updates and $\sigma_{\min}(\mathcal B)\ge 1$ yield
\begin{equation}\label{eq:copy-x-proj}
\rho\mathcal B^*(w^{k+1}-\bm z^k)=-\nabla f(\tilde x^k),\qquad
\norm{\Pi(w^{k+1}-\bm z^k)}\le\frac{\norm{\nabla f(\tilde x^k)}}{\rho}.
\end{equation}
Fix $k\ge 1$ with $D_k<r_{\mathcal C}$ and set
$v:=\Proj_{\mathcal C\times\mathcal Z}(w^k)=(y^k,w_z^k)$. Substituting
$\bm z^k=v-(0,\lambda^k/\rho)$ and
$\bm\lambda^k/\rho=w^k-\bm z^k=(w^k-v)+(0,\lambda^k/\rho)$
into~\eqref{eq:copy-decomp} gives
\[
w^{k+1}
=\underbrace{\Pi v+\Pi^\perp(w^k-v)}_{=:\,T_{\mathrm{DR}}w^k}
+\underbrace{(I-2\Pi)(0,\lambda^k/\rho)+\Pi(w^{k+1}-\bm z^k)}_{=:\,\zeta_k}.
\]
{Here the Douglas--Rachford step for $\mathcal C\times\mathcal Z$ and $\ran\mathcal B$ is}
{
\begin{equation*}\concepttag{DR}\label{eq:dr-step}
T_{\mathrm{DR}}w^k=w^k-v+\Pi(2v-w^k).
\end{equation*}}
{Since} $I-2\Pi$ is an
isometry, \eqref{eq:copy-x-proj} yields
$\norm{\zeta_k}\le(L_h+\norm{\nabla f(\tilde x^k)})/\rho$.\par
{}Take a fixed point $s=\mathcal By_*\in\mathcal B(\mathcal C)$ of $T_{\mathrm{DR}}$ with $\norm{w^k-s}=D_k$.
Using $\Pi s=s$ and $\Pi^\perp s=0$, we obtain the orthogonal decompositions
\[
T_{\mathrm{DR}}w^k-s=\Pi(v-s)+\Pi^\perp(w^k-v),\qquad
w^k-T_{\mathrm{DR}}w^k=\Pi^\perp(v-s)+\Pi(w^k-v).
\]
Using the decomposition $w^k-s=(v-s)+(w^k-v)$ gives
\begin{equation}\label{eq:dr-descent}
\begin{aligned}
&\norm{T_{\mathrm{DR}}w^k-s}^2+\norm{w^k-T_{\mathrm{DR}}w^k}^2\\
&\quad=\bigl(\norm{\Pi(v-s)}^2+\norm{\Pi^\perp(v-s)}^2\bigr)
 +\bigl(\norm{\Pi(w^k-v)}^2+\norm{\Pi^\perp(w^k-v)}^2\bigr)\\
&\quad=\norm{v-s}^2+\norm{w^k-v}^2
 =D_k^2+2\ip{w_y^k-y^k}{y_*-y^k}
 \le D_k^2+\frac{4D_k^3}{r_{\mathcal C}},
\end{aligned}
\end{equation}
where the last step applies~\eqref{eq:support-inequalities} to
$w_y^k-y^k\in N_{\mathcal C}(y^k)$ with $\norm{w_y^k-y^k}\le D_k$ and
$\norm{y^k-y_*}\le 2D_k$. To bound $D_k$ by $\norm{w^k-T_{\mathrm{DR}}w^k}$,
note that $[-A,I]\Pi=0$ and $\mathcal B^*\Pi^\perp=0$ give
\[
[-A,I]\Pi^\perp v=w_z^k-Ay^k,\qquad
\mathcal B^*\Pi(w^k-v)=w_y^k-y^k,
\]
where $\norm{\Pi^\perp v}=\dist(v,\ran\mathcal B)$ and
$\norm{w_y^k-y^k}=\dist(w^k,\mathcal C\times\mathcal Z)$. Since
$\norm{[-A,I]}=\norm{\mathcal B^*}=\norm{\mathcal B}$ and
$w^k-T_{\mathrm{DR}}w^k=\Pi^\perp v+\Pi(w^k-v)$ is an orthogonal sum,
\begin{equation}\label{eq:dr-error-bound}
D_k^2\le\norm{w^k-\mathcal By^k}^2
=\norm{w_z^k-Ay^k}^2+\norm{w_y^k-y^k}^2
\le\norm{\mathcal B}^2\norm{w^k-T_{\mathrm{DR}}w^k}^2.
\end{equation}
Combining~\eqref{eq:dr-descent} and~\eqref{eq:dr-error-bound} gives
$\norm{T_{\mathrm{DR}}w^k-s}^2\le(1-\norm{\mathcal B}^{-2}+4D_k/r_{\mathcal C})D_k^2$.
Setting $\delta_A:=r_{\mathcal C}/(8\norm{\mathcal B}^2)$ and
$\theta_A:=\sqrt{1-1/(2\norm{\mathcal B}^2)}$, whenever $D_k\le\delta_A$ we
obtain from
$D_{k+1}\le\norm{w^{k+1}-s}\le\norm{T_{\mathrm{DR}}w^k-s}+\norm{\zeta_k}$ that
\begingroup
\setlength{\abovedisplayskip}{5pt plus 1pt minus 2pt}
\setlength{\belowdisplayskip}{\abovedisplayskip}
\setlength{\abovedisplayshortskip}{\abovedisplayskip}
\setlength{\belowdisplayshortskip}{\abovedisplayskip}
\begin{equation}\label{eq:copy-D-raw}
\keyestimate{
D_{k+1}\le\theta_A D_k+\frac{L_h+\norm{\nabla f(\tilde x^k)}}{\rho}.
}
\end{equation}\endgroup\par
\emph{Uniform bounds.}
Take $Y=B_0$ if $\mathcal C$ is unbounded and
$Y=\max_{y\in\mathcal C}\norm{y}$ otherwise.
Choose $T:=Y+2\delta_A/(1-\theta_A)+1$ and
$H:=\max_{\mathcal C\cap\overline\B_T(0)}\varphi$ in~\conceptref{eq:initial-level}.
For $1\le k<J$ with $D_k\le\delta_A$, the nearest point $s=\mathcal By_*$
above satisfies $\norm{y_*-y^k}\le2\delta_A$ and $y^k\in K$.
Set $M_{\mathcal C}:=\max_{y\in K}\norm y+2\delta_A$,
$M_z:=\norm{\mathcal B}M_{\mathcal C}+3\delta_A+2L_h$,
$R_x:=M_{\mathcal C}+2(M_z+\norm{\nabla f(0)})$,
$G_x:=\norm{\nabla f(0)}+L_f R_x$, and $C_b:=L_h+G_x$.
Applying $(\mathcal B^*\mathcal B)^{-1}$ to~\eqref{eq:copy-x-proj} with
$\sigma_{\min}(\mathcal B)\ge 1$ and
$\norm{\nabla f(\tilde x^k)}\le\norm{\nabla f(0)}+L_f\norm{\tilde x^k}$, whenever
$\rho>\max\{1,2L_f\}$ and $\norm{\bm z^k-\bm\lambda^k/\rho}\le M_z$ we obtain
\[
\norm{x^{k+1}}
\le\norm{\bm z^k-\bm\lambda^k/\rho}+\frac{\norm{\nabla f(\tilde x^k)}}{\rho}
\le M_z+\norm{\nabla f(0)}+\tfrac12\norm{\tilde x^k}
\le\tfrac12\bigl(R_x+\norm{\tilde x^k}\bigr).
\]
Hence $\norm{x^{k+1}}\le R_x$ and $\norm{\nabla f(\tilde x^k)}\le G_x$ both for the
stationary update ($\tilde x^k=x^{k+1}$) and for~\eqref{eq:copy-grad} whenever
$\norm{x^k}\le R_x$ ($\tilde x^k=x^k$). For $1\le k<J$ with $D_k\le\delta_A$,
$\norm{w^k}\le\norm{\mathcal B}M_{\mathcal C}+\delta_A$ and
$\norm{w^k-\bm z^k}=\norm{\bm\lambda^k}/\rho\le\delta_A+L_h$ imply
$\norm{\bm z^k-\bm\lambda^k/\rho}=\norm{w^k-2(w^k-\bm z^k)}\le M_z$, so
\eqref{eq:copy-D-raw} gives $D_{k+1}\le\theta_A D_k+C_b/\rho$ whenever
$D_k\le\delta_A$ and $\norm{x^k}\le R_x$.\par
Set $\beta_A:=\delta_A/2$ and choose
$\rho_b>\max\bigl\{1,\,2L_f,\,\mu_h,\,2(H_0+G_x)/\delta_A,\,C_b/((1-\theta_A)\delta_A)\bigr\}$.
For any $\rho\ge\rho_b$, at $k=0$ we have $\bm z^0-\mathcal By^0=(0,z^0-Ay^0)$
(by Lemma~\ref{lem:isotropic-splitting} in the gradient case), so
\eqref{eq:copy-basin} and $\norm{\bm\lambda^0}\le\norm{\gamma^0}+\norm{\lambda^0}$
yield $\norm{\bm z^0-\mathcal By^0}+\norm{\bm\lambda^0}/\rho\le\beta_A+H_0/\rho\le\delta_A$
and thus $\norm{\bm z^0-\bm\lambda^0/\rho}\le\norm{\mathcal By^0}+\delta_A\le M_z$.
Since $\norm{x^0}=\norm{y^0}\le M_{\mathcal C}\le R_x$ for~\eqref{eq:copy-grad},
the one-step bound gives $\norm{x^1}\le R_x$ and $\norm{\nabla f(\tilde x^0)}\le G_x$,
and subtracting $\mathcal By^0$ in~\eqref{eq:copy-decomp} yields
\[
D_1\le\norm{w^1-\mathcal By^0}
\le\norm{\bm z^0-\mathcal By^0}+\frac{\norm{\bm\lambda^0}}{\rho}+\frac{G_x}{\rho}
\le\beta_A+\frac{H_0+G_x}{\rho}\le\delta_A.
\]
As $C_b/\rho\le(1-\theta_A)\delta_A$, induction maintains
$D_k\le\delta_A<r_{\mathcal C}$, $\norm{x^k}\le R_x$,
and~\eqref{eq:copy-D-recursion} through step $J$.
For $k<J$, $D_{k+1}\le\delta_A$ ensures a unique projection
$y^{k+1}$. The bounds on $x^{k+1}$ and $\bm\lambda^k/\rho$ also bound
$w^{k+1}$ and $\bm z^{k+1}$. Iterating~\eqref{eq:copy-D-recursion} yields
\[
 \norm{\gamma^k}\le \rho D_k
 \le \rho\theta_A^{k-1}\delta_A+\frac{C_b}{1-\theta_A}
 \qquad(1\le k\le J).
\]
Let $j_0$ be the least $j\ge1$ with $\rho\theta_A^{j-1}\delta_A\le1$ and set
$k_0:=j_0+2$. Since $0<\theta_A<1$, $k_0=\mathcal O(\log\rho)$.
For $k\ge j_0$, $\rho\theta_A^{k-1}\delta_A\le1$ and $\norm{\lambda^k}\le L_h$ give
\[
 \norm{\bm\lambda^k}\le \norm{\gamma^k}+\norm{\lambda^k}
 \le R:=L_h+1+\frac{C_b}{1-\theta_A}
 \qquad(k_0-2\le k\le J).
\]
It remains to show that $J>k_0$ by bounding $\norm{y^j-y^0}$ for $1\le j\le\min\{J,k_0\}$.
The bound on $\norm{w^{k+1}-s}$ preceding~\eqref{eq:copy-D-raw} gives
$\norm{w^{k+1}-w^k}\le (1+\theta_A)D_k+C_b/\rho$.
Since $\norm{y^j-w_y^j}\le D_j$, summing the geometric bound on $D_k$
for $1\le j\le\min\{J,k_0\}$ yields
\[
 \norm{y^j-y^0}\le D_j+\delta_A+\sum_{k=1}^{j-1}\norm{w^{k+1}-w^k}
 \le \frac{2\delta_A(1-\theta_A^j)}{1-\theta_A}
      +\frac{(2j-1)C_b}{(1-\theta_A)\rho}.
\]
The last term is $\mathcal O((\log\rho)/\rho)$. Increasing $\rho_b$ makes this term at most one,
so $\norm{y^j}\le T$ and $\varphi(y^j)\le H$ for all such $j$. Hence $J>k_0$.
\end{proof}
Using the uniform bounds from
Lemma~\ref{lem:multiplier-bounded}, we next verify the first-order
relations~\eqref{eq:first-order-relations} together with $\mathcal O(1/\rho)$
bounds on all primal increments and residuals.\par
\begin{lemma}[First-order error and small-step bounds]\label{lem:first-order-bounds}
Under Assumption~\ref{ass:standing}, for each splitting and
$x$-update rule in Theorem~\ref{thm:main-admm} there exist uniform constants $\rho_1\ge\rho_b$,
$L_e\ge 0$, and $C_1>0$ such that, for every fixed $\rho\ge\rho_1$, every
initialization specified in Theorem~\ref{thm:main-admm}, and all
$k_0(\rho)\le k<J$,
the first-order relations~\eqref{eq:first-order-relations} hold with
\begin{equation}\label{eq:first-order-bounds}
\norm{e^{k+1}}\le L_e\norm{\Delta x^k},\qquad
\norm{\xi^{k+1}}+\rho\bigl(\norm{\Delta x^k}+\norm{\Delta z^k}
+\norm{r^k}+\norm{\tilde r^k}\bigr)\le C_1.
\end{equation}
\end{lemma}
\begin{proof}
Work in the unified two-block notation for $k_0(\rho)\le k<J$.
By Lemma~\ref{lem:multiplier-bounded}, $\norm{\lambda^j}\le R$ for
$k-2\le j\le k+1$, so $\rho\norm{r^k}=\norm{\lambda^k-\lambda^{k-1}}\le 2R$ and
$\norm{\lambda^k+\rho r^k}\le 3R$. Set
$G_0:=\max_{u\in\conv(K_x)}\norm{\nabla f(u)}$ and
$M_g:=G_0+3R\norm{\mathcal B}$. Since
$\lambda^{k+1}\in\partial\mathcal H(z^{k+1})$ already holds,
$\tilde r^k=r^k+\mathcal B\Delta x^k$, $\Delta z^k=\tilde r^k-r^{k+1}$, and
$\xi^{k+1}=-\mathcal B^*(\lambda^k+\rho\tilde r^k)+e^{k+1}$, it suffices to
verify the first-block relation in~\eqref{eq:first-order-relations} together
with uniform bounds $\norm{e^{k+1}}\le L_e\norm{\Delta x^k}$ and
$\rho\norm{\Delta x^k}\le C_x$ across the three types of $x$-updates:
\begin{enumerate}[label=\textup{(\roman*)},nosep]
\item \emph{Stationary $x$-updates (both splittings).}
The first-block inclusion in~\eqref{eq:first-order-relations} holds by
definition with $e^{k+1}=0$. Moreover,
$\mathcal L_\rho(x^{k+1},z^k,\lambda^k)\le\mathcal L_\rho(x^k,z^k,\lambda^k)$
follows from nonincrease
(Section~\ref{sec:splittings}) for~\conceptref{eq:partial-splitting} and from strong
convexity of
the $x$-subproblem for $\rho\ge\rho_b>2L_f$ in~\conceptref{eq:full-splitting}.
Expanding
$\tfrac{\rho}{2}\norm{\mathcal B\Delta x^k+r^k}^2-\tfrac{\rho}{2}\norm{r^k}^2
=\tfrac{\rho}{2}\norm{\mathcal B\Delta x^k}^2+\rho\ip{r^k}{\mathcal B\Delta x^k}$
gives
\[
\frac{\rho}{2}\norm{\mathcal B\Delta x^k}^2
\le f(x^k)-f(x^{k+1})-\ip{\lambda^k+\rho r^k}{\mathcal B\Delta x^k}
\le M_g\norm{\Delta x^k},
\]
so $\rho\norm{\Delta x^k}\le 2\sigma^{-2}M_g$ since
$\sigma_{\min}(\mathcal B)=\sigma>0$.\par
\item \emph{Projected and Euclidean gradient steps~\eqref{eq:direct-pg}
and~\eqref{eq:copy-grad}.}
With $\mathcal B^*\mathcal B=\tau_{\mathcal B}I$ from
Lemma~\ref{lem:isotropic-splitting}, both updates minimize
$\ip{g^k}{x-x^k}+\tfrac{\rho\tau_{\mathcal B}}{2}\norm{x-x^k}^2$ over
$x\in\dom\mathcal F$ ($\mathcal C$ for~\eqref{eq:direct-pg}, $\R^n$
for~\eqref{eq:copy-grad}), where
$g^k=\nabla f(x^k)+\mathcal B^*(\lambda^k+\rho r^k)$ satisfies
$\norm{g^k}\le M_g$. Comparing $x^{k+1}$ with $x^k$ gives
$\tfrac{\rho\tau_{\mathcal B}}{2}\norm{\Delta x^k}^2\le-\ip{g^k}{\Delta x^k}\le M_g\norm{\Delta x^k}$,
hence $\rho\norm{\Delta x^k}\le 2\tau_{\mathcal B}^{-1}M_g$.
First-order optimality
$0\in g^k+\rho\mathcal B^*\mathcal B\Delta x^k+N_{\dom\mathcal F}(x^{k+1})
=\nabla f(x^k)+\mathcal B^*(\lambda^k+\rho\tilde r^k)+N_{\dom\mathcal F}(x^{k+1})$
yields~\eqref{eq:first-order-relations} with
$e^{k+1}=\nabla f(x^{k+1})-\nabla f(x^k)$, so
$\norm{e^{k+1}}\le L_f\norm{\Delta x^k}$.\par
\item \emph{Manifold retraction step~\eqref{eq:direct-retraction}.}
With $g^k$ as in~\textup{(ii)}, let $P_x$ be the orthogonal projection onto
$N_{\mathcal C}(x)$ and set $v^k:=-\alpha(I-P_{x^k})g^k$ and
$n^k:=-P_{x^k}g^k$, so
$\rho\tau_{\mathcal B}\norm{v^k},\,\norm{n^k}\le\norm{g^k}\le M_g$.
Compactness of $K$ and the $C^2$ retraction properties at the zero
section
\citep[Appendix~B, proof of Lemma~2.4, eq.~(B.4)]{BoumalAbsilCartis2019}
give a uniform $c_{\rm ret}>0$ with
$\norm{\Delta x^k-v^k}\le c_{\rm ret}\norm{v^k}^2$ once $\rho\ge\rho_1$ ensures
$\norm{v^k}\le\min\{1,\,1/(2c_{\rm ret})\}$. Hence
$\tfrac{1}{2}\norm{v^k}\le\norm{\Delta x^k}\le\tfrac{3}{2}\norm{v^k}$, so
$\rho\norm{\Delta x^k}\le\tfrac{3}{2}\tau_{\mathcal B}^{-1}M_g$ and
$\norm{v^k}\le 2\norm{\Delta x^k}$. Since $x\mapsto P_x$ is $C^1$ on
$\mathcal C$ and $x^k,x^{k+1}$ lie in the compact set $K_x\cap\mathcal C$, $\norm{P_{x^{k+1}}-P_{x^k}}\le c_P\norm{\Delta x^k}$ for a
uniform $c_P>0$. Setting
$\xi^{k+1}:=\nabla f(x^{k+1})+P_{x^{k+1}}n^k\in\partial\mathcal F(x^{k+1})$ and
substituting $g^k+\rho\tau_{\mathcal B}v^k+n^k=0$
into~\eqref{eq:first-order-relations} gives the following expression for the first-order error
\[
e^{k+1}=\nabla f(x^{k+1})-\nabla f(x^k)+(P_{x^{k+1}}-P_{x^k})n^k
+\rho\tau_{\mathcal B}(\Delta x^k-v^k),
\]
whence
$\norm{e^{k+1}}\le\bigl(L_f+(c_P+2c_{\rm ret})M_g\bigr)\norm{\Delta x^k}$.
\end{enumerate}
Combining these bounds with $\tilde r^k=r^k+\mathcal B\Delta x^k$,
$\Delta z^k=\tilde r^k-r^{k+1}$, and~\eqref{eq:first-order-relations} yields
\eqref{eq:first-order-bounds} for a uniform constant $C_1$ depending only on
$C_x,R,L_e,\norm{\mathcal B}$.
\end{proof}
\section{\texorpdfstring{{Convergence Analysis}}{Convergence Analysis}}\label{sec:convergence}
{We first control the cumulative increase in the augmented
Lagrangian due to the multiplier updates up to any index $N<J$,
where $J$ is the first exit time from $K$ as defined in~\conceptref{eq:exit}.
We then use the cumulative estimate to rule out a finite exit. The resulting square-summability
proves Theorem~\ref{thm:main-admm} and ensures that the local small-residual
estimate eventually applies at every step, yielding the single-step descent
used to prove Theorem~\ref{thm:linear}.}\par
\subsection{Inherited graph subtransversality and prox-regularity}\label{sec:two-facts}
To analyze all schemes in Theorem~\ref{thm:main-admm} uniformly,
we work in the two-block representation of Section~\ref{sec:bounds} (with
$\sigma=\sigma_{\min}(\mathcal B)>0$ and all constants fixed on the uniform
bounded region from Lemmas~\ref{lem:multiplier-bounded}
and~\ref{lem:first-order-bounds}). Define the two-block graph sets
\[
\begin{aligned}
\Gamma_{\mathcal B}
&:=\gph\partial\mathcal F\times\gph\partial\mathcal H
 =\bigl\{(x,\xi,z,\lambda):\ \xi\in\partial\mathcal F(x),\ \lambda\in\partial\mathcal H(z)\bigr\},\\
\Gamma_{\mathcal B,0}
&:=\bigl\{(x,\xi,z,\lambda)\in\Gamma_{\mathcal B}:\ \mathcal Bx=z\bigr\}.
\end{aligned}
\]
Both block objectives are continuous on their closed
domains, so their limiting subdifferentials have closed graphs
\citep[Proposition~8.7]{RockafellarWets1998}.
Both splittings have two further properties.\par
\paragraph{Transfer of~\conceptref{eq:eb}.}
At every splitting KKT graph point
$\bar p=(\bar x,\bar\xi,\mathcal B\bar x,\bar\lambda)\in\Gamma_{\mathcal B,0}$
satisfying $\bar\xi+\mathcal B^*\bar\lambda=0$, there exist constants
$\kappa_{\mathcal B},\delta_{\mathcal B}>0$ such that
\begin{equation*}\concepttag{B}\label{eq:eb-two-block}
\dist\bigl(p,\Gamma_{\mathcal B,0}\bigr)
\le \kappa_{\mathcal B}\norm{\mathcal Bx-z}
\qquad\text{for all }p=(x,\xi,z,\lambda)\in\Gamma_{\mathcal B}\cap\B_{\delta_{\mathcal B}}(\bar p).
\end{equation*}
Indeed, we obtain~\conceptref{eq:eb-two-block} by applying~\conceptref{eq:eb} to the
corresponding tuple in $\Gamma$ (for $\delta_{\mathcal B}$ sufficiently small)
and lifting the resulting feasible graph point back to $\Gamma_{\mathcal B,0}$:
\begin{itemize}[leftmargin=*,nosep]
\item \emph{Partial splitting~\conceptref{eq:partial-splitting}.}
For $p=(x,\xi,z,\lambda)\in\Gamma_{\mathcal B}$, setting $n:=\xi-\nabla f(x)$
gives $(x,n,z,\lambda)\in\Gamma$ (with $\bar p$ mapping into $\Gamma_\star$).
By~\conceptref{eq:eb}, choose
$(\widehat x,\widehat n,A\widehat x,\widehat\lambda)\in\Gamma\cap\mathcal E$
at distance at most $\kappa\norm{Ax-z}$ from $(x,n,z,\lambda)$. Setting
$\widehat\xi:=\nabla f(\widehat x)+\widehat n$ yields
$\widehat p:=(\widehat x,\widehat\xi,A\widehat x,\widehat\lambda)\in\Gamma_{\mathcal B,0}$,
and global $L_f$-Lipschitz continuity of $\nabla f$ gives
$\norm{\widehat\xi-\xi}\le\norm{\widehat n-n}+L_f\norm{\widehat x-x}$, proving~\conceptref{eq:eb-two-block}.\par
\item \emph{Full splitting~\conceptref{eq:full-splitting}.}
Writing the second block as $(y,z)$ and multiplier as $(\gamma,\lambda)$, we
have $(y,\gamma,z,\lambda)\in\Gamma$ (with $\bar p$ mapping into
$\Gamma_\star$ since $\bar y=\bar x$) and
$\norm{Ay-z}\le\norm{Ax-z}+\norm{A}\norm{x-y}$. By~\conceptref{eq:eb}, there exists
a feasible point
$(\widehat y,\widehat\gamma,A\widehat y,\widehat\lambda)\in\Gamma\cap\mathcal E$
at distance at most $\kappa\norm{Ay-z}$ from $(y,\gamma,z,\lambda)$. Setting
$\widehat x:=\widehat y$ and $\widehat\xi:=\nabla f(\widehat y)$ defines
$\widehat p:=(\widehat x,\widehat\xi,(\widehat y,A\widehat y),(\widehat\gamma,\widehat\lambda))\in\Gamma_{\mathcal B,0}$
with $\norm{\widehat x-x}\le\norm{\widehat y-y}+\norm{y-x}$ and
$\norm{\widehat\xi-\xi}\le L_f\norm{\widehat x-x}$, proving~\conceptref{eq:eb-two-block}.\par
\item \emph{Auxiliary block from Lemma~\ref{lem:isotropic-splitting}.}
When the zero-cost coordinate $(u,\lambda_u)$ is appended (with
$\lambda_u=0$ on $\Gamma_{\mathcal B}$, and additionally $u=K_{\mathcal B}x$ on
$\Gamma_{\mathcal B,0}$), applying the
construction above to the unaugmented components and setting
$\widehat u:=K_{\mathcal B}\widehat x$ and $\widehat\lambda_u:=0$ preserves
membership in $\Gamma_{\mathcal B,0}$ with
$\norm{\widehat u-u}\le\norm{K_{\mathcal B}x-u}+\norm{K_{\mathcal B}}\norm{\widehat x-x}$,
so~\conceptref{eq:eb-two-block} persists.
\end{itemize}
\paragraph{Uniform prox-regularity.}
By Lemmas~\ref{lem:multiplier-bounded} and~\ref{lem:first-order-bounds},
for all $\rho\ge\rho_1$ and all $k_0(\rho)<k\le J$,
\[
(x^k,z^k)\in K_{\rm pr},\qquad
\norm{\xi^k},\,\norm{\lambda^{k-1}},\,\norm{\lambda^k}\le R_0:=\max\{R,C_1\}.
\]
With $K_{\rm pr}=K_x\times K_z$, define the expanded truncated graphs
\[
\begin{aligned}
\mathcal G_{\mathcal F}
&:=\bigl\{(x,\xi)\in\gph\partial\mathcal F:\ x\in K_x+\B,\ \norm{\xi}\le R_0+1\bigr\},\\
\mathcal G_{\mathcal H}
&:=\bigl\{(z,\lambda)\in\gph\partial\mathcal H:\ z\in K_z+\B,\ \norm{\lambda}\le R_0+1\bigr\}.
\end{aligned}
\]
The normals represented in the truncated graphs, namely
$n=\xi-\nabla f(x)$ in the partial splitting and $\gamma$ in the full
splitting, have norm at most
$R_n:=R_0+1+\max_{u\in K_x+\B}\norm{\nabla f(u)}$.
By~\eqref{eq:support-inequalities} and $L_f$-smoothness of $f$, there exist
uniform constants $c_{\mathcal F},c_{\mathcal H}\ge 0$ (e.g.,
$c_{\mathcal F}=L_f/2+R_n/(2r_{\mathcal C})$ when
$\mathcal F=f+\delta_{\mathcal C}$ and
$c_{\mathcal H}=\max\{\mu_h/2,\,R_n/(2r_{\mathcal C})\}$ when
$\mathcal H(y,z)=\delta_{\mathcal C}(y)+h(z)$) such that
\begin{equation*}\concepttag{Q}\label{eq:uniform-q}
\begin{alignedat}{2}
&F(u')\ge F(u)+\ip{g}{u'-u}-c_F\norm{u'-u}^2,
&\quad &{\forall}\,(u,g)\in\mathcal G_F,\ u'\in\dom F,\\
&\ip{g'-g}{u'-u}\ge -2c_F\norm{u'-u}^2,
&\quad &{\forall}\,(u,g),(u',g')\in\mathcal G_F,
\end{alignedat}
\qquad F\in\{\mathcal F,\mathcal H\}.
\end{equation*}\par
\subsection{\texorpdfstring{Controlling dual ascent via graph subtransversality}{Controlling dual ascent via graph subtransversality}}\label{sec:one-step}
{Write $\Delta_k:=\bigl(\norm{\Delta x^k}^2+\norm{\Delta z^k}^2\bigr)^{1/2}$
for the length of the primal step.}\par
\begin{lemma}[{Change in the augmented Lagrangian}]\label{lem:one-step-estimates}
Set \mbox{$c_0:=\tfrac12\min\{1,\sigma^2\}$} {and
$c_1:=\max\{c_{\mathcal F}+L_e,\,c_{\mathcal H}\}$. For all
$\rho\ge\rho_1$ and $k_0(\rho)<k<J$,}
\begin{equation}\label{eq:al-sum}
\frac{1}{\rho}\bigl(\mathcal L_\rho(x^k,z^k,\lambda^k)-\mathcal L_\rho(x^{k-1},z^{k-1},\lambda^{k-1})\bigr)
\le -\Bigl(c_0-\frac{c_1}{\rho}\Bigr)\Delta_{k-1}^2+\norm{r^k}^2.
\end{equation}
\end{lemma}
\begin{proof}
By~\conceptref{eq:uniform-q}, \eqref{eq:first-order-relations},
\eqref{eq:first-order-bounds}, and the identity
$\tfrac12(\norm{u}^2-\norm{v}^2)=\ip{u}{u-v}-\tfrac12\norm{u-v}^2$,
\begin{equation}\label{eq:al-changes}
\begin{aligned}
\mathcal L_\rho(x^k,z^{k-1},\lambda^{k-1})-\mathcal L_\rho(x^{k-1},z^{k-1},\lambda^{k-1})
&\le \ip{\xi^k+\mathcal B^*\lambda^{k-1}}{\Delta x^{k-1}}
     +c_{\mathcal F}\norm{\Delta x^{k-1}}^2\\
&\quad +\frac{\rho}{2}\bigl(\norm{\tilde r^{k-1}}^2-\norm{r^{k-1}}^2\bigr)\\
&\le -\frac{\rho}{2}\norm{\mathcal B\Delta x^{k-1}}^2
     +(c_{\mathcal F}+L_e)\norm{\Delta x^{k-1}}^2,\\[4pt]
\mathcal L_\rho(x^k,z^k,\lambda^{k-1})-\mathcal L_\rho(x^k,z^{k-1},\lambda^{k-1})
&\le \ip{\lambda^k-\lambda^{k-1}}{\Delta z^{k-1}}
     +c_{\mathcal H}\norm{\Delta z^{k-1}}^2\\
&\quad +\frac{\rho}{2}\bigl(\norm{r^k}^2-\norm{\tilde r^{k-1}}^2\bigr)\\
&= -\Bigl(\frac{\rho}{2}-c_{\mathcal H}\Bigr)\norm{\Delta z^{k-1}}^2,\\[4pt]
\mathcal L_\rho(x^k,z^k,\lambda^k)-\mathcal L_\rho(x^k,z^k,\lambda^{k-1})
&= {\rho\norm{r^k}^2}.
\end{aligned}
\end{equation}
Summing~\eqref{eq:al-changes} and using
$\norm{\mathcal B\Delta x^{k-1}}^2\ge\sigma^2\norm{\Delta x^{k-1}}^2$ gives {\eqref{eq:al-sum}.}
\end{proof}
{The dual ascent $\norm{r^k}^2$ in~\eqref{eq:al-sum} can offset primal descent.
For nonsmooth $\mathcal H$, the inclusions
$\lambda^j\in\partial\mathcal H(z^j)$ for $j=k-1,k$ need not bound
$\norm{\lambda^k-\lambda^{k-1}}=\rho\norm{r^k}$ by a multiple of $\norm{\Delta z^{k-1}}$.}\par
\begingroup
\setlength{\abovedisplayskip}{4pt plus 1pt minus 1pt}
\setlength{\belowdisplayskip}{\abovedisplayskip}
\setlength{\belowdisplayshortskip}{\abovedisplayskip}
\setlength{\jot}{2pt}
{The intermediate residual links the two consecutive primal steps.}
Set $\Delta\tilde r^k:=\tilde r^k-\tilde r^{k-1}$
and $\Delta e^k:=e^{k+1}-e^k$.
The definitions in~\eqref{eq:primal-increments}--\eqref{eq:residuals}
and the difference of consecutive $x$-step conditions in~\eqref{eq:first-order-relations} give
\begin{subequations}\label{eq:index-identities}
\begin{gather}
\tikz[overlay]{%
  \fill[EquationBlue!5] (-18pt,1.18em) rectangle (21.2em,-2.18em);
  \draw[EquationBlue!80,line width=1.4pt] (-18pt,1.18em)--(-18pt,-2.18em);}%
\tilde r^k=\mathcal B\Delta x^k+r^k,\qquad
\Delta\tilde r^k=\mathcal B\Delta x^k-\Delta z^{k-1},\label{eq:residual-identities}\\*
\mathcal B^*(\rho\Delta\tilde r^k+\lambda^k-\lambda^{k-1})
=-(\xi^{k+1}-\xi^k)+\Delta e^k.\label{eq:stationarity-difference}
\end{gather}
\end{subequations}
{Expanding $\rho\ip{\Delta\tilde r^k}{\tilde r^k}$ using~\eqref{eq:index-identities}
and $\rho r^k=\lambda^k-\lambda^{k-1}$ pairs $\xi^{k+1}-\xi^k$ with $\Delta x^k$
and $\lambda^k-\lambda^{k-1}$ with $\Delta z^{k-1}$.
Prox-regularity~\conceptref{eq:uniform-q} and the error bound~\eqref{eq:first-order-bounds}
then bound the change in $\norm{\tilde r^k}^2$ from above, retaining the descent term
$-\norm{\Delta\tilde r^k}^2$ (see~\eqref{eq:intermediate-residual-identity}--\eqref{eq:r-tilde-change}).}\par
{To exploit this term, we seek to bound $\norm{r^k}^2$ by
$\Delta_{k-1}^2$ and $\norm{\Delta\tilde r^k}^2$.}
For $\rho\ge\rho_1$ and $k_0(\rho)<k<J$,
{\eqref{eq:residual-identities}, \eqref{eq:first-order-bounds} and
$\sigma_{\min}(\mathcal B)=\sigma$ give}
\begin{equation}\label{eq:dx-de-bounds}
\norm{\Delta x^k}^2
\le\sigma^{-2}\norm{\mathcal B\Delta x^k}^2
\le 2\sigma^{-2}\bigl(\Delta_{k-1}^2+\norm{\Delta\tilde r^k}^2\bigr),
\qquad
\norm{\Delta e^k}^2
\le c_e\bigl(\Delta_{k-1}^2+\norm{\Delta\tilde r^k}^2\bigr),
\end{equation}
where $c_e:=2L_e^2(1+2\sigma^{-2})$.\endgroup\par
{Since $r^k=\tilde r^k-\Delta\tilde r^k-\Delta z^{k-1}$, bounding
$\rho\norm{r^k}^2$ reduces to estimating $\ip{\lambda^k-\lambda^{k-1}}{\tilde r^k}$.}
When $\rho$ is large and $\rho\norm{\tilde r^{k-1}}$ is small, compactness places
$(x^k,\xi^k,z^{k-1},\lambda^{k-1})$ near a KKT graph point. Graph subtransversality~\conceptref{eq:eb-two-block}
{then gives a feasible pair $(\widehat x,\mathcal B\widehat x)$ by perturbing the two points and
their subgradients by $\mathcal O(\norm{\tilde r^{k-1}})$. Thus
$\tilde r^k=\mathcal B(x^{k+1}-\widehat x)-(z^k-\mathcal B\widehat x)$
has the same form as $\Delta\tilde r^k$ in~\eqref{eq:residual-identities},
allowing us to apply~\conceptref{eq:uniform-q} to both blocks.}\par
\begingroup
\setlength{\abovedisplayskip}{6pt plus 2pt minus 3pt}
\setlength{\belowdisplayskip}{\abovedisplayskip}
\begin{lemma}[Local estimate on small-residual steps]\label{lem:local-small-residual}
Under Assumptions~\ref{ass:standing} and~\ref{ass:eb}, there exists
a uniform threshold $\delta_0>0$ with the following property: for every
$\eta>0$, there exist uniform constants $C_\eta>0$ and $\rho_\eta\ge\rho_1$
such that, for all $\rho\ge\rho_\eta$ and $k_0(\rho)<k<J$,
\begingroup
\setlength{\abovedisplayskip}{4pt plus 1pt minus 2pt}
\setlength{\belowdisplayskip}{\abovedisplayskip}
\setlength{\belowdisplayshortskip}{\abovedisplayskip}
\begin{equation}\label{eq:local-small-residual}
\keyestimate{
\rho\norm{\tilde r^{k-1}}\le\delta_0
\quad\Longrightarrow\quad
\norm{r^k}^2\le\eta\Delta_{k-1}^2+C_\eta\norm{\Delta\tilde r^k}^2.
}
\end{equation}\endgroup
\end{lemma}
\begin{proof}
\setlength{\baselineskip}{12.8pt}
\setlength{\abovedisplayskip}{3.5pt plus 1pt minus 1pt}
\setlength{\belowdisplayskip}{\abovedisplayskip}
\setlength{\belowdisplayshortskip}{\abovedisplayskip}
\setlength{\jot}{1.5pt}
{\emph{Step 1: Reducing to $\ip{\lambda^k-\lambda^{k-1}}{\tilde r^k}$.}
Set $s_k:=\bigl(\norm{r^k}^2+\Delta_{k-1}^2+\norm{\Delta\tilde r^k}^2\bigr)^{1/2}$.
By~\eqref{eq:residual-identities},
$r^k=\tilde r^{k-1}-\Delta z^{k-1}=\tilde r^k-\Delta\tilde r^k-\Delta z^{k-1}$.
Using $\lambda^k-\lambda^{k-1}=\rho r^k$, we obtain}
\[
{\begin{aligned}
\rho\norm{r^k}^2
&=\ip{\lambda^k-\lambda^{k-1}}{r^k}\\
&=\ip{\lambda^k-\lambda^{k-1}}{\tilde r^k}
 -\ip{\lambda^k-\lambda^{k-1}}{\Delta\tilde r^k}
 -\ip{\lambda^k-\lambda^{k-1}}{\Delta z^{k-1}}.
\end{aligned}}
\]
{Cauchy--Schwarz and~\conceptref{eq:uniform-q} for
$(z^k,\lambda^k)$ and $(z^{k-1},\lambda^{k-1})$ give, respectively,}
\[
{\begin{aligned}
-\ip{\lambda^k-\lambda^{k-1}}{\Delta\tilde r^k}
&\le \norm{\lambda^k-\lambda^{k-1}}\norm{\Delta\tilde r^k}
= \rho\norm{r^k}\norm{\Delta\tilde r^k}
\le \rho s_k\norm{\Delta\tilde r^k},\\
-\ip{\lambda^k-\lambda^{k-1}}{\Delta z^{k-1}}
&\le 2c_{\mathcal H}\norm{\Delta z^{k-1}}^2
\le 2c_{\mathcal H}\Delta_{k-1}^2
\le 2c_{\mathcal H}s_k^2.
\end{aligned}}
\]
{Substituting these two bounds yields}
\begin{equation}\label{eq:dual-reduction}
{\rho\norm{r^k}^2
\le\ip{\lambda^k-\lambda^{k-1}}{\tilde r^k}
+\rho\norm{\Delta\tilde r^k}s_k+2c_{\mathcal H}s_k^2.}
\end{equation}\par
{\emph{Step 2: Constructing a feasible corrected graph point via~\conceptref{eq:eb-two-block}.}
{The intermediate point $p_k:=(x^k,\xi^k,z^{k-1},\lambda^{k-1})$
satisfies both subgradient inclusions, with feasibility residual $\tilde r^{k-1}$.
To apply~\conceptref{eq:eb-two-block} uniformly, consider the compact set}}
\[
\mathcal D:=\bigl\{(x,\xi,z,\lambda)\in\Gamma_{\mathcal B}:\
(x,z)\in K_{\rm pr},\ \norm{\xi}\le R_0,\ \norm{\lambda}\le R_0\bigr\},
\]
{which contains $p_k$ for all $\rho\ge\rho_1$
and $k_0(\rho)<k<J$ (Lemmas~\ref{lem:multiplier-bounded} and~\ref{lem:first-order-bounds}).
Cover the KKT graph points in $\mathcal D$ by finitely many open balls
$\B_{\delta_{\mathcal B}}(\bar p)$ on which~\conceptref{eq:eb-two-block} holds, let
$V$ be their union, and choose $\kappa_{\mathcal B}\ge 1$ dominating their
constants. Since
$\psi(x,\xi,z,\lambda):=\norm{\mathcal Bx-z}+\norm{\xi+\mathcal B^*\lambda}$
vanishes on $\mathcal D$ only at splitting KKT graph points,
$\psi_0:=\min_{\mathcal D\setminus V}\psi>0$ (taking $\psi_0:=1$ if
$\mathcal D\setminus V=\emptyset$). Set $\delta_0:=\psi_0/(3+\norm{\mathcal B})$.
Once $\rho\ge\max\{\rho_1,1,L_eC_1/\delta_0,\kappa_{\mathcal B}\delta_0\}$,
\eqref{eq:first-order-bounds} gives $\norm{e^k}\le\delta_0$, so
$\rho\norm{\tilde r^{k-1}}\le\delta_0$ and~\eqref{eq:first-order-relations} imply}
\[
\psi(p_k)
=\norm{\tilde r^{k-1}}+\norm{-\rho\mathcal B^*\tilde r^{k-1}+e^k}
\le(1+\norm{\mathcal B})\rho\norm{\tilde r^{k-1}}+\norm{e^k}
\le(2+\norm{\mathcal B})\delta_0<\psi_0.
\]
{Hence $p_k\in V$, and~\conceptref{eq:eb-two-block} {gives a feasible graph point
$\widehat p$ close to $p_k$. We use $\widehat p$ to compare the two consecutive
intermediate points $p_k$ and $p_{k+1}$.}}
\begin{equation}\label{eq:corrected-point}
\begin{tikzpicture}[x=1pt,y=1pt,baseline=(current bounding box.center),
    inner sep=1.5pt,outer sep=0pt,font=\small,text=black,
    edge/.style={draw=EquationBlue,line width=.65pt,-{Stealth[length=4.5pt,width=4pt]}}]
  \colorlet{ConceptRed}{black}
  \node (prev) at (-123,0) {$p_k=(x^k,\xi^k,z^{k-1},\lambda^{k-1})$};
  \node (next) at (123,0) {$p_{k+1}=(x^{k+1},\xi^{k+1},z^k,\lambda^k)$};
  \node (hat) at (0,-44)
    {$\widehat p=(\widehat x,\widehat\xi,\mathcal B\widehat x,\widehat\lambda)\in\Gamma_{\mathcal B,0}$};
  \draw[edge] (prev.east)--node[above,font=\footnotesize]{one ADMM step}(next.west);
  \draw[edge,dashed] (prev.south)--([xshift=-25pt]hat.north);
  \draw[edge,dashed] ([xshift=25pt]hat.north)--(next.south);
  \node[anchor=east,align=center] at (-82,-36)
    {Graph ST~\conceptref{eq:eb-two-block}\\
     $\norm{\widehat p-p_k}\le\kappa_{\mathcal B}\norm{\tilde r^{k-1}}$};
  \node[anchor=west,align=center] at (82,-36)
    {Prox-regularity~\conceptref{eq:uniform-q}\\
     Quadratic lower bounds};
\end{tikzpicture}
\end{equation}
{{Since} $\norm{\widehat p-p_k}\le\kappa_{\mathcal B}\delta_0/\rho\le 1$,
$\widehat p\in\mathcal G_{\mathcal F}\times\mathcal G_{\mathcal H}$,
{so~\conceptref{eq:uniform-q} applies to $\widehat p$ and $p_{k+1}$.}}\par
{\emph{Step 3: Bounding $\ip{\lambda^k-\lambda^{k-1}}{\tilde r^k}$ and absorbing $\norm{r^k}^2$.}
Writing $\tilde r^k=\mathcal B(x^{k+1}-\widehat x)-(z^k-\mathcal B\widehat x)$,
we use~\eqref{eq:stationarity-difference} and split the subgradient differences
at $\widehat\xi$ and $\widehat\lambda$ to obtain}
\begin{equation}\label{eq:key-dual-identity}
{\begin{aligned}
\ip{\lambda^k-\lambda^{k-1}}{\tilde r^k}
&=\ip{\mathcal B^*(\lambda^k-\lambda^{k-1})}{x^{k+1}-\widehat x}
  -\ip{\lambda^k-\lambda^{k-1}}{z^k-\mathcal B\widehat x}\\
&=-\ip{\xi^{k+1}-\widehat\xi}{x^{k+1}-\widehat x}
  -\ip{\lambda^k-\widehat\lambda}{z^k-\mathcal B\widehat x}\\
&\quad+\ip{\xi^k-\widehat\xi}{x^{k+1}-\widehat x}
  +\ip{\lambda^{k-1}-\widehat\lambda}{z^k-\mathcal B\widehat x}\\
&\quad+\ip{-\rho\mathcal B^*\Delta\tilde r^k+\Delta e^k}{x^{k+1}-\widehat x}.
\end{aligned}}
\end{equation}
{By~\eqref{eq:corrected-point} and~\eqref{eq:residual-identities},
$\norm{\widehat p-p_k}\le\kappa_{\mathcal B}(\norm{r^k}+\norm{\Delta z^{k-1}})\le 2\kappa_{\mathcal B}s_k$.
Hence, by~\eqref{eq:dx-de-bounds},}
\[
{\begin{aligned}
\norm{x^{k+1}-\widehat x}&\le\norm{\Delta x^k}+\norm{\widehat p-p_k}
\le(\sqrt{2}\,\sigma^{-1}+2\kappa_{\mathcal B})s_k,\\
\norm{z^k-\mathcal B\widehat x}&\le\norm{\Delta z^{k-1}}+\norm{\widehat p-p_k}
\le(1+2\kappa_{\mathcal B})s_k.
\end{aligned}}
\]
{With $c_u:=1+\sqrt{2}\,\sigma^{-1}+2\kappa_{\mathcal B}$,
\conceptref{eq:uniform-q} bounds the second line of~\eqref{eq:key-dual-identity}
by $2(c_{\mathcal F}+c_{\mathcal H})c_u^2s_k^2$.
Each subgradient correction in the third line has norm at most
$\norm{\widehat p-p_k}$, so this line contributes at most $2c_u^2s_k^2$.
By Cauchy--Schwarz and~\eqref{eq:dx-de-bounds}, the last line is at most
$(\rho\norm{\mathcal B}\norm{\Delta\tilde r^k}+\sqrt{c_e}\,s_k)c_us_k$.
Substituting into~\eqref{eq:dual-reduction} and dividing by $\rho$ gives}
\[
{
\norm{r^k}^2\le
\underbrace{(1+c_u\norm{\mathcal B})}_{=:c_3}\norm{\Delta\tilde r^k}s_k+
\underbrace{\bigl(2c_{\mathcal H}+2(c_{\mathcal F}+c_{\mathcal H}+1)c_u^2+c_u\sqrt{c_e}\bigr)}_{=:c_4}
\frac{s_k^2}{\rho}.}
\]
{Both constants are independent of $\rho$ and $\eta$. Set $\varepsilon:=\min\{1/2,\eta/2\}$.
Young's inequality gives
$c_3\norm{\Delta\tilde r^k}s_k\le\tfrac{\varepsilon}{2}s_k^2+\tfrac{c_3^2}{2\varepsilon}\norm{\Delta\tilde r^k}^2$.
For $\rho\ge\rho_\eta:=\max\{\rho_1,1,L_eC_1/\delta_0,\kappa_{\mathcal B}\delta_0,2c_4/\varepsilon\}$,
we have $c_4/\rho\le\varepsilon/2$. Expanding $s_k^2$ and absorbing
$\varepsilon\norm{r^k}^2$ gives
$(1-\varepsilon)\norm{r^k}^2\le\varepsilon\Delta_{k-1}^2+
(\varepsilon+c_3^2/(2\varepsilon))\norm{\Delta\tilde r^k}^2$.
Since $\varepsilon/(1-\varepsilon)\le\eta$, this proves~\eqref{eq:local-small-residual}
with $C_\eta:=(\varepsilon+c_3^2/(2\varepsilon))/(1-\varepsilon)$.}
\end{proof}
\endgroup\par
\subsection{\texorpdfstring{Lyapunov construction and cumulative descent}{Lyapunov construction and cumulative descent}}\label{sec:cumulative-ascent}
\begingroup
\setlength{\abovedisplayskip}{4pt plus 1pt minus 1pt}
\setlength{\belowdisplayskip}{\abovedisplayskip}
\setlength{\belowdisplayshortskip}{\abovedisplayskip}
\setlength{\jot}{2pt}
{Fix $0<\eta<c_0$ and let $\rho_\eta$ be as in Lemma~\ref{lem:local-small-residual}.
For $\rho\ge\rho_\eta$ and $k_0(\rho)<k<J$ with
$\rho\norm{\tilde r^{k-1}}\le\delta_0$, substituting~\eqref{eq:local-small-residual}
into~\eqref{eq:al-sum} gives
\[
\frac{1}{\rho}\bigl(\mathcal L_\rho(x^k,z^k,\lambda^k)-\mathcal L_\rho(x^{k-1},z^{k-1},\lambda^{k-1})\bigr)
\le -\Bigl(c_0-\eta-\frac{c_1}{\rho}\Bigr)\Delta_{k-1}^2
+C_\eta\norm{\Delta\tilde r^k}^2.
\]
For large $\rho$, the first term is nonpositive. The second suggests tracking
$\norm{\tilde r^k}^2$, since
\[
\norm{\tilde r^k}^2-\norm{\tilde r^{k-1}}^2
=2\ip{\Delta\tilde r^k}{\tilde r^k}-\norm{\Delta\tilde r^k}^2.
\]
To bound the inner product, we use~\eqref{eq:residual-identities} and
$\rho r^k=\lambda^k-\lambda^{k-1}$ to obtain}
\begin{equation}\label{eq:intermediate-residual-identity}
\begin{aligned}
\rho\ip{\Delta\tilde r^k}{\tilde r^k}
&=\rho\ip{\Delta\tilde r^k}{\mathcal B\Delta x^k}
  +\ip{\lambda^k-\lambda^{k-1}}{\Delta\tilde r^k}\\
&=\rho\ip{\Delta\tilde r^k}{\mathcal B\Delta x^k}
  +\ip{\lambda^k-\lambda^{k-1}}{\mathcal B\Delta x^k-\Delta z^{k-1}}\\
&=\ip{\underbrace{\mathcal B^*(\rho\Delta\tilde r^k+\lambda^k-\lambda^{k-1})}
  _{\text{given by~\eqref{eq:stationarity-difference}}}}{\Delta x^k}
  -\ip{\lambda^k-\lambda^{k-1}}{\Delta z^{k-1}}\\
&=-\ip{\xi^{k+1}-\xi^k}{\Delta x^k}
  -\ip{\lambda^k-\lambda^{k-1}}{\Delta z^{k-1}}
  +\ip{\Delta e^k}{\Delta x^k}.
\end{aligned}
\end{equation}\endgroup
{Each subgradient difference is now paired with the corresponding
primal increment, allowing us to apply~\conceptref{eq:uniform-q} to both blocks.
For $\rho\ge\rho_1$ and $k_0(\rho)<k<J$, we obtain}
\[
{
\ip{\xi^{k+1}-\xi^k}{\Delta x^k}
\ge -2c_{\mathcal F}\norm{\Delta x^k}^2,\qquad
\ip{\lambda^k-\lambda^{k-1}}{\Delta z^{k-1}}
\ge -2c_{\mathcal H}\norm{\Delta z^{k-1}}^2.
}
\]
{By~\eqref{eq:first-order-bounds},
$\tfrac12\norm{\Delta e^k}^2\le L_e^2(\norm{\Delta x^k}^2+\norm{\Delta x^{k-1}}^2)$.
Applying these bounds and Young's inequality to~\eqref{eq:intermediate-residual-identity}
and expanding the inner product on the left gives}
\begin{equation}\label{eq:r-tilde-change}
{\norm{\tilde r^k}^2-\norm{\tilde r^{k-1}}^2
\le -\norm{\Delta\tilde r^k}^2
+\frac{2}{\rho}\Bigl[(2c_{\mathcal F}+\tfrac12+L_e^2)\norm{\Delta x^k}^2
+(2c_{\mathcal H}+L_e^2)\Delta_{k-1}^2\Bigr].}
\end{equation}
Adding $M$ times~\eqref{eq:r-tilde-change} to~\eqref{eq:al-sum} supplies the term
$-M\norm{\Delta\tilde r^k}^2$ to offset $C_\eta\norm{\Delta\tilde r^k}^2$.
This motivates the Lyapunov function
\begingroup
\setlength{\abovedisplayskip}{4pt plus 1pt minus 2pt}
\setlength{\belowdisplayskip}{4pt plus 1pt minus 2pt}
\setlength{\belowdisplayshortskip}{4pt plus 1pt minus 2pt}
\begin{equation*}\concepttag{Lyapunov}\label{eq:potential}
\lyapunovbox{
\Phi_k:=\frac{1}{\rho}\mathcal L_\rho(x^k,z^k,\lambda^k)+M\norm{\tilde r^k}^2,
}
\end{equation*}\endgroup
{where $M>0$ is chosen independently of $\rho$ in Section~\ref{sec:proof-main-theorem}.}\par
{By~\eqref{eq:dx-de-bounds}, the expression in brackets
in~\eqref{eq:r-tilde-change} is at most
$c_2(\Delta_{k-1}^2+\norm{\Delta\tilde r^k}^2)$,}
where $c_2:=2c_{\mathcal H}+(4c_{\mathcal F}+1)\sigma^{-2}+c_e/2$.
{Combining this bound with~\eqref{eq:al-sum} and~\eqref{eq:r-tilde-change},
for every fixed $M>0$, all $\rho\ge\rho_1$, and all $k_0(\rho)<k<J$,
we get the one-step Lyapunov estimate}
\begingroup
\setlength{\abovedisplayskip}{4pt plus 1pt minus 2pt}
\setlength{\belowdisplayskip}{4pt plus 1pt minus 2pt}
\setlength{\belowdisplayshortskip}{4pt plus 1pt minus 2pt}
\begin{equation}\label{eq:one-step-descent}
\keyestimate{
\Phi_k-\Phi_{k-1}
\le -\Bigl(c_0-\frac{C_M}{\rho}\Bigr)\Delta_{k-1}^2
-\Bigl(M-\frac{C_M}{\rho}\Bigr)\norm{\Delta\tilde r^k}^2
+\norm{r^k}^2,
}
\end{equation}\endgroup
{where $C_M:=c_1+2Mc_2$ is independent of $\rho$ and the particular initialization.}\par
\begin{remark*}
{In the proof of Lemma~\ref{lem:multiplier-bounded}, we wrote
the full-splitting update of $w^k$ as a perturbation of~\conceptref{eq:dr-step}
for $\mathcal C\times\mathcal Z$ and $\ran\mathcal B$.
When $\mathcal F$ and $\mathcal H$ are convex, exact ADMM itself admits a Douglas--Rachford
representation with
fixed-point residual $w^k-w^{k+1}=-\tilde r^k=-(r^k+\mathcal B\Delta x^k)$
\citep[Theorem~5.5]{ThemelisPatrinos2020}.
Consecutive steps satisfy
$\norm{\tilde r^{k-1}}^2\ge\norm{r^k}^2+\norm{\Delta z^{k-1}}^2$.
Firm nonexpansiveness gives
$\norm{\tilde r^k}^2+\norm{\Delta\tilde r^k}^2\le\norm{\tilde r^{k-1}}^2$,
which motivates adding $M\norm{\tilde r^k}^2$ to the scaled
augmented Lagrangian to help absorb the dual ascent term $\norm{r^k}^2$ in~\eqref{eq:one-step-descent}.
In the prox-regular setting, we must also control the error terms
in~\eqref{eq:r-tilde-change}.}
\end{remark*}
For fixed $M>C_\eta$ and large $\rho$, \eqref{eq:local-small-residual}
and~\eqref{eq:one-step-descent} give $\Phi_k\le\Phi_{k-1}$ when
$\rho\norm{\tilde r^{k-1}}\le\delta_0$. For larger residuals, prox-regularity of $\mathcal H$ still yields a bound
involving $\ip{r^k}{\tilde r^{k-1}}$. To control the cumulative dual ascent, we combine the two bounds
with a Lipschitz weight and sum the weighted cross terms by parts.\par
\begin{lemma}[{Cumulative dual ascent}]\label{lem:cumulative-ascent}
{Under the assumptions of Lemma~\ref{lem:local-small-residual},
take $\eta=c_0/4$ in~\eqref{eq:local-small-residual}, let $R$ and $C_1$ be
the uniform constants from Lemmas~\ref{lem:multiplier-bounded}
and~\ref{lem:first-order-bounds}, and set}
\[
{C_0:=R/\delta_0,\qquad
C_w:=\max\{C_\eta,\,2C_0+32C_0^2/c_0\}.}
\]
{Fix $\rho\ge\max\{\rho_\eta,8c_{\mathcal H}/c_0\}$ and write
$k_0=k_0(\rho)$. Then for every $k_0<N<J$,}
\begingroup
\setlength{\abovedisplayskip}{4pt plus 1pt minus 2pt}
\setlength{\belowdisplayskip}{\abovedisplayskip}
\setlength{\belowdisplayshortskip}{\abovedisplayskip}
\begin{equation}\label{eq:cumulative-ascent}
\keyestimate{
\frac54\sum_{k=k_0+1}^N\norm{r^k}^2
\le \sum_{k=k_0+1}^N\left(
\frac{c_0}{2}\Delta_{k-1}^2+2C_w\norm{\Delta\tilde r^k}^2
\right)+\frac{8RC_1}{3\rho^2}.
}
\end{equation}\endgroup
\end{lemma}
\begin{proof}
\setlength{\baselineskip}{12.6pt}
\setlength{\jot}{1pt}
\setlength{\abovedisplayskip}{3pt plus 1pt minus 2pt}
\setlength{\belowdisplayskip}{\abovedisplayskip}
\setlength{\belowdisplayshortskip}{\abovedisplayskip}
{For $k_0<k<J$, using $\tilde r^{k-1}=r^k+\Delta z^{k-1}$,
$\rho r^k=\lambda^k-\lambda^{k-1}$, and~\conceptref{eq:uniform-q}, we obtain}
\[
{\norm{r^k}^2=\ip{r^k}{{\tilde r^{k-1}}}-\ip{r^k}{\Delta z^{k-1}}
\le \ip{r^k}{{\tilde r^{k-1}}}+\frac{2c_{\mathcal H}}{\rho}\Delta_{k-1}^2
\le \ip{r^k}{{\tilde r^{k-1}}}+\eta\Delta_{k-1}^2.}
\]
{Summing $\ip{r^k}{\tilde r^{k-1}}$ by parts leaves
$-\rho^{-1}\ip{\lambda^k}{\Delta\tilde r^k}$, whose linear bound
$(R/\rho)\norm{\Delta\tilde r^k}$ cannot be absorbed by the quadratic
decrease in~\eqref{eq:one-step-descent}. Since~\eqref{eq:local-small-residual}
bounds $\norm{r^k}^2$ without the cross term when $\rho\norm{\tilde r^{k-1}}\le\delta_0$,
we can choose $\omega(\tilde r):=\min\{1,\rho\norm{\tilde r}/\delta_0\}$
so that $G(\tilde r):=\omega(\tilde r)\tilde r$ vanishes quadratically at zero.
Whenever $1-\omega(\tilde r^{k-1})>0$,~\eqref{eq:local-small-residual} applies. Hence}
\[
\begin{aligned}
{\norm{r^k}^2}
&\le \omega(\tilde r^{k-1})\bigl(\eta\Delta_{k-1}^2+\ip{r^k}{\tilde r^{k-1}}\bigr)
 +\bigl(1-\omega(\tilde r^{k-1})\bigr)\bigl(\eta\Delta_{k-1}^2+C_\eta\norm{\Delta\tilde r^k}^2\bigr)\\
&\le \eta\Delta_{k-1}^2+C_\eta\norm{{\Delta\tilde r^k}}^2
 +\ip{r^k}{G({\tilde r^{k-1}})}.
\end{aligned}
\]
{Using $\rho r^k=\lambda^k-\lambda^{k-1}$, we add and subtract
$\rho^{-1}\ip{\lambda^k}{G(\tilde r^k)}$ to obtain}
\[
{\begin{aligned}
\ip{r^k}{G(\tilde r^{k-1})}
&=\rho^{-1}\ip{\lambda^k-\lambda^{k-1}}{G(\tilde r^{k-1})}\\
&=\rho^{-1}\ip{\lambda^k}{G(\tilde r^k)}
 -\rho^{-1}\ip{\lambda^{k-1}}{G(\tilde r^{k-1})}
 -\rho^{-1}\ip{\lambda^k}{G(\tilde r^k)-G(\tilde r^{k-1})}.
\end{aligned}}
\]
{The first two terms telescope as $P_k-P_{k-1}$, where $P_j:=\rho^{-1}\ip{\lambda^j}{G(\tilde r^j)}$.
Since $\omega(0)=0$ and $\omega$ is $(\rho/\delta_0)$-Lipschitz, the bounds $\norm{\lambda^k}\le R$,
$\norm{\tilde r^{k-1}}\le\norm{r^k}+\Delta_{k-1}$, and Young's inequality give}
\[
{\begin{aligned}
\frac1\rho\bigl|\ip{\lambda^k}{{G(\tilde r^k)-G(\tilde r^{k-1})}}\bigr|
&\le\frac{R}{\rho}\bigl({\omega(\tilde r^k)\norm{\Delta\tilde r^k}
  +|\omega(\tilde r^k)-\omega(\tilde r^{k-1})|\norm{\tilde r^{k-1}}}\bigr)\\
&\le C_0{(2\norm{\tilde r^{k-1}}+\norm{\Delta\tilde r^k})\norm{\Delta\tilde r^k}}\\
&\le \frac{c_0}{8}\bigl(\norm{r^k}^2+\Delta_{k-1}^2\bigr)
   +\frac{C_w}{2}\norm{{\Delta\tilde r^k}}^2.
\end{aligned}}
\]
{Combining these bounds and using $c_0\le 1/2$ gives}
\[
{\frac{15}{16}\norm{r^k}^2\le
\frac{3c_0}{8}\Delta_{k-1}^2+\frac{3C_w}{2}\norm{{\Delta\tilde r^k}}^2+P_k-P_{k-1}.}
\]
{By Lemma~\ref{lem:multiplier-bounded} and~\eqref{eq:first-order-bounds},
$|P_j|\le R\norm{\tilde r^j}/\rho\le RC_1/\rho^2$ for all $k_0\le j<J$.
Summing the preceding display from $k_0+1$ to $N$ and multiplying by $4/3$
yields~\eqref{eq:cumulative-ascent}.}
\end{proof}
\subsection{Proof of Theorem~\ref{thm:main-admm}}\label{sec:proof-main-theorem}
By Lemma~\ref{lem:multiplier-bounded}, proving
$J=\infty$ suffices to bound the primal--dual sequence.
We use a cumulative Lyapunov estimate for $k_0\le N<J$ with
constants independent of $J$ (Table~\ref{tab:constants}).
The estimate then holds for every $N\ge k_0$.
Letting $N\to\infty$ yields square-summability, from which we derive
KKT stationarity of every cluster point and the best-iterate complexity bound.\par
\begin{table}[htb]
\centering
\small
\renewcommand{\arraystretch}{1.15}
\caption{Non-circular selection order of the uniform constants in the proof of Theorem~\ref{thm:main-admm}.}
\label{tab:constants}
\begin{tabular}{@{}cll@{}}
\toprule
\textbf{Order} & \textbf{Constants fixed} & \textbf{Source} \\
\midrule
1 & $H,K,\beta_A,\rho_b,R,K_{\rm pr}$ & Lemma~\ref{lem:multiplier-bounded} \\
2 & $\rho_1,L_e,C_1$, and $c_{\mathcal F},c_{\mathcal H}$ & Lemma~\ref{lem:first-order-bounds} and~\conceptref{eq:uniform-q} \\
3 & $\kappa_{\mathcal B},\delta_0$ & Cover of KKT points in $\mathcal D$ (Lem.~\ref{lem:local-small-residual}) \\
4 & $\eta=c_0/4$, $C_{c_0/4}$, $\rho_{c_0/4}$ & Lemma~\ref{lem:local-small-residual} \\
5 & {$C_w$, then $M=2C_w+1$, $C_M$}
  & {Lemma~\ref{lem:cumulative-ascent} and~\eqref{eq:one-step-descent}} \\
6 & $\rho_*\ge\max\{\rho_{c_0/4},\,8c_{\mathcal H}/c_0,\,4C_M/c_0\}$
  & Step~1 below \\
\bottomrule
\end{tabular}
\end{table}\par
\begin{proof}[Proof of Theorem~\ref{thm:main-admm}]
{\emph{Step 1: $J=\infty$ in~\conceptref{eq:exit}.}
Fix $\rho\ge\rho_*$ (Table~\ref{tab:constants}) and set $k_0=k_0(\rho)$.
With $M=2C_w+1$ and $C_M/\rho\le c_0/4$, summing~\eqref{eq:one-step-descent}
over $k_0<k\le N$ and using~\eqref{eq:cumulative-ascent} gives}
\begin{equation}\label{eq:cumulative-bound}
{\Phi_N+\sum_{k=k_0+1}^N\left(
\frac{c_0}{4}\Delta_{k-1}^2
+\frac12\norm{\Delta\tilde r^k}^2+\frac14\norm{r^k}^2
\right)\le\Phi_{k_0}+\frac{8RC_1}{3\rho^2},
\quad k_0\le N<J.}
\end{equation}\par
\begingroup
\setlength{\abovedisplayskip}{4pt plus 1pt minus 2pt}
\setlength{\belowdisplayskip}{\abovedisplayskip}
\setlength{\abovedisplayshortskip}{3pt plus 1pt}
\setlength{\belowdisplayshortskip}{\abovedisplayskip}
We first compare $\rho\Phi_k$ with $\varphi(x_{\mathcal C}^k)$.
For $k_0\le k<J$, Lemma~\ref{lem:multiplier-bounded} and~\eqref{eq:first-order-bounds}
give $\norm{\lambda^k}\le R$ and $\norm{r^k}+\norm{\tilde r^k}\le C_1/\rho$.
In either splitting, $\norm{x^k-x_{\mathcal C}^k}\le\norm{r^k}$ and
$\norm{z^k-\mathcal Bx_{\mathcal C}^k}\le(1+\norm{\mathcal B})\norm{r^k}$.
Since $\mathcal F$ and $\mathcal H$ are Lipschitz on bounded subsets of
their domains,~\conceptref{eq:potential} yields
\[
 \rho\Phi_k=\mathcal F(x^k)+\mathcal H(z^k)+\mathcal O(1/\rho)
 =\varphi(x_{\mathcal C}^k)+\mathcal O(1/\rho).
\]\par
Suppose $J<\infty$. Lemma~\ref{lem:multiplier-bounded} gives $J>k_0$ and
$\varphi(x_{\mathcal C}^{k_0})\le H$. Taking $N=J-1$ in~\eqref{eq:cumulative-bound}
and multiplying by $\rho$, we obtain
\[
 \varphi(x_{\mathcal C}^{J-1})\le\varphi(x_{\mathcal C}^{k_0})+\mathcal O(1/\rho)
 \le H+\mathcal O(1/\rho).
\]
By~\eqref{eq:first-order-bounds}, $\norm{x_{\mathcal C}^J-x_{\mathcal C}^{J-1}}\le C_1/\rho$.
Since $\varphi$ is Lipschitz on bounded subsets of $\mathcal C$, the same
objective bound holds at step $J$. All constants are independent of $J$,
$\rho$, and the particular initialization. Thus $\varphi(x_{\mathcal C}^J)<H+1$
for sufficiently large $\rho_*$, contradicting~\conceptref{eq:exit}.
Hence $J=\infty$ and the entire trajectory is well defined and bounded.
\endgroup\par
{\emph{Step 2: Square-summability.}
The block objectives are bounded below on $K_{\rm pr}$ by lower semicontinuity
and compactness. Since
$\ip{\lambda^N}{r^N}+\frac{\rho}{2}\norm{r^N}^2\ge -R^2/(2\rho)$, the sequence
$\Phi_N$ is bounded below uniformly in $N$. Letting $N\to\infty$
in~\eqref{eq:cumulative-bound} shows that all three series converge. Using
$\lambda^k-\lambda^{k-1}=\rho r^k$ and including the finite initial segment
$1\le k\le k_0$ gives~\eqref{eq:square-summable}.}\par
\emph{Step 3: Cluster points and complexity.}
For $k>k_0$, \eqref{eq:first-order-relations} and
$\tilde r^{k-1}=r^k+\Delta z^{k-1}$ give
\[
\xi^k+\mathcal B^*\lambda^k=-\rho\mathcal B^*\Delta z^{k-1}+e^k,\qquad
\lambda^k\in\partial\mathcal H(z^k).
\]
By~\eqref{eq:square-summable} and~\eqref{eq:first-order-bounds}, $r^k\to 0$,
$\Delta z^{k-1}\to 0$, and $e^k\to 0$, so $\xi^k+\mathcal B^*\lambda^k\to 0$. Along any
convergent subsequence $(x^{k_j},z^{k_j},\lambda^{k_j})\to(x_*,z_*,\lambda_*)$,
the sequence $\xi^{k_j}\to-\mathcal B^*\lambda_*$; by closedness of
$\gph\partial\mathcal F$ and $\gph\partial\mathcal H$, we obtain
$\mathcal Bx_*=z_*$, $-\mathcal B^*\lambda_*\in\partial\mathcal F(x_*)$, and
$\lambda_*\in\partial\mathcal H(z_*)$. Thus every cluster point is a splitting
KKT point (and every primal cluster point belongs to $\mathcal S$).\par
Moreover, for all $k>k_0(\rho)$, \eqref{eq:aug-lagrangian}
and~\eqref{eq:first-order-bounds} give
\[
\mathrm{res}_k^2
\le\norm{r^k}^2+\norm{-\rho\mathcal B^*\Delta z^{k-1}+e^k}^2
\le\norm{r^k}^2+2(\rho^2\norm{\mathcal B}^2+L_e^2)\Delta_{k-1}^2.
\]
Since the initial residuals $\mathrm{res}_j$
($1\le j\le k_0(\rho)$)
are finite, $C_{\rho,\mathrm{seq}}^2:=\sum_{j=1}^\infty\mathrm{res}_j^2<\infty$,
and $k\min_{1\le j\le k}\mathrm{res}_j^2\le C_{\rho,\mathrm{seq}}^2$
yields~\eqref{eq:best-iterate-bound}. For gradient steps (Lemma~\ref{lem:isotropic-splitting}), the
auxiliary coordinate has $\lambda_u^k=0$, $K_{\mathcal B}x^k-u^k=0$, zero
auxiliary subgradient, and increment $K_{\mathcal B}\Delta x^k$, so dropping
$(u^k,\lambda_u^k)$ leaves~\eqref{eq:square-summable}, the KKT conditions,
and~\eqref{eq:best-iterate-bound} unchanged for the original splitting.
\end{proof}
\subsection{\texorpdfstring{{Proof of Theorem~\ref{thm:linear}}}{Proof of Theorem 3.4}}\label{sec:proof-linear}
\begin{proof}[Proof of Theorem~\ref{thm:linear}]
{\emph{Step 1: Eventual single-step descent.}
For gradient steps, lift the trajectory and its cluster point as in
Lemma~\ref{lem:isotropic-splitting} (with auxiliary components
$(K_{\mathcal B}\bar x,0)$). Since $\rho$ is fixed, \eqref{eq:square-summable}
and $\tilde r^{k-1}=r^k+\Delta z^{k-1}$ give $\rho\norm{\tilde r^{k-1}}\to 0$,
so~\eqref{eq:local-small-residual} holds for all sufficiently large $k$ with
$\eta=c_0/4$. In~\eqref{eq:one-step-descent}, writing
$\norm{r^k}^2=2\norm{r^k}^2-\norm{r^k}^2$ and applying~\eqref{eq:local-small-residual}
to the first term, together with $M=2C_w+1$, $C_w\ge C_{c_0/4}$, and
$C_M/\rho\le c_0/4$ from Table~\ref{tab:constants}, yields}
\begin{equation}\label{eq:kl-single-step-descent}
{\Phi_{k-1}-\Phi_k\ge\frac{c_0}{4}\Delta_{k-1}^2
+\frac12\norm{\Delta\tilde r^k}^2+\norm{r^k}^2.}
\end{equation}
{Along a subsequence converging to $\bar{\bm v}$, feasibility of
$\bar{\bm v}$ and continuity of $\mathcal F,\mathcal H$ on their closed domains give
$\rho\Phi_k\to\varphi(\bar x)$. Hence $V_k:=\Phi_k-\varphi(\bar x)/\rho\downarrow 0$
eventually. Set $d_k:=\sqrt{V_{k-1}-V_k}$. The single-step descent
estimate~\eqref{eq:kl-single-step-descent},
\eqref{eq:residual-identities}, and Step~3 of the proof of
Theorem~\ref{thm:main-admm} yield a constant $C_2>0$ such that, for all
sufficiently large $k$,}
\[
{\norm{\bm v^k-\bm v^{k-1}}+\mathrm{res}_k+\norm{\tilde r^k}
+\norm{\xi^k+\mathcal B^*\lambda^k}\le C_2 d_k.}
\]\par
{\emph{Step 2: Relating $\Phi_k$ to the original objective $\varphi$.}
Both splittings and~\eqref{eq:isotropic-splitting} satisfy
$\varphi=\mathcal F+\mathcal H\circ\mathcal B$. Since
$\norm{\tilde r^{k-1}}\le\norm{r^k}+\norm{\Delta z^{k-1}}=\mathcal O(d_k)$,
the corrected point
$\widehat p=(\widehat x,\widehat\xi,\mathcal B\widehat x,\widehat\lambda)\in\Gamma_{\mathcal B,0}\cap(\mathcal G_{\mathcal F}\times\mathcal G_{\mathcal H})$
from~\eqref{eq:corrected-point} satisfies $\widehat x\in\mathcal C$ and
$\norm{\widehat p-(x^k,\xi^k,z^k,\lambda^k)}=\mathcal O(d_k)$. Summing the two
block inequalities in~\conceptref{eq:uniform-q} at $\widehat p$ against
$(u,\mathcal Bu)$ for any $u\in\mathcal C$ gives}
\[
{\varphi(u)\ge\varphi(\widehat x)+\ip{\widehat g}{u-\widehat x}
-\bigl(c_{\mathcal F}+c_{\mathcal H}\norm{\mathcal B}^2\bigr)\norm{u-\widehat x}^2,
\qquad \widehat g:=\widehat\xi+\mathcal B^*\widehat\lambda,}
\]
{so $\widehat g\in\widehat\partial\varphi(\widehat x)\subseteq\partial\varphi(\widehat x)$
with $\norm{\widehat g}\le\norm{\xi^k+\mathcal B^*\lambda^k}+\norm{\widehat\xi-\xi^k}+\norm{\mathcal B^*}\norm{\widehat\lambda-\lambda^k}=\mathcal O(d_k)$.
Applying~\conceptref{eq:uniform-q} at $(x^k,\xi^k)$ and $(z^k,\lambda^k)$ against
$(\widehat x,\mathcal B\widehat x)$ and using the identity
$\ip{\lambda^k}{z^k-\mathcal B\widehat x}+\ip{\lambda^k}{r^k}=\ip{\mathcal B^*\lambda^k}{x^k-\widehat x}$
yields}
\[
{\rho\Phi_k-\varphi(\widehat x)
\le\ip{\xi^k+\mathcal B^*\lambda^k}{x^k-\widehat x}+\mathcal O(d_k^2)
=\mathcal O(d_k^2).}
\]\par
{\emph{Step 3: Finite length and convergence rates.}
Set $s:=\max\{\theta,1/2\}$. By continuity of $\varphi$ on $\mathcal C$,
choose $\delta\in(0,\delta_{\textup{{K{\L}}}}/2)$ so that
$\varphi(u)-\varphi(\bar x)<\min\{1,\nu_{\textup{{K{\L}}}}\}$ whenever
$u\in\mathcal C\cap\B_{2\delta}(\bar x)$. Since
$\norm{\widehat x-x^{k-1}}=\mathcal O(d_k)$ and $d_k\to 0$, for all
sufficiently large $k$ with $\bm v^{k-1}\in\B_\delta(\bar{\bm v})$ we have
$\widehat x\in\mathcal C\cap\B_{2\delta}(\bar x)$. When
$\varphi(\widehat x)>\varphi(\bar x)$, the value gap is less than one, so
raising its exponent from $\theta$ to $s$ preserves~\conceptref{eq:kl-half}; hence
$[\varphi(\widehat x)-\varphi(\bar x)]_+^s\le c_{\textup{{K{\L}}}}\norm{\widehat g}=\mathcal O(d_k)$
in all cases. By Step~2 and $V_{k-1}=V_k+d_k^2$,}
\[
{\rho V_{k-1}\le [\varphi(\widehat x)-\varphi(\bar x)]_+
+\mathcal O(d_k^2).}
\]
{Since $2s\ge 1$, we obtain $V_{k-1}^s\le C_3 d_k$ for some
$C_3>1$. If $V_{k-1}=0$, the sequence is constant thereafter. Otherwise,
concavity of $t\mapsto t^{1-s}$ and $d_k^2=V_{k-1}-V_k$ give}
\[
{\norm{\bm v^k-\bm v^{k-1}}\le C_2 d_k
\le\frac{C_2 C_3}{1-s}\bigl(V_{k-1}^{1-s}-V_k^{1-s}\bigr).}
\]
{Along the subsequence converging to $\bar{\bm v}$, choose $k_1$
large enough that the preceding length estimate holds for all
$k>k_1$ with $\bm v^{k-1}\in\B_\delta(\bar{\bm v})$ and that
$\norm{\bm v^{k_1}-\bar{\bm v}}+C_2 C_3 V_{k_1}^{1-s}/(1-s)<\delta$. If
$k_2>k_1$ were the first index with $\bm v^{k_2}\notin\B_\delta(\bar{\bm v})$,
summing from $k_1+1$ through $k_2$ would yield
$\norm{\bm v^{k_2}-\bar{\bm v}}<\delta$, a contradiction. Thus $\sum_{k=1}^\infty\norm{\bm v^k-\bm v^{k-1}}<\infty$ and $\{\bm v^k\}$
converges to $\bar{\bm v}$, with
$\norm{\bm v^k-\bar{\bm v}}\le C_2 C_3 V_k^{1-s}/(1-s)$ for all $k\ge k_1$.\par
Finally, $V_{k-1}-V_k=d_k^2\ge C_3^{-2}V_{k-1}^{2s}$. If $s=1/2$, then
$V_k=\mathcal O(q^{2k})$ with $q:=\sqrt{1-C_3^{-2}}\in(0,1)$, and
$\mathrm{res}_k\le C_2\sqrt{V_{k-1}}$ yields~\eqref{eq:linear-rate}. If
$s>1/2$, convexity of $t\mapsto t^{1-2s}$ gives
$V_k^{1-2s}-V_{k-1}^{1-2s}\ge (2s-1)C_3^{-2}$ while $V_k>0$, whence
$V_k=\mathcal O(k^{-1/(2s-1)})$. For large $k$ and $\ell:=\lfloor k/2\rfloor$,}
\[
{\mathrm{res}_k^2\le C_2^2 V_{k-1},\qquad
\min_{1\le i\le k}\mathrm{res}_i^2
\le\frac{1}{k-\ell}\sum_{i=\ell+1}^k\mathrm{res}_i^2
\le\frac{C_2^2(V_\ell-V_k)}{k-\ell}.}
\]
{Since $s=\theta$, the length bound gives
$\norm{\bm v^k-\bar{\bm v}}=\mathcal O(V_k^{1-\theta})$.
Taking square roots and using $k-\ell\ge k/2$, we obtain
$\mathrm{res}_k=\mathcal O(\sqrt{V_{k-1}})$ and
$\min_{1\le i\le k}\mathrm{res}_i=\mathcal O(\sqrt{V_\ell/k})$.
Substituting $V_j=\mathcal O(j^{-1/(2\theta-1)})$ into these three bounds yields~\eqref{eq:kl-sublinear}. For gradient steps, dropping the coordinates
$(K_{\mathcal B}x^k,0)$ preserves the residual without increasing
distances or step lengths.}
\end{proof}
\section{Nondegeneracy, Metric Regularity, and Subtransversality}\label{sec:sufficient}
For the mapping $p\mapsto Ax-z$ restricted to $\Gamma$,
subtransversality~\conceptref{eq:eb} corresponds to metric subregularity, a
relaxation of metric regularity~\conceptref{eq:mr} in the sense of
\citet[Theorem~9.43(b)]{RockafellarWets1998}. Because~\conceptref{eq:eb} is a local
set-valued property that can be difficult to verify directly, pointwise
nondegeneracy criteria are often much easier to check in practice.
For lifted constraint nondegeneracy~\conceptref{eq:cnd}
\citep{Shapiro1997,BonnansShapiro2000}, Proposition~\ref{prop:cone-equivalence}
establishes the following implications at each KKT graph point
\[
\conceptref{eq:cnd}\quad\Longleftarrow\quad
\conceptref{eq:mr}\quad\Longrightarrow\quad\conceptref{eq:eb}.
\]
Under $C^{1,1}$ cone reducibility of $\mathcal C$ and $\epi h$, the reverse
implication from~\conceptref{eq:cnd} to~\conceptref{eq:mr} also holds.
The implication from~\conceptref{eq:mr} to~\conceptref{eq:eb} is strict,
as shown by Example~\ref{ex:beyond-cone} (where $C^{1,1}$ cone reducibility
also fails) and the particular DPCP instance in Section~\ref{sec:app-dpcp}.\par
\subsection{\texorpdfstring{Lifted constraint nondegeneracy}{Lifted constraint nondegeneracy}}\label{sec:lifted-cnd}
Introducing an epigraph variable $\tau$ for $h(Ax)$ in~\eqref{eq:composite-model}
gives the lifted constraint
\[
 F(x,\tau):=(x,Ax,\tau)\in D:=\mathcal C\times\epi h.
\]
Fix $\bar x\in\mathcal C$ and write $\bar\tau:=h(A\bar x)$,
$\bar z_h:=(A\bar x,\bar\tau)$ and $\bar w:=F(\bar x,\bar\tau)$.
In the tangent-cone formulation
\citep[cf.][]{BonnansShapiro1998,CuiHoheiselNghiaSun2026},
\emph{lifted constraint nondegeneracy} at $(\bar x,\bar\tau)$ means
\begin{equation*}\concepttag{CND}\label{eq:cnd}
 \ran F+\lin T_D(\bar w)=\R^{n+m+1}.
\end{equation*}\par
\begin{lemma}[Test for lifted CND]\label{lem:lifted-cnd}
Under Assumption~\ref{ass:standing},~\conceptref{eq:cnd}
at $(\bar x,\bar\tau)$ is equivalent to
\begin{equation}\label{eq:lifted-cnd}
\parr\partial h(A\bar x)\cap(A^*)^{-1}\bigl(\operatorname{span}N_{\mathcal C}(\bar x)\bigr)=\{0\}.
\end{equation}
\end{lemma}
\begin{proof}
By Section~\ref{sec:standing}, $\mathcal C$ is Clarke regular and
$h+\tfrac{\mu_h}{2}\norm{\cdot}^2$ is convex. The smooth change of variables
$(z,\tau)\mapsto(z,\tau-\tfrac{\mu_h}{2}\norm{z}^2)$ maps its epigraph onto
$\epi h$, so $\epi h$ and hence $D$ are Clarke regular.
Thus $T_D(\bar w)=N_D(\bar w)^\circ$ and
$\lin T_D(\bar w)=N_D(\bar w)^\perp$. Taking orthogonal complements
in~\conceptref{eq:cnd} gives the equivalent condition
\[
 \ker F^*\cap\operatorname{span}N_D(\bar w)=\{0\},
 \qquad F^*(n,e,s)=(n+A^*e,s).
\]
By Lipschitz continuity of $h$ and \citet[Theorems~8.9 and~9.13]{RockafellarWets1998},
every nonzero vector in $N_{\epi h}(\bar z_h)$ is a positive multiple of
$(\lambda,-1)$ with $\lambda\in\partial h(A\bar x)$. Linear combinations
$\sum_i c_i(\lambda_i,-1)$ have vanishing last coordinate precisely when
$\sum_i c_i=0$, yielding
\[
\operatorname{span}N_{\epi h}(\bar z_h)\cap(\R^m\times\{0\})
=\parr\partial h(A\bar x)\times\{0\}.
\]
Since $N_D(\bar w)=N_{\mathcal C}(\bar x)\times N_{\epi h}(\bar z_h)$,
the vectors in $\ker F^*\cap\operatorname{span}N_D(\bar w)$ are precisely
$(-A^*e,e,0)$ with $e$ in the intersection in~\eqref{eq:lifted-cnd}.
This proves the equivalence.
\end{proof}
\begin{remark}[Transversality and comparison with normal compatibility]\label{rem:transversality-comparison}
When $\mathcal C$ and $h$ are partly smooth at $\bar x$ and $A\bar x$ relative
to active manifolds $\mathcal M_{\mathcal C}$ and $\mathcal M_h$
\citep{Lewis2002},~\eqref{eq:lifted-cnd} is the dual form of the transversality
condition $A\,T_{\mathcal M_{\mathcal C}}(\bar x)+T_{\mathcal M_h}(A\bar x)=\R^m$
\citep[cf.][]{DrusvyatskiyIoffeLewis2015}. When $A=I$ and $\mathcal C=\mathcal M$
is a smooth manifold,~\eqref{eq:lifted-cnd} reduces to
$\parr\partial h(\bar x)\cap N_{\mathcal M}(\bar x)=\{0\}$: the two subspaces
need only intersect trivially and need not be orthogonal
(Figure~\ref{fig:cone-and-cnd}(b)). By contrast, the
normal compatibility condition of \citet[Assumption~3.2]{SiDengHuang2026}
requires the orthogonality inclusion
$\parr\partial h(\bar x)\subseteq T_{\mathcal M}(\bar x)=N_{\mathcal M}(\bar x)^\perp$;
Remark~\ref{rem:stiefel-nonorthogonal}
shows that this fails on $\St_{\Theta}(n,r)$ for every non-diagonal $\Theta\succ 0$,
whereas~\eqref{eq:lifted-cnd} holds everywhere.
\end{remark}
\subsection{Metric regularity and subtransversality}\label{sec:mr-to-eb}
For $b\in\R^m$, define the shifted coupling affine subspace
$\mathcal E_b:=\{(x,n,z,\lambda):Ax-z=b\}$, so that $\mathcal E_0=\mathcal E$.
At a KKT graph point $\bar p=(\bar x,\bar n,A\bar x,\bar\lambda)\in\Gamma_\star$,
the coupling map $p\mapsto Ax-z$ on $\Gamma$ is \emph{metrically
regular at $(\bar p,0)$} \citep[Theorem~9.43(b)]{RockafellarWets1998} if there
exist constants $\kappa,\delta>0$ such that
\begin{equation}\concepttag{MR}\label{eq:mr}
\dist(p,\Gamma\cap\mathcal E_b)\le\kappa\norm{Ax-z-b}
\qquad\text{for all }p=(x,n,z,\lambda)\in\Gamma\cap\B_\delta(\bar p),\ b\in\B_\delta(0).
\end{equation}
Taking $b=0$ in~\conceptref{eq:mr} gives~\conceptref{eq:eb}.
Allowing all small perturbations $b$ also forces~\conceptref{eq:cnd}.
For the converse, we use cone reductions to vary $Ax-z$ while preserving
the two graph inclusions.\par
\phantomsection\label{sec:cone-reducibility}We use the $C^{1,1}$ analogue of the cone reduction in \citet[Section~3.4.4]{BonnansShapiro2000} (see also
\citet{CuiHoheiselNghiaSun2026}). A closed set
$D\subset\mathsf U$ is \emph{$C^{1,1}$ cone reducible at $\bar s\in D$} if
for some open neighborhood $\mathcal U$ of $\bar s$, closed convex
pointed cone $Q\subset\mathsf V$ ($\lin Q=\{0\}$), and $C^{1,1}$ map
$G:\mathcal U\to\mathsf V$, $G(\bar s)=0$, $DG(\bar s)$ is surjective,
and $D\cap\mathcal U=\{s\in\mathcal U:G(s)\in Q\}$
(Figure~\ref{fig:cone-and-cnd}(a)).\par
\begin{example}[Common $C^{1,1}$ cone reducible sets and epigraphs]\label{ex:cone-reducible-classes}
Suppose $\mathcal C$ is defined by $d_1$ equalities
$c_i(x)=0$ and finitely many inequalities $g_j(x)\le 0$, all of class
$C^{1,1}$. Let $I(\bar x):=\{j:g_j(\bar x)=0\}$ index the active inequalities
at $\bar x$ and set $d_2:=|I(\bar x)|$. Under the linear independence
constraint qualification (LICQ), the map
$G(x):=(c_1(x),\ldots,c_{d_1}(x),(g_j(x))_{j\in I(\bar x)})$ is a submersion at
$\bar x$ and locally reduces $\mathcal C$ to $\{0\}^{d_1}\times\R_-^{d_2}$
\citep[Section~3.4.4]{BonnansShapiro2000}. This covers embedded $C^{1,1}$
manifolds such as spheres and Stiefel manifolds ($d_2=0$), smooth boundaries
and corners ($d_1=0$), and interior points ($d_1=d_2=0$). Polyhedral sets,
second-order cones, positive semidefinite cones, and finite Cartesian products
of $C^{1,1}$ cone reducible sets are $C^{1,1}$ cone reducible
\citep[Section~3.4.4]{BonnansShapiro2000}, as are the epigraphs of the
$\ell_1$, $\ell_2$, and $\ell_{2,1}$ norms, weighted $\ell_2$ affine
compositions (Lemma~\ref{lem:block-norm-reduction}), and $C^{1,1}$ losses such as the Huber
function.
\end{example}
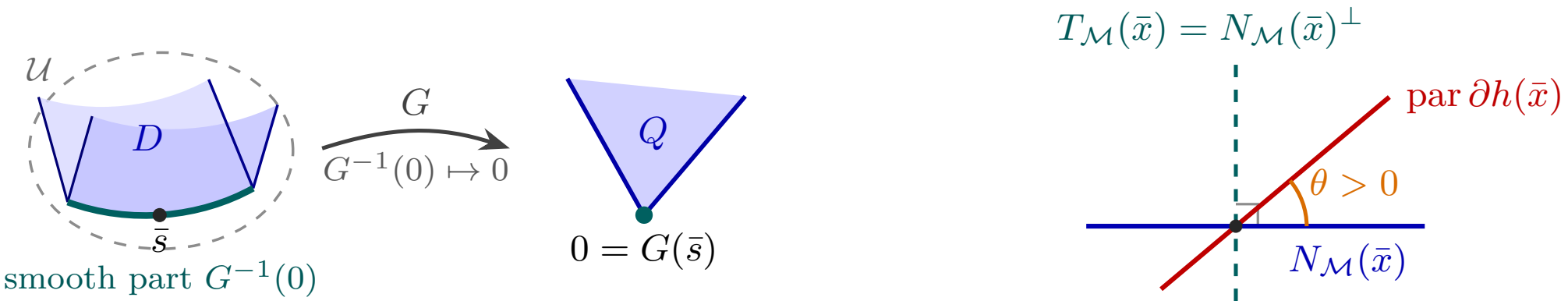
\begin{figure}[!htb]
\centering
\begin{minipage}[b]{0.55\linewidth}
\centering
\begin{tikzpicture}[x=18.5pt,y=18.5pt, >=Stealth, inner sep=1.5pt]
  \begin{scope}[shift={(-3.25,0)}]
    \draw[dashed, black!45, line width=0.65pt] (0,0.45) ellipse (1.72 and 1.28);
    \node[black!60, font=\scriptsize] at (-1.58,1.52) {$\mathcal U$};
    \fill[blue!14, opacity=0.85]
      (-1.22,-0.22) .. controls (-0.4,-0.52) and (0.52,-0.42) .. (1.20,-0.04)
      -- (0.62,1.38)
      .. controls (-0.05,1.00) and (-0.92,0.92) .. (-1.60,1.15) -- cycle;
    \fill[blue!24, opacity=0.82]
      (-1.22,-0.22) .. controls (-0.4,-0.52) and (0.52,-0.42) .. (1.20,-0.04)
      -- (1.52,1.05)
      .. controls (0.82,0.70) and (-0.1,0.62) .. (-0.90,0.90) -- cycle;
    \draw[blue!55!black, line width=0.65pt] (1.20,-0.04) -- (1.52,1.05);
    \draw[blue!55!black, line width=0.65pt] (1.20,-0.04) -- (0.62,1.38);
    \draw[blue!45!black, line width=0.6pt] (-1.22,-0.22) -- (-0.90,0.90);
    \draw[blue!45!black, line width=0.6pt] (-1.22,-0.22) -- (-1.60,1.15);
    \draw[teal!75!black, line width=1.6pt]
      (-1.22,-0.22) .. controls (-0.4,-0.52) and (0.52,-0.42) .. (1.20,-0.04);
    \fill[black!85] (-0.02,-0.39) circle (1.7pt);
    \node[below=1.5pt, font=\footnotesize] at (-0.02,-0.39) {$\bar s$};
    \node[teal!70!black, font=\scriptsize] at (0.0,-1.22) {smooth part $G^{-1}(0)$};
    \node[blue!70!black, font=\footnotesize] at (-0.18,0.62) {$D$};
  \end{scope}
  \draw[black!75, line width=0.95pt, ->] (-1.15,0.48) to[bend left=18]
    node[above=2pt, font=\footnotesize] {$G$}
    node[below=3pt, font=\scriptsize, black!65] {$G^{-1}(0)\mapsto 0$}
    (1.30,0.48);
  \begin{scope}[shift={(3.05,-0.39)}]
    \fill[blue!18] (0,0) -- (-1.00,1.78) -- (1.32,1.55) -- cycle;
    \draw[blue!65!black, line width=1.05pt] (0,0) -- (-1.00,1.78);
    \draw[blue!65!black, line width=1.05pt] (0,0) -- (1.32,1.55);
    \fill[teal!75!black] (0,0) circle (2.1pt);
    \node[below=2.5pt, font=\footnotesize] at (0,0) {$0=G(\bar s)$};
    \node[blue!70!black, font=\footnotesize] at (0.12,1.06) {$Q$};
  \end{scope}
\end{tikzpicture}
\par\vspace{3pt}
{\footnotesize (a) $C^{1,1}$ cone reduction}
\end{minipage}\hfill%
\begin{minipage}[b]{0.43\linewidth}
\centering
\begin{tikzpicture}[x=19pt,y=19pt, >=Stealth, inner sep=1.5pt]
  \draw[black!45, line width=0.6pt] (0.28,0) -- (0.28,0.28) -- (0,0.28);
  \draw[dashed, teal!75!black, line width=0.95pt] (0,-0.95) -- (0,2.05);
  \node[above=2pt, text=teal!70!black, font=\footnotesize, xshift=-6pt] at (0,2.05)
    {$T_{\mathcal M}(\bar x)=N_{\mathcal M}(\bar x)^\perp$};
  \draw[blue!70!black, line width=1.15pt] (-1.90,0) -- (2.40,0)
    node[below left=2pt, text=blue!70!black, font=\footnotesize] {$N_{\mathcal M}(\bar x)$};
  \draw[red!75!black, line width=1.15pt] (-0.95,-0.80) -- (1.95,1.64)
    node[right=2pt, text=red!75!black, font=\footnotesize] {$\parr\partial h(\bar x)$};
  \draw[orange!85!black, line width=0.95pt] (0.90,0) arc (0:40:0.90);
  \node[orange!85!black, font=\footnotesize] at (20:1.60) {$\theta>0$};
  \fill[black!85] (0,0) circle (1.6pt);
\end{tikzpicture}
\par\vspace{3pt}
{\footnotesize (b) Lifted CND ($\theta>0$) vs.\ orthogonality}
\end{minipage}
\caption{\small Geometric intuition for Section~\ref{sec:sufficient}.
\textup{(a)}~A $C^{1,1}$ cone reduction $D\cap\mathcal U=\{s\in\mathcal U:G(s)\in Q\}$
maps the local $C^{1,1}$ submanifold $G^{-1}(0)$ passing through $\bar s$ to the apex $0$ of
a pointed closed convex cone $Q$, isolating the nonsmooth transverse geometry at $0$.
\textup{(b)}~For $A=I$ and a smooth manifold $\mathcal C=\mathcal M$
(Remark~\ref{rem:transversality-comparison}), lifted CND~\eqref{eq:lifted-cnd}
requires only trivial intersection of $N_{\mathcal M}(\bar x)$ and
$\parr\partial h(\bar x)$ (positive minimum principal angle
$\theta>0$ when both subspaces are nonzero), whereas normal compatibility requires
the orthogonal inclusion $\parr\partial h(\bar x)\subseteq T_{\mathcal M}(\bar x)$.}
\label{fig:cone-and-cnd}
\end{figure}\par
\begin{proposition}[Graph metric regularity and lifted CND]\label{prop:cone-equivalence}
Suppose Assumption~\ref{ass:standing} holds and fix a KKT graph
point $\bar p=(\bar x,\bar n,A\bar x,\bar\lambda)\in\Gamma_\star$.
If~\conceptref{eq:mr} holds at $(\bar p,0)$, then~\conceptref{eq:cnd}
holds at $(\bar x,h(A\bar x))$. The converse holds if $\mathcal C$ and $\epi h$
are $C^{1,1}$ cone reducible at $\bar x$ and $(A\bar x,h(A\bar x))$, respectively.
Thus the two reductions and~\eqref{eq:lifted-cnd} at each $\bar x\in\mathcal S$
imply Assumption~\ref{ass:eb}.
\end{proposition}
\begin{proof}
\emph{Necessity.} Suppose~\conceptref{eq:mr} holds at $(\bar p,0)$ with
constants $\kappa,\delta>0$, while~\eqref{eq:lifted-cnd} fails at $\bar x$.
Then there exists $0\ne e_0\in\parr\partial h(A\bar x)$ with
$A^*e_0\in\operatorname{span}N_{\mathcal C}(\bar x)$. By Section~\ref{sec:standing},
$N_{\mathcal C}(\bar x)$ is a convex cone and $\partial h(A\bar x)$ is convex. Writing
$e_0=\sum_j\alpha_j(\lambda_j-\lambda_j')$ with $\alpha_j>0$
and $\lambda_j,\lambda_j'\in\partial h(A\bar x)$ and normalizing
by $\sum_j\alpha_j$ yields $\tilde\lambda_1,\tilde\lambda_2\in\partial h(A\bar x)$
and $\gamma_0>0$ with $\tilde\lambda_1-\tilde\lambda_2=\gamma_0 e_0$, while
$\operatorname{span}N_{\mathcal C}(\bar x)=N_{\mathcal C}(\bar x)-N_{\mathcal C}(\bar x)$
furnishes $\tilde n_1,\tilde n_2\in N_{\mathcal C}(\bar x)$ with
$\tilde n_1-\tilde n_2=-\gamma_0 A^*e_0$. Taking a convex combination with
$(\bar n,\bar\lambda)$ for a fixed small $\theta\in(0,1)$,
\[
n_i:=(1-\theta)\bar n+\theta\tilde n_i\in N_{\mathcal C}(\bar x),\qquad
\lambda_i:=(1-\theta)\bar\lambda+\theta\tilde\lambda_i\in\partial h(A\bar x)
\qquad(i=1,2),
\]
places both $p_i:=(\bar x,n_i,A\bar x,\lambda_i)\in\Gamma$ inside
$\B_\delta(\bar p)$ with $e:=\lambda_1-\lambda_2=\theta\gamma_0 e_0\ne 0$ and
$n_1-n_2=-A^*e$.\par
For any $t>0$ with $t\norm{e}<\delta$, applying~\conceptref{eq:mr} to $p_1$ with
$b=te$ produces $p'=(x',n',z',\lambda')\in\Gamma\cap\mathcal E_{te}$ satisfying
$Ax'-z'=te$ and $\norm{p'-p_1}\le\kappa\norm{e}\,t$. Using~\eqref{eq:support-inequalities} in both directions
between $p'$ and $p_2$ gives a constant $c_3>0$ (independent of small $t$) such
that
\[
\begin{aligned}
-c_3 t^2
&\le\ip{n'-n_2}{x'-\bar x}+\ip{\lambda'-\lambda_2}{z'-A\bar x}\\
&=\ip{-A^*e}{x'-\bar x}+\ip{e}{z'-A\bar x}
  +\ip{n'-n_1}{x'-\bar x}+\ip{\lambda'-\lambda_1}{z'-A\bar x}\\
&=-\ip{e}{Ax'-z'}
  +\ip{n'-n_1}{x'-\bar x}+\ip{\lambda'-\lambda_1}{z'-A\bar x}\\
&\le -t\norm{e}^2+2\kappa^2\norm{e}^2 t^2.
\end{aligned}
\]
Dividing by $t$ and letting $t\downarrow 0$ yields $\norm{e}^2\le 0$,
contradicting $e\ne 0$. This proves~\eqref{eq:lifted-cnd},
which is equivalent to~\conceptref{eq:cnd} by
Lemma~\ref{lem:lifted-cnd}.\par
\emph{Sufficiency under cone reducibility.}
Assume~\conceptref{eq:cnd}. In the notation of
Section~\ref{sec:lifted-cnd}, let
$(G_{\mathcal C},Q_{\mathcal C})$ and $(G_h,Q_h)$ be the $C^{1,1}$ cone
reductions of $\mathcal C$ at $\bar x$ and of $\epi h$ at $\bar z_h$ (omitting
the $G_{\mathcal C}$-component when $\bar x\in\operatorname{int}\mathcal C$).
To vary the coupling at fixed cone coordinates, define
\[
 G(x,z,\tau):=\bigl(G_{\mathcal C}(x),G_h(z,\tau),Ax-z\bigr).
\]
We first show that $DG(\bar w)$ is surjective. If
$(\mu,\alpha,e)\in\ker DG(\bar w)^*$, then
\[
 DG_{\mathcal C}(\bar x)^*\mu=-A^*e,\qquad
 DG_h(\bar z_h)^*\alpha=(e,0).
\]
For either reduction $G_i$ at its reference point $\bar s$,
the normal cone formula gives $N_{G_i^{-1}(Q_i)}(\bar s)=DG_i(\bar s)^*Q_i^\circ$
\citep[Theorem~6.14]{RockafellarWets1998}. Since $Q_i$ is pointed,
$Q_i^\circ$ spans the codomain of $G_i$. Thus
$(-A^*e,e,0)\in\ker F^*\cap\operatorname{span}N_D(\bar w)$, so~\conceptref{eq:cnd}
forces $e=0$ by the dual characterization in Lemma~\ref{lem:lifted-cnd}.
Injectivity of $DG_{\mathcal C}(\bar x)^*$ and $DG_h(\bar z_h)^*$
then gives $\mu=\alpha=0$.
By metric regularity of smooth submersions \citep[Example~9.44]{RockafellarWets1998},
there exist constants $c_1,\delta_1>0$ such that
$\dist(w,G^{-1}(y'))\le c_1\norm{G(w)-y'}$ for all $w\in\B_{\delta_1}(\bar w)$
and $y'\in\B_{\delta_1}(0)$.\par
Take $p=(x,n,z,\lambda)\in\Gamma\cap\B_\delta(\bar p)$ and $b\in\B_\delta(0)$,
and set $\tau:=h(z)$, $w:=(x,z,\tau)$, and $r:=\norm{Ax-z-b}$. By Lipschitz
continuity of $h$ and continuity of $G$, for $\delta>0$ sufficiently small we
have $w\in\B_{\delta_1}(\bar w)$ and
$y':=(G_{\mathcal C}(x),G_h(z,\tau),b)\in\B_{\delta_1}(0)$. Since
$\norm{G(w)-y'}=r$, after increasing $c_1$ if necessary,
choose $\widehat w=(\widehat x,\widehat z,\widehat\tau)$
satisfying
\[
G_{\mathcal C}(\widehat x)=G_{\mathcal C}(x),\qquad
G_h(\widehat z,\widehat\tau)=G_h(z,\tau),\qquad
A\widehat x-\widehat z=b,\qquad
\norm{\widehat w-w}\le c_1 r.
\]
For small $\delta$, both reductions apply at $\widehat w$ and give $\widehat x\in\mathcal C$ and
$(\widehat z,\widehat\tau)\in\epi h$.\par
To correct the dual variables, note that $DG_{\mathcal C}$ and $DG_h$ remain
surjective near $\bar x$ and $\bar z_h$. By
\citet[Theorems~6.14 and~8.9]{RockafellarWets1998}, there exist
$\mu\in N_{Q_{\mathcal C}}(G_{\mathcal C}(x))$ and
$\alpha\in N_{Q_h}(G_h(z,\tau))$ such that
\[
n=DG_{\mathcal C}(x)^*\mu,\qquad (\lambda,-1)=DG_h(z,\tau)^*\alpha.
\]
Because $DG_{\mathcal C}(x)^*$ and $DG_h(z,\tau)^*$ have uniformly positive
smallest singular values near $(\bar x,\bar z_h)$ and $(n,\lambda)$ is bounded
on $\B_\delta(\bar p)$, the multipliers $\mu,\alpha$ remain uniformly bounded.
Since $\widehat w$ preserves the values of $G_{\mathcal C}$ and $G_h$, the same
pair $(\mu,\alpha)$ satisfies
$\mu\in N_{Q_{\mathcal C}}(G_{\mathcal C}(\widehat x))$ and
$\alpha\in N_{Q_h}(G_h(\widehat z,\widehat\tau))$. Setting
\[
\widehat n:=DG_{\mathcal C}(\widehat x)^*\mu\in N_{\mathcal C}(\widehat x),
\qquad
(v,-s):=DG_h(\widehat z,\widehat\tau)^*\alpha\in N_{\epi h}(\widehat z,\widehat\tau),
\]
local Lipschitz continuity of $DG_{\mathcal C}$ and $DG_h$ gives a uniform
constant $c_2>0$ such that
\[
\norm{\widehat n-n}+\norm{v-\lambda}+|s-1|\le c_2\norm{\widehat w-w}\le c_1 c_2 r.
\]
Shrinking $\delta>0$ so that $c_1 c_2 r\le 1/2$ guarantees $s\ge 1/2>0$.
In particular, $(v,-s)\ne 0$; because $h$ is continuous, the normal cone to
$\epi h$ vanishes on its strict interior, forcing $\widehat\tau=h(\widehat z)$.
Setting $\widehat\lambda:=v/s$, we obtain
$(\widehat\lambda,-1)\in N_{\epi h}(\widehat z,h(\widehat z))$, hence
$\widehat\lambda\in\partial h(\widehat z)$
\citep[Theorem~8.9]{RockafellarWets1998}, with
\[
\norm{\widehat\lambda-\lambda}
=\frac{\norm{(v-\lambda)+(1-s)\lambda}}{s}
\le 2\bigl(\norm{v-\lambda}+L_h|s-1|\bigr)
\le 2(1+L_h)c_1 c_2 r.
\]
Thus $\widehat p:=(\widehat x,\widehat n,\widehat z,\widehat\lambda)\in\Gamma\cap\mathcal E_b$
satisfies $\norm{\widehat p-p}\le\kappa r$ for a uniform $\kappa>0$, proving~\conceptref{eq:mr}.
Taking $b=0$ yields~\conceptref{eq:eb}, which gives the last assertion.
\end{proof}
\subsection{Subtransversality beyond metric regularity}\label{sec:beyond-cone}
The following example satisfies Assumptions~\ref{ass:standing} and~\ref{ass:eb}
(so Theorem~\ref{thm:main-admm} applies to both splittings), even though both
graph metric regularity~\conceptref{eq:mr} and $C^{1,1}$ cone
reducibility fail at the unique primal KKT point.\par
\begin{example}[Graph subtransversality without metric regularity or cone reducibility]\label{ex:beyond-cone}
Take $A=I_4$ on $\R^4$ with $x=(s,t,u,w)$, and set
\[
\begin{gathered}
\mathcal C:=\bigl\{(s,t,u,w)\in\R^4:\ |s|^{3/2}\le t\le 1,\ |u|\le 1,\ 0\le w\le 1\bigr\},\\
f(x):=t-\frac{t^2}{4},
\qquad
h(z):=\phi(|z_3|)+|z_4|,
\end{gathered}
\]
where $\phi(r):=\tfrac23 r^{3/2}$ for $0\le r\le 1$ and $\phi(r):=r-\tfrac13$
for $r>1$. Here $\mathcal C$ is compact and convex (uniformly prox-regular with
arbitrary $r_{\mathcal C}>0$), $\nabla f$ is globally Lipschitz, and $h$ is
convex and globally Lipschitz, so Assumption~\ref{ass:standing} holds.\par
\emph{KKT set.}
Testing $0\in\mathcal C$ against any $n\in N_{\mathcal C}(x)$ gives
$\ip{n}{x}\ge 0$. At any KKT point $(x,n,x,\lambda)\in\Gamma_\star$,
$0\ge\ip{\nabla f(x)+\lambda}{x}=t(1-t/2)+|u|^{3/2}+w\ge 0$, forcing $x=0$ as
the unique primal KKT point, with KKT multiplier family
$\lambda=\alpha e_4$ and $n=-e_2-\alpha e_4$ for $\alpha\in[0,1]$.\par
\emph{Verification of~\conceptref{eq:eb}.}
For any $p=(x,n,z,\lambda)\in\Gamma$ near the KKT graph point
$(0,-e_2-\alpha e_4,0,\alpha e_4)$ (so $|z_3|<1$, $|u|<1$, and $w<1$), set
$\widehat x=\widehat z:=(s,t,z_3,\widehat w)$, $\widehat n:=n$, and
$\widehat\lambda:=\lambda$, where $\widehat w:=w$ if $w>0$ and $z_4>0$, and
$\widehat w:=0$ otherwise. Since $u,z_3\in(-1,1)$, $n_3=0$ and $n\in N_{\mathcal C}(\widehat x)$ in
the first three coordinates. In the fourth coordinate, if $w>0$ and $z_4>0$,
then $\widehat w=w>0$ keeps both inclusions valid ($\lambda_4=1\in\partial|\widehat w|$);
otherwise $wz_4\le 0$, so $\widehat w=0$ gives $w^2+z_4^2\le(w-z_4)^2$, while
$w<1$ implies $n_4\in(-\infty,0]=N_{[0,1]}(0)$ and $\lambda_4\in[-1,1]=\partial|\cdot|(0)$.
Thus $\widehat p=(\widehat x,n,\widehat x,\lambda)\in\Gamma\cap\mathcal E$ and
$\norm{\widehat p-p}^2=(s-z_1)^2+(t-z_2)^2+(u-z_3)^2+(\widehat w-w)^2+(\widehat w-z_4)^2\le\norm{x-z}^2$,
proving~\conceptref{eq:eb} with $\kappa=1$.\par
\emph{Failure of~\conceptref{eq:mr}.}
Since $A=I_4$ and
$e_4\in\parr\partial h(0)\cap\operatorname{span}N_{\mathcal C}(0)$,
Lemma~\ref{lem:lifted-cnd} rules out~\conceptref{eq:cnd} at the origin.
By Proposition~\ref{prop:cone-equivalence},~\conceptref{eq:mr} fails at
every KKT graph point.\par
\emph{Failure of both $C^{1,1}$ cone reductions.}
Suppose a closed set $D\ni 0$ admits a $C^{1,1}$ cone reduction
$D\cap\mathcal U=\{s\in\mathcal U:G(s)\in Q\}$ at $0$. If $d,-d\in T_D(0)$, then
$\pm DG(0)d\in Q$; pointedness of $Q$ forces $DG(0)d=0$. Choosing a linear
right inverse $R_G$ of $DG(0)$ and applying the $C^1$ implicit function theorem
to $(\varepsilon,y)\mapsto G(\varepsilon d+R_Gy)=0$ yields a curve
$s(\varepsilon)=\varepsilon d+R_Gy(\varepsilon)\in G^{-1}(0)\subset D$ with
$y(\varepsilon)=O(|\varepsilon|)$ by differentiability;
expanding $0=G(\varepsilon d+R_Gy(\varepsilon))=y(\varepsilon)+O((|\varepsilon|+\norm{y(\varepsilon)})^2)$
using local Lipschitz continuity of $DG$ then gives $y(\varepsilon)=O(\varepsilon^2)$. For $D=\mathcal C$, the boundary curve
$(s,|s|^{3/2},0,0)$ shows $\pm e_1\in T_{\mathcal C}(0)$, so $s(\varepsilon)$
would have second coordinate $O(\varepsilon^2)$ yet at least
$|\varepsilon+O(\varepsilon^2)|^{3/2}$, a contradiction. For $D=\epi h$, the
boundary curve $(z_3 e_3,\phi(|z_3|))$ shows $\pm(e_3,0)\in T_{\epi h}(0)$, so
$s(\varepsilon)$ would have epigraph height $O(\varepsilon^2)$ yet at least
$\tfrac23|\varepsilon+O(\varepsilon^2)|^{3/2}$, again a contradiction.
\end{example}
Therefore, subtransversality~\conceptref{eq:eb} is strictly weaker
than graph metric regularity~\conceptref{eq:mr} and the $C^{1,1}$ cone-reducibility
and lifted CND criterion of Proposition~\ref{prop:cone-equivalence}.\par
\section{Applications}\label{sec:applications}
We apply Theorem~\ref{thm:main-admm} to Examples~\ref{ex:intro-manifold}--\ref{ex:intro-dpcp}.
Example~\ref{ex:intro-manifold} is verified through the
$C^{1,1}$ cone-reducibility and lifted CND criterion of
Proposition~\ref{prop:cone-equivalence} (where~\conceptref{eq:mr} holds). For
Example~\ref{ex:intro-weber}, we obtain an exact characterization of both lifted
CND and~\conceptref{eq:eb}, showing that~\conceptref{eq:eb} still holds at
some stationary boundary sites where~\conceptref{eq:mr} fails. Finally,
Example~\ref{ex:intro-dpcp} verifies~\conceptref{eq:eb} directly
via Hoffman's error bound even when \conceptref{eq:mr} fails due to
non-unique KKT multipliers. Section~\ref{sec:app-counterexamples} presents three counterexamples.\par
\subsection{\texorpdfstring{Applications and numerical illustrations}{Applications and numerical illustrations}}\label{sec:application-examples}
\subsubsection{\texorpdfstring{Epigraph reduction for weighted $\ell_2$ affine compositions}{Epigraph reduction for weighted l2 affine compositions}}\label{sec:app-block-norm}
To apply Proposition~\ref{prop:cone-equivalence} to
Examples~\ref{ex:intro-manifold} and~\ref{ex:intro-weber}, we first establish
$C^{1,1}$ cone reducibility and compute $\parr\partial h$ for their shared
regularizer class.\par
\begin{lemma}[Weighted $\ell_2$ affine compositions]\label{lem:block-norm-reduction}
Let $h(z)=\sum_{i=1}^N\omega_i\norm{L_i z-a_i}_2$ with weights $\omega_i>0$,
linear maps $L_i:\R^m\to\R^{d_i}$, and offsets $a_i\in\R^{d_i}$. Then $h$ is
convex (hence uniformly prox-regular with $\mu_h=0$), globally Lipschitz, and
$\epi h$ is $C^{1,1}$ cone reducible at every $(\bar z,h(\bar z))$. Moreover,
with $J:=\{i:L_i\bar z=a_i\}$,
$\parr\partial h(\bar z)=\sum_{i\in J}\ran L_i^*$.
\end{lemma}
\begin{proof}
Convexity and global Lipschitz continuity (with constant
$\sum_{i=1}^N\omega_i\norm{L_i}$) are immediate. Fix $\bar z$, set
$J^c:=\{1,\ldots,N\}\setminus J$, $L_J d:=(L_i d)_{i\in J}$, and
$V_J:=\ran L_J\subset\prod_{i\in J}\R^{d_i}$ (with $V_J=\{0\}$ if $J=\emptyset$).
Near $\bar z$, $h_{J^c}(z):=\sum_{i\in J^c}\omega_i\norm{L_i z-a_i}_2$ is
$C^\infty$, and
\[
G_h(z,\tau):=\bigl(L_J(z-\bar z),\,\tau-h_{J^c}(z)\bigr),\qquad
Q_h:=\Bigl\{(v,s)\in V_J\times\R:\ \sum_{i\in J}\omega_i\norm{v_i}_2\le s\Bigr\}
\]
define a $C^\infty$ (hence $C^{1,1}$) cone reduction of $\epi h$ at
$(\bar z,h(\bar z))$: $Q_h$ is closed, convex, and pointed,
$G_h(\bar z,h(\bar z))=0$, and $DG_h(\bar z,h(\bar z))[d,s]=(L_J d,\,s-Dh_{J^c}(\bar z)[d])$
is surjective onto $V_J\times\R$. By convex subdifferential calculus
\citep[Theorem~10.6 and Corollary~10.9]{RockafellarWets1998},
$\partial h(\bar z)=\nabla h_{J^c}(\bar z)+\sum_{i\in J}\omega_i L_i^*\B$,
whence $\parr\partial h(\bar z)=\sum_{i\in J}\ran L_i^*$.
\end{proof}
\subsubsection{Row-sparse \texorpdfstring{{PCA}}{PCA} on the generalized Stiefel manifold}\label{sec:app-stiefel}
In Example~\ref{ex:intro-manifold}, $A=I$,
$\mathcal C=\St_{\Theta}(n,r)=\{X\in\R^{n\times r}:X^\top \Theta X=I_r\}$ with $\Theta\succ 0$, and
$h(X)=\sum_{i=1}^n\omega_i\norm{X_{i:}}_2$.\par
\begin{corollary}[Row-$\ell_{2,1}$ regularization on $\St_{\Theta}(n,r)$]\label{cor:l21-stiefel}
For any symmetric positive definite $\Theta\in\R^{n\times n}$, $1\le r\le n$, and
any loss $f$ with globally Lipschitz gradient (in particular
$f(X)=-\tfrac12\operatorname{tr}(X^\top SX)$), Assumptions~\ref{ass:standing}
and~\ref{ass:eb} hold on $\mathcal C=\St_{\Theta}(n,r)$ with
$r_{\mathcal C}=\sqrt{\lambda_{\min}(\Theta)}/\lambda_{\max}(\Theta)$. Consequently,
Theorem~\ref{thm:main-admm} applies to both the
MADMM-type partial splitting~\citep{KovnatskyGlashoffBronstein2016}
and the SOC-type full
splitting~\citep{LaiOsher2014,OzolinsLaiCaflischOsher2013} for
Example~\ref{ex:intro-manifold}.
\end{corollary}
\begin{proof}
For $G(X):=X^\top \Theta X-I_r$, $DG(X)[V]=X^\top \Theta V+V^\top \Theta X$ maps $V=\tfrac12 XH$
to any $H$ in the space $\Sym(r)$ of $r\times r$ real symmetric
matrices, so $DG(X)$ is surjective, $\mathcal C$ is a compact
smooth submanifold ($\norm{X}_F^2\le r/\lambda_{\min}(\Theta)$), hence $C^{1,1}$
cone reducible everywhere (Example~\ref{ex:cone-reducible-classes}),
with $N_{\mathcal C}(X)=\{\Theta XH:H\in\Sym(r)\}$. For
any $X,X'\in\mathcal C$ with $D:=X'-X$, the identity
$X^\top \Theta D+D^\top \Theta X=-D^\top \Theta D$ and
$\norm{\Theta XH}_F\ge\sqrt{\lambda_{\min}(\Theta)}\norm{\Theta^{1/2}XH}_F=\sqrt{\lambda_{\min}(\Theta)}\norm{H}_F$
yield
\[
\ip{\Theta XH}{D}=-\tfrac12\ip{H}{D^\top \Theta D}
\le\frac{\lambda_{\max}(\Theta)}{2\sqrt{\lambda_{\min}(\Theta)}}\norm{\Theta XH}_F\norm{D}_F^2,
\]
verifying~\eqref{eq:support-inequalities} with
$r_{\mathcal C}=\sqrt{\lambda_{\min}(\Theta)}/\lambda_{\max}(\Theta)$.
By Lemma~\ref{lem:block-norm-reduction}, $h$ satisfies
Assumption~\ref{ass:standing}, $\epi h$ is $C^{1,1}$ cone reducible
everywhere, and $\parr\partial h(X)=\{W:W_{i:}=0\text{ whenever }X_{i:}\ne 0\}$.
If $W=\Theta XH\in\parr\partial h(X)\cap N_{\mathcal C}(X)$, then
$X^\top W=0$ (as $W_{i:}=0$ whenever $X_{i:}\ne 0$), so
$H=(X^\top \Theta X)H=X^\top W=0$; hence $W=0$ and~\eqref{eq:lifted-cnd} holds at every
$X\in\mathcal C$. By Proposition~\ref{prop:cone-equivalence}, this suffices to verify Assumption~\ref{ass:eb}.
\end{proof}
{Moreover, for $f(X)=-\tfrac12\operatorname{tr}(X^\top SX)$ (or any
semi-algebraic loss $f$), the original objective $\varphi$
is semi-algebraic and therefore satisfies the {K{\L}} property with some exponent
$\theta\in[0,1)$ at every point of
$\mathcal C$~\citep[Section~4.3]{AttouchBolteRedontSoubeyran2010}. Hence
Theorem~\ref{thm:linear} guarantees whole-sequence convergence of the
primal--dual iterates for both splittings.}\par
\begin{remark}[Failure of normal compatibility for non-diagonal $\Theta$]\label{rem:stiefel-nonorthogonal}
Whenever $1\le r<n$ and $\Theta\succ 0$ is non-diagonal ($\Theta_{ji}\ne 0$ for some
$j\ne i$), the normal compatibility condition of
\citet[Assumption~3.2]{SiDengHuang2026} fails on $\St_{\Theta}(n,r)$ even though
lifted CND holds everywhere. Extending $x_1:=\Theta_{ii}^{-1/2}e_i$ to a
$\Theta$-orthonormal matrix $X=[x_1,\ldots,x_r]\in\St_{\Theta}(n,r)$ inside
$\{x\in\R^n:x_j=0\}$ gives $X_{j:}=0$, so $W:=e_j e_1^\top\in\parr\partial h(X)$
and $U:=(\Theta x_1)e_1^\top\in N_{\mathcal C}(X)$ satisfy
$\ip{W}{U}=\Theta_{ii}^{-1/2}\Theta_{ji}\ne 0$, violating
$\parr\partial h(X)\subseteq N_{\mathcal C}(X)^\perp$
(Remark~\ref{rem:transversality-comparison}).
\end{remark}
\subsubsection{Facility location with forbidden regions}\label{sec:app-weber}
In Example~\ref{ex:intro-weber}, $f=0$, $Ax=(x,\ldots,x)$, and
$h(z)=\sum_{j=1}^{N_{\mathrm{site}}} \omega_j\norm{z_j-a_j}_2$ on $(\R^2)^{N_{\mathrm{site}}}$ with $s,N_{\mathrm{site}}\ge 1$.\par
\begin{corollary}[Facility location with forbidden regions]\label{cor:weber}
In Example~\ref{ex:intro-weber}, define the following two vectors for each site $a_i\in\partial\mathcal C$.
\[
g_i:=\sum_{j\ne i}\omega_j\frac{a_i-a_j}{\norm{a_i-a_j}},
\qquad v_i:=\Proj_{T_{\mathcal C}(a_i)}(-g_i).
\]
Lifted CND holds throughout $\mathcal S$ if and only if
$\norm{v_i}>\omega_i$ for every boundary site.
Assumption~\ref{ass:eb} holds if and only if every boundary site satisfies
\[
\norm{v_i}\ne\omega_i
\qquad\text{or}\qquad
v_i\in\operatorname{int}T_{\mathcal C}(a_i).
\]
Under this condition, Theorem~\ref{thm:main-admm} applies to both splittings.
\end{corollary}
\begin{proof}
The active constraints satisfy LICQ, so $\mathcal C$ is $C^{1,1}$ cone
reducible (Example~\ref{ex:cone-reducible-classes}). The first inequality
in~\eqref{eq:support-inequalities} holds with $r_{\mathcal C}=\min_\ell r_\ell$
by convexity of the rectangle and, on each circle, by expanding
$\norm{x'-c_\ell}^2\ge r_\ell^2$ about $x$.
Compactness of $\mathcal C$ gives level-boundedness, and
Lemma~\ref{lem:block-norm-reduction} verifies the conditions on $h$ in
Assumption~\ref{ass:standing} and $C^{1,1}$ cone reducibility of $\epi h$.\par
By the same lemma, $\parr\partial h(Ax)=\{0\}$ away from the sites.
At a feasible site $a_i$, it consists of all vectors $e$ supported on block $i$.
For such $e$, $A^*e=(e)_i$, so~\eqref{eq:lifted-cnd} reduces to
$N_{\mathcal C}(a_i)=\{0\}$. Thus lifted CND fails precisely at boundary sites.
Since $A^*\partial h(Aa_i)=g_i+\omega_i\B$, a boundary site belongs to
$\mathcal S$ exactly when
$\dist(-g_i,N_{\mathcal C}(a_i))=\norm{v_i}\le\omega_i$.
This proves the first claim. By Proposition~\ref{prop:cone-equivalence},
it remains to check~\conceptref{eq:eb} at boundary sites.\par
Suppose~\conceptref{eq:eb} fails at $\bar p=(a,\bar n,Aa,\bar\lambda)\in\Gamma_\star$
with $a=a_i$. Choose $p_k=(x_k,n_k,z_k,\lambda_k)\in\Gamma$ tending to $\bar p$
with $r_k:=\norm{Ax_k-z_k}>0$ and $\dist(p_k,\Gamma\cap\mathcal E)/r_k\to\infty$.
Write $t_k:=\norm{x_k-a}$, $z_{i,k}:=(z_k)_i$, and
$\lambda_{i,k}:=(\lambda_k)_i$. Edge normals remain normal at adjacent corners,
and the unit radial normal is Lipschitz on each circle. Thus
$\dist(n_k,N_{\mathcal C}(a))=O(t_k)$ since $(n_k)$ is bounded.
To restore feasibility, set $(\widehat x_k,\widehat z_k)=(a,Aa)$ and project
$n_k$ onto $N_{\mathcal C}(a)$. We can retain $\lambda_{i,k}\in\omega_i\B$
and update the remaining multipliers using locally Lipschitz gradients.
Thus $\dist(p_k,\Gamma\cap\mathcal E)=O(t_k+r_k)$, forcing $r_k=o(t_k)$.
Along a subsequence,
\[
(x_k-a)/t_k,\ (z_{i,k}-a)/t_k\to d\in T_{\mathcal C}(a),
\qquad \norm{d}=1,\qquad \bar\lambda_i=\omega_i d.
\]
Applying~\eqref{eq:support-inequalities} in both directions between $x_k$
and $a$ gives $\ip{\bar n}{d}=0$. Thus $-g_i=\bar n+\omega_i d$ is the
Moreau decomposition \citep[Exercise~12.22]{RockafellarWets1998}, so $v_i=\omega_i d$. If $d\in\operatorname{int}T_{\mathcal C}(a)$,
all active constraints decrease strictly along $d$, so $x_k$ and $z_{i,k}$
eventually lie in $\operatorname{int}\mathcal C$. Setting $\widehat x_k=z_{i,k}$ and
$\widehat z_k=A\widehat x_k$, keeping $n_k=0$ and $\lambda_{i,k}$, and
updating the other gradients would then restore feasibility at cost
$O(r_k)$, contradicting the choice of $p_k$.
Thus $d\in\partial T_{\mathcal C}(a)$.\par
Conversely, let $v_i=\omega_i d$ with $\norm{d}=1$ and
$d\in\partial T_{\mathcal C}(a)$, where $a=a_i$. Let $x_t=a+td+O(t^2)$ trace the edge or arc
leaving $a$ in direction $d$, with outward unit normal $\nu_t\to\nu$
as $t\downarrow 0$. At a corner $d$ selects the edge. Thus
$N_{\mathcal C}(a)\cap d^\perp=\R_+\nu$, so $-g_i-v_i=\alpha\nu$ for some
$\alpha\ge 0$. Set
\[
n_t=\alpha\nu_t,\qquad
z_{i,t}=a+td+\frac{t^2}{r_{\mathcal C}}\nu,\qquad
z_{j,t}=x_t\ (j\ne i),\qquad \lambda_t=\nabla h(z_t).
\]
Then $p_t=(x_t,n_t,z_t,\lambda_t)\in\Gamma$ approaches a KKT graph point
since $\lambda_{i,t}\to v_i$, and $\norm{Ax_t-z_t}=O(t^2)$.
If~\conceptref{eq:eb} held there, some $\widehat p_t\in\Gamma\cap\mathcal E$
would satisfy $\norm{\widehat p_t-p_t}=O(t^2)$. In particular,
$\widehat x_t=a+td+O(t^2)$. Since
$\widehat\lambda_{i,t}=\omega_i(\widehat x_t-a)/\norm{\widehat x_t-a}$,
applying~\eqref{eq:support-inequalities} at $a$ with normal $\nu$ gives
\[
\frac{\omega_i}{r_{\mathcal C}}
=\lim_{t\downarrow 0}\frac{\ip{\nu}{\lambda_{i,t}}}{t}
=\lim_{t\downarrow 0}\frac{\ip{\nu}{\widehat\lambda_{i,t}}}{t}
\le\lim_{t\downarrow 0}\frac{\omega_i\norm{\widehat x_t-a}}{2r_{\mathcal C}t}
=\frac{\omega_i}{2r_{\mathcal C}},
\]
which contradicts the positivity of the weight $\omega_i$.
\end{proof}
{Since $\mathcal C$ is defined by finitely many polynomial
inequalities and $h\circ A$ is a weighted sum of Euclidean norms, the original
objective $\varphi$ is semi-algebraic and hence
satisfies the {K{\L}} property with some exponent $\theta\in[0,1)$ at every point of
$\mathcal C$~\citep[Section~4.3]{AttouchBolteRedontSoubeyran2010}. Under the condition of Corollary~\ref{cor:weber},
Theorem~\ref{thm:linear} gives whole-sequence primal--dual convergence
for both splittings.}\par
\subsubsection{\texorpdfstring{{DPCP}}{DPCP}}\label{sec:app-dpcp}
If $\Gamma$ is a finite union of polyhedra, only pieces containing
$\bar p$ meet a sufficiently small neighborhood of $\bar p$; applying Hoffman's
error bound~\citep{Hoffman1952} to each such piece together with $Ax=z$ and
taking the largest constant yields~\conceptref{eq:eb}. For a polytope $\mathcal C$
and a piecewise linear-quadratic $h$, this graph structure follows from
\citet[Proposition~12.30]{RockafellarWets1998} applied to $\delta_{\mathcal C}$
and $h+\tfrac{\mu_h}{2}\norm{\cdot}^2$, followed by the linear change
$(z,v)\mapsto(z,v-\mu_h z)$. In Example~\ref{ex:intro-dpcp},
$\mathcal C=\mathbb S^{n-1}$, $f=0$, $h(z)=\norm{z}_1$, and $A\in\R^{m\times n}$
is arbitrary. Although $\mathbb S^{n-1}$ makes $\Gamma$ non-polyhedral
for $n\ge 2$, $\partial\norm{\cdot}_1$ has finitely many
polyhedral conic fibers $K_\lambda=(\partial\norm{\cdot}_1)^{-1}(\lambda)$,
so Hoffman's error bound combined with radial normalization onto $\mathbb S^{n-1}$
still establishes~\conceptref{eq:eb}. Here $\mathcal C$ is compact and uniformly
prox-regular with $r_{\mathcal C}=1$, and $h$ is convex and globally Lipschitz,
so Assumption~\ref{ass:standing} holds for every matrix $A$.\par
\begin{proposition}[Subtransversality for DPCP with arbitrary $A$]\label{prop:dpcp}
For every matrix $A\in\R^{m\times n}$, Example~\ref{ex:intro-dpcp} satisfies
Assumption~\ref{ass:eb}. Thus Theorem~\ref{thm:main-admm} applies to
every scheme in Table~\ref{tab:main-results} (only the stationary $x$-update in the partial splitting requires full column rank of $A$).
\end{proposition}
\begin{proof}
Given any $p=(x,n,z,\lambda)\in\Gamma$, write $n=t x$ ($t\in\R$) and define
the polyhedral cone $K_\lambda:=\{v\in\R^m:\lambda\in\partial\norm{v}_1\}$,
characterized by $v_j=0$ when $|\lambda_j|<1$, $v_j\ge 0$ when $\lambda_j=1$,
and $v_j\le 0$ when $\lambda_j=-1$. Thus $z\in K_\lambda$. The
family $\{K_\lambda:\lambda\in[-1,1]^m\}$ has at most $3^m$ distinct cones.
Writing each equality as two opposite inequalities gives
$K_\lambda=\{v:D_\lambda v\le 0\}$.\par
Since $u=0$ satisfies $Au\in K_\lambda$, the system $D_\lambda Au\le 0$ is
feasible and satisfies
$\norm{(D_\lambda Ax)_+}\le\norm{D_\lambda}\norm{Ax-z}$
(where $(\cdot)_+$ denotes the componentwise positive part) because
$D_\lambda z\le 0$. Applying Hoffman's error bound \citep[Section~2]{Hoffman1952}
to each of the finitely many matrices $D_\lambda A$ and taking the finite
maximum of the resulting constants yields a uniform constant $H>0$ (independent
of $\lambda$) and a vector $u\in\R^n$ such that
\[
Au\in K_\lambda,\qquad \norm{u-x}\le H\norm{Ax-z}.
\]
Near any KKT graph point $\bar p=(\bar x,\bar t\bar x,A\bar x,\bar\lambda)\in\Gamma_\star$,
$|t|$ is bounded (say $|t|\le|\bar t|+1$) and $\norm{Ax-z}$ is small
enough that $\norm{u}\ge 1-\norm{u-x}\ge 1/2$. Set
\[
\widehat x:=\frac{u}{\norm{u}}\in\mathbb S^{n-1},\qquad
\widehat z:=A\widehat x,\qquad
\widehat n:=t\widehat x\in N_{\mathbb S^{n-1}}(\widehat x),\qquad
\widehat\lambda:=\lambda.
\]
Since $K_\lambda$ is a cone, $A\widehat x\in K_\lambda$, so
$\widehat\lambda\in\partial\norm{\widehat z}_1$ and
$(\widehat x,\widehat n,\widehat z,\widehat\lambda)\in\Gamma\cap\mathcal E$. For
$\norm{u}\ge 1/2$ and $\norm{x}=1$,
\[
\norm{u-x}^2=(\norm{u}-1)^2+\norm{u}\,\norm{\widehat x-x}^2
\ge\frac12\norm{\widehat x-x}^2,
\]
whence $\norm{\widehat x-x}\le\sqrt{2}\,\norm{u-x}\le\sqrt{2}\,H\norm{Ax-z}$,
$\norm{\widehat z-z}\le\norm{A}\norm{\widehat x-x}+\norm{Ax-z}$, and
$\norm{\widehat n-n}=|t|\norm{\widehat x-x}$. This establishes~\conceptref{eq:eb}.
\end{proof}
Proposition~\ref{prop:dpcp} covers instances with non-unique KKT
multipliers where graph metric regularity~\conceptref{eq:mr} fails, even when $A$
has full column rank and both $\mathbb S^{n-1}$ and $\epi\norm{\cdot}_1$ are
$C^{1,1}$ cone reducible. For instance, take
\[
A=\begin{pmatrix}
e_1^\top\\ e_2^\top\\ (e_1+e_2)^\top/\sqrt{2}\\ e_3^\top
\end{pmatrix}\in\R^{4\times 3},\qquad
\bar x=e_3,\quad \bar n=-e_3,\quad \bar\lambda=(0,0,0,1)^\top.
\]
Then $A$ has full column rank, $(1,1,-\sqrt{2},0)^\top\in\ker A^*$, and
perturbing $\bar\lambda$ along this vector by any small scalar preserves both
$\lambda\in\partial\norm{A\bar x}_1$ and $\bar n+A^*\lambda=0$. Moreover,
for every $p=(x,n,z,\lambda)\in\Gamma$ near
$\bar p=(\bar x,\bar n,A\bar x,\bar\lambda)$, the first three entries of
$\lambda$ lie in $(-1,1)$, forcing $z_1=z_2=z_3=0$; hence every attainable
perturbation $b=Ax-z$ satisfies $b_3=(b_1+b_2)/\sqrt{2}$, so~\conceptref{eq:mr}
(and~\eqref{eq:lifted-cnd}) fail at $\bar p$. Yet under the initialization conditions of
Theorem~\ref{thm:main-admm}, Proposition~\ref{prop:dpcp} guarantees that every
cluster point of either splitting (with stationary or gradient $x$-updates)
satisfies the corresponding KKT conditions.\par
{Since $\norm{Ax}_1$ is nonnegative and linear on each of finitely
many polyhedral cones, the original objective $\varphi$ has {K{\L}} exponent zero at
every point of $\mathbb S^{n-1}$ by \citet[Proposition~3.3]{ChenPanQi2026}.
Consequently, Theorem~\ref{thm:linear} guarantees R-linear convergence of the
entire primal--dual sequence and the KKT residual for both ADMM
splittings.}\par
\subsubsection{\texorpdfstring{{Numerical illustration of the convergence rates}}{Numerical illustration of the convergence rates}}\label{sec:application-rates}
\begin{figure}[!htb]
\centering
\includegraphics[width=\linewidth]{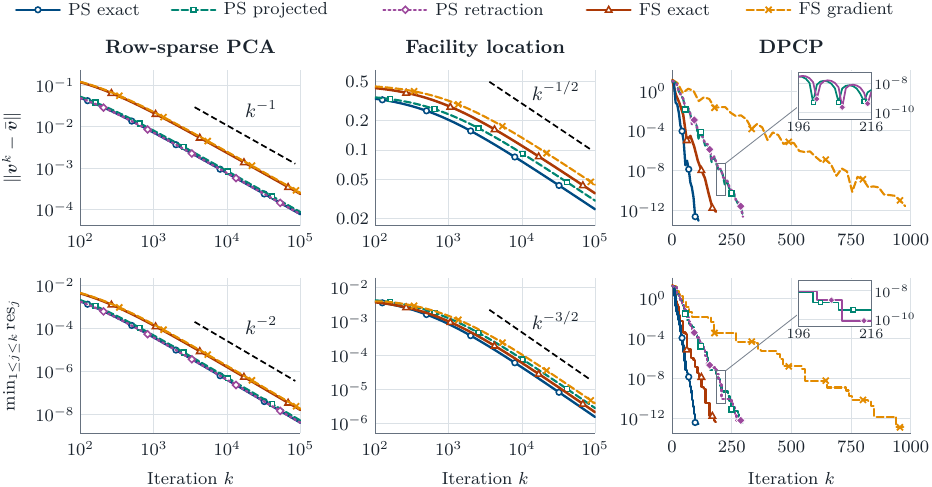}
\caption{\small{PS exact and FS exact solve the $x$-subproblems of
Theorem~\ref{thm:main-admm}\textup{(a)} and~\textup{(b)}, respectively,
with $e^{k+1}=0$ in~\eqref{eq:algorithm}. PS projected, PS retraction and FS gradient
use~\eqref{eq:direct-pg}, \eqref{eq:direct-retraction} and~\eqref{eq:copy-grad},
respectively. Dashed black lines indicate the powers in~\eqref{eq:kl-sublinear}.
For DPCP (seed~1), $\bar{\bm v}$ depends on the method.}}
\label{fig:application-rates}
\end{figure}

{
We conduct simulations for Examples~\ref{ex:intro-manifold}--\ref{ex:intro-dpcp}
using both ADMM splittings. We set $z^0=Ax^0$ and, in~\conceptref{eq:full-splitting},
$y^0=x^0$. Unless otherwise specified, all initial multipliers are zero.
We use orthogonal projection onto the unit sphere for the retraction
in~\eqref{eq:direct-retraction}. For gradient steps, we set
$\tau_{\mathcal B}=\norm{\mathcal B}^2$ except in facility location, where
$\tau_{\mathcal B}=3\norm{\mathcal B}^2/2$.
In the first two examples, let $u(t)=(\cos t,\sin t)^\top$, $\bar x=e_1$ and $\rho=8$.\par
\emph{Row-sparse PCA.}
Take $r=1$, $\Theta=I_2$, $S=\left(\begin{smallmatrix}2&1\\1&1\end{smallmatrix}\right)$,
unit weights, $x^0=u(0.1)$ and $\lambda^0=(1,1)^\top$.
As $t\downarrow0$, $\varphi(u(t))-\varphi(e_1)=t^3/2+\mathcal O(t^4)$ and
$\dist(0,\partial\varphi(u(t)))=|(\varphi\circ u)'(t)|\sim 3t^2/2$.
The gap grows linearly as $t\uparrow0$, so the K{\L} exponent is $2/3$.\par
\emph{Facility location.}
Take $\mathcal C=[-4,4]^2\setminus\B_1(0)$, sites $(2,0),(-2,0),(1,1),(1,-1)$
with respective weights $1,3,4,4$, and $x^0=u(0.14)$.
Since $\nabla(h\circ A)(e_1)=2e_1$, the normal cancels the radial component
on the arc and the gradient stays bounded away from zero in the nearby interior.
On the arc, $\varphi(u(t))-\varphi(e_1)=4t^4/9+\mathcal O(t^6)$ and the
subgradient distance is $|(\varphi\circ u)'(t)|\sim 16|t|^3/9$ as $t\to0$.
Hence the K{\L} exponent is $3/4$.\par
In Figure~\ref{fig:application-rates}, the primal--dual errors and best-iterate
KKT residuals follow the powers in~\eqref{eq:kl-sublinear}.
In both examples, $\mathrm{res}_k=\min_{1\le j\le k}\mathrm{res}_j$ for $129\le k\le10^5$,
so the last-iterate residuals also match the faster rates that
Theorem~\ref{thm:linear} gives for the best iterates.\par
\emph{DPCP.}
For 20 standard Gaussian matrices $A\in\R^{200\times20}$, we set $A_{i1}=0$
for $i\in I:=\{1,\ldots,150\}$ and normalize the rows. With
$\lambda_{I^c}=\operatorname{sign}(A_{I^c}e_1)$, the least-norm solution $\lambda_I$
of $\Proj_{e_1^\perp}A^*\lambda=0$ satisfies $\norm{\lambda_I}_\infty<7/8$ in all cases.
Thus $e_1$ is a KKT point, but $\ker A_I^*\ne\{0\}$ violates~\eqref{eq:lifted-cnd}
and hence~\conceptref{eq:mr}. With $\rho=64$ and $x^0$ a right singular vector for the
smallest singular value, all five methods attain $\mathrm{res}_k<10^{-11}$ for
16 consecutive steps on each instance. The semilog plots suggest R-linear convergence as in~\eqref{eq:linear-rate}.
\par}
\FloatBarrier
\subsection{\texorpdfstring{Sharpness and counterexamples}{Sharpness and counterexamples}}\label{sec:app-counterexamples}
A natural question is whether subtransversality~\conceptref{eq:eb} in
Theorem~\ref{thm:main-admm}\textup{(a)} can be relaxed to
{H\"older subtransversality of order $\alpha\in(0,1)$
\citep[Theorem~1(ii), eq.~(20)]{KrugerThao2014}. At $\bar p\in\Gamma_\star$,
this means that there exist $\eta,\kappa_\alpha>0$ such that}
{
\begin{equation*}\concepttag{HST}\label{eq:holder-st}
\dist(p,\Gamma\cap\mathcal E)\le\kappa_\alpha\norm{Ax-z}^\alpha
\qquad\text{for all }p=(x,n,z,\lambda)\in\Gamma\cap\B_\eta(\bar p).
\end{equation*}}
{Equivalently, $p\mapsto Ax-z$ on $\Gamma$ is H\"older metrically
subregular of order $\alpha$ at $(\bar p,0)$}~\citep[Definition~3.1]{LiMordukhovich2012}.
The next proposition shows
that the exponent $1$ in~\conceptref{eq:eb} is sharp.\par
\begin{proposition}[Sharpness of the exponent in~\conceptref{eq:eb}]
\label{prop:cone-reducibility-counterexample}
There exists a fixed instance of~\eqref{eq:composite-model} in $\R^3$
satisfying Assumption~\ref{ass:standing} with $A=I$, a circle $\mathcal C$,
linear $f$, and convex $h$. The nondegeneracy condition~\eqref{eq:lifted-cnd}
holds in the form $\parr\partial h(x)\cap N_{\mathcal C}(x)=\{0\}$
for every $x\in\mathcal C$.
{For every $0<\alpha<1$,~\conceptref{eq:holder-st} holds at every $\bar p\in\Gamma_\star$.}
However,~\conceptref{eq:eb} fails at a KKT graph point.
For every fixed $\rho\ge4$, exact partial-splitting ADMM
started from $x^0=z^0=(1,0,0)$ and $\lambda^0=0$ generates a
bounded nonconvergent trajectory with $\liminf_{k\to\infty}\norm{x^k-z^k}>0$.
Both subproblems have unique global minimizers at each iteration.
\end{proposition}
Appendix~\ref{app:cone-reducibility-counterexample} proves Proposition~\ref{prop:cone-reducibility-counterexample}.
{Figure~\ref{fig:regularity-inclusions} shows how this example and the instances in
Figure~\ref{fig:application-rates} distinguish the three conditions.}\par
Table~\ref{tab:counterexamples} summarizes the three counterexamples.\par
\begin{table}[!htb]
\centering
\small
\setlength{\tabcolsep}{4pt}
\caption{Counterexamples illustrating the hypotheses of Theorem~\ref{thm:main-admm}.}
\label{tab:counterexamples}
\begin{tabular}{@{} >{\raggedright\arraybackslash}p{0.27\textwidth}
                    >{\raggedright\arraybackslash}p{0.17\textwidth}
                    >{\raggedright\arraybackslash}p{0.34\textwidth}
                    >{\raggedright\arraybackslash}p{\dimexpr0.22\textwidth-6\tabcolsep\relax} @{}}
\toprule
\textbf{Omitted hypothesis} & \textbf{Splitting} & \textbf{Failure mode} & \textbf{Location} \\
\midrule
Subtransversality~\conceptref{eq:eb}\newline (orthogonality vs.\ entrywise $\ell_1$)
  & Partial splitting\newline (Thm.~\ref{thm:main-admm}\textup{(a)})
  & Only infeasible cluster points from a fixed feasible start with zero multiplier
  & Appendix~\ref{app:stiefel-direct-counterexample}\newline (Prop.~\ref{prop:stiefel-direct-counterexample}) \\
\midrule
Subtransversality~\conceptref{eq:eb}\newline (H\"older subtransversality for all $0<\alpha<1$)
  & Partial splitting\newline (Thm.~\ref{thm:main-admm}\textup{(a)})
  & Only infeasible cluster points from $x^0=z^0=(1,0,0)$ and $\lambda^0=0$ for all $\rho\ge4$
  & Appendix~\ref{app:cone-reducibility-counterexample}\newline (Prop.~\ref{prop:cone-reducibility-counterexample}) \\
\midrule
Initialization basin~\eqref{eq:copy-basin}\newline (\conceptref{eq:eb} holds)
  & Full splitting\newline (Thm.~\ref{thm:main-admm}\textup{(b)})
  & Exact non-KKT two-cycle with nonzero residuals
  & Appendix~\ref{app:initialization-two-cycle}\newline (Prop.~\ref{prop:cycle}) \\
\bottomrule
\end{tabular}
\end{table}\par
\FloatBarrier
\section{Conclusion}\label{sec:conclusion}
We established convergence guarantees for two fixed-parameter ADMM splittings
of nonconvex constrained composite problems under a single graph
subtransversality condition~\conceptref{eq:eb} at KKT graph points.
{For both splittings, a residual-augmented Lyapunov function
and weighted summation by parts bound cumulative dual ascent.} For
sufficiently large fixed penalty parameters, the resulting trajectories are
bounded, every cluster point satisfies the splitting KKT conditions, and the
best-iterate splitting residual decays at rate $\mathcal O(k^{-1/2})$.
Under $C^{1,1}$ cone reducibility, we further showed that
graph metric regularity is equivalent to lifted constraint nondegeneracy and
implies~\conceptref{eq:eb}, and verified the framework on three structured
applications. {If the original objective has {K{\L}} exponent
$\theta\in[0,1)$ at a primal cluster point, we show
convergence of the entire primal--dual sequence, R-linear rates for
$\theta\le 1/2$, and sublinear rates for the
iterates and KKT residuals when $\theta>1/2$. Investigating how adaptive
penalty updates interact with these rates remains an interesting direction for
future work.}\par
\section*{Use of Generative AI}
GPT-6 and GPT-6.3 were used as interactive mathematical research
assistants during the preparation of this manuscript. Starting from the authors'
conjecture that fixed-parameter ADMM converges for manifold-constrained
composite problems when the associated graphs are transverse, iterative
exchanges with GPT-6 assisted in constructing and verifying non-transverse
counterexamples (including the Stiefel--$\ell_1$ construction)
and comparing the two ADMM splittings. {The authors then requested that uniform prox-regularity
of $\mathcal C$ and $h$ be included among the standing assumptions and
directed the analysis toward the weaker graph subtransversality (metric
subregularity) condition~\conceptref{eq:eb}.} {Through} subsequent multi-turn exchanges, GPT-6.3
assisted in obtaining and simplifying the Lyapunov
convergence proof and refining the sufficient conditions and applications.
{The authors revised the outline of the paper and reorganized the proofs
to make the arguments easier to follow. They} directed the research, verified every mathematical statement and proof,
corrected or rejected generated material where necessary, and take
full responsibility for the contents of the paper.\par
\pdfbookmark[1]{References}{references}
{\small\setlength{\bibsep}{1.8pt plus 0.5pt minus 1pt}
\bibliographystyle{abbrvnat}
\bibliography{references}}
\appendix
\setlength{\abovedisplayskip}{8pt plus 2pt minus 3pt}
\setlength{\belowdisplayskip}{8pt plus 2pt minus 3pt}
\section{\texorpdfstring{Nonconvergence from a fixed Stiefel initialization}{Nonconvergence from a fixed Stiefel initialization}}
\label{app:stiefel-direct-counterexample}
Entrywise $\ell_1$ regularization on $\St(n,r):=\St_{I_n}(n,r)$ occurs in
sparse PCA and compressed modes~\citep{ChenMaSoZhang2020ManPG,OzolinsLaiCaflischOsher2013}.
For this constraint and penalty, we construct a loss for which a single
feasible initialization leads to nonconvergence for all sufficiently large $\rho$.\par
\begin{proposition}
\label{prop:stiefel-direct-counterexample}
Let $\mathcal C=\St(8,4)$, $A=I$ and $h(z)=\sum_{ij}|z_{ij}|$.
There exists a fixed $f$ with globally Lipschitz gradient for which
\conceptref{eq:holder-st} holds at all KKT graph points for a common $\alpha\in(0,1/2]$
and~\conceptref{eq:eb} fails at a KKT graph point.
For every sufficiently large fixed $\rho$, exact partial-splitting ADMM
started from $x^0=z^0=[I_4;0]$ and $\lambda^0=0$ generates a bounded
nonconvergent trajectory with $\inf_{k\ge2}\norm{x^k-z^k}>0$.
Each of the two subproblems has a unique global minimizer at every iteration.
\end{proposition}
\begin{proof}
The graph $\Gamma$ is closed and semialgebraic since
$N_{\mathcal C}(x)=x\Sym(4)$ and $\gph\partial h$ is a finite union of polyhedra.
As $\mathcal C$ is compact, $\norm{\lambda}_\infty\le1$ and $n=-\nabla f(x)-\lambda$
at KKT graph points, a closed ball contains $\Gamma_\star$ in its interior.
On $\Gamma$ in this ball, $\dist(\cdot,\Gamma\cap\mathcal E)$ and $\norm{x-z}$
are continuous semialgebraic functions with identical zeros.
The semialgebraic {\L}ojasiewicz inequality~\citep[Corollary~2.6.7]{BochnakCosteRoy1998}
gives~\conceptref{eq:holder-st} for a common $\alpha\in(0,1)$.\par
We construct a rotating orbit for each small $\tau:=1/\rho>0$, then connect
all these orbits to the same initial point using a single loss $f$.\par
\emph{Matrix coordinates.}
Let $I=I_4$, $B_1=[e_2,e_1,e_4,e_3]$, $B_2=[e_3,-e_4,e_1,-e_2]$,
and $K=B_1B_2=-B_2B_1$. For $a\in\mathbb C$ write
$E(a)=(\Re a)I+(\Im a)K$ and $B(a)=(\Re a)B_1+(\Im a)B_2$.
Then $E(a)B(b)=B(\bar a b)$ and $B(a)B(b)=E(\bar a b)$. Set
\[
 S=\begin{pmatrix}1&-1&1&1\\1&1&-1&-1\\1&1&1&1\\1&1&1&-1\end{pmatrix},
 \quad d=\sqrt{2+\sqrt2},\quad \beta=(1+i)/d,\quad R=S(dI+B(\beta))^{-1}.
\]
The identity $S^\top S=(dI+B(\beta))^2$ makes $R$ orthogonal.
Since $(dI+B(\beta))^{-1}=(dI-B(\beta))/(d^2-|\beta|^2)$, $\operatorname{sign}R=S$
and $\min_{ij}|R_{ij}|>1/4$. Identify $(l,p,v,q)\in\mathbb C^4$ with
$[E(l)+B(p);\,R(E(v)+B(q))]$. This map doubles norms and
\begin{equation}\label{eq:st-orbit-coords}
 (l,p,v,q)\in\St(8,4)
 \quad\Longleftrightarrow\quad
 |l|^2+|p|^2+|v|^2+|q|^2=1,\qquad lp+vq=0.
\end{equation}\par
\emph{Rotating orbit.}
Set $f(x)=\phi(x)-\ip{\Sigma}{x}$, $\Sigma=[I;S]$.
For $Q$ near $-1+i$ and phase $\psi$, let
\[
 v=32\tau^2,\quad q=\tau^2 Qe^{i\psi},\quad p=-vq/l,\quad
 \delta=\arcsin(v/(2l)),\quad M=iqe^{i\delta}/\tau ,
\]
where~\eqref{eq:st-orbit-coords} determines a positive real $l=1+O(\tau^4)$.
Let $x=(l,p,v,q)$, $z=(l,0,v,q)$ and $\lambda=\Sigma+(0,M,0,0)$.
A subscript $-$ denotes phase $\psi-2\delta$. Since $M-M_-=p/\tau$,
$\lambda-\lambda_-=(x-z)/\tau$. Moreover $\lambda\in\partial h(z)$
because $|M|<1$ and $v|R_{ij}|>|q|$ preserves the signs of the lower block.
These are precisely the multiplier and proximal updates.\par
Let $J$ be the $x$-subproblem objective at $(z_-,\lambda_-)$.
Then $\nabla J(x)=\nabla\phi(x)+(0,M,0,(q-q_-)/\tau)$.
To obtain the normal $xB(M/l)$, prescribe
\begin{equation}\label{eq:st-orbit-gradient}
 \nabla\phi(x)=(L,0,H,\omega q),\qquad
 L=\bar p M/l,\quad H=\bar q M/l,\quad \omega=-v^2/(\tau l^2).
\end{equation}
Indeed, $vM/l-(q-q_-)/\tau=-4\sin^2\delta\,q/\tau=\omega q$.\par
\emph{Entry from the fixed initial point.}
At phase zero, shift $z_-$ along the normal
$xN=(l-|p|^2/l,0,v-\bar q p/l,q-vp/l)$, where $N=I-B(p/l)$ is symmetric.
This preserves the zero entries of the upper block. With $\xi=-\tau+C\tau^2$, set
\[
 z^1=z_-+\xi xN,\qquad \lambda^1=\lambda_-,\qquad x^1=z^1+\tau\lambda^1 .
\]
The upper block of $z^1$ is positive diagonal and the lower block changes
by $O(\tau^3)$, preserving its signs. Thus $\lambda^1\in\partial h(z^1)$.
The coordinates of $x^1$ are
\[
 \bigl(1+C\tau^2+O(\tau^4),\ i\tau^2 Q e^{-i\delta},\
 d\tau+32\tau^2+O(\tau^3),\ \beta\tau+\tau^2 Q+O(\tau^3)\bigr).
\]
After division by $\tau^2$, the two constraint residuals
in~\eqref{eq:st-orbit-coords} extend analytically to $\tau=0$ with values
$2C+4$ and $iQ+1+i$. Their real Jacobian in $(C,\Re Q,\Im Q)$ is invertible.
The implicit function theorem therefore gives analytic $C(\tau)\to-2$,
$Q(\tau)\to-1+i$ with $x^1\in\mathcal C$.\par
Prescribe $\nabla\phi(x^1)=G_1:=(x^0-x^1)/\tau+\Sigma-x^1$.
The first $x$-subproblem gradient is then $-x^1$. The shift of $z_-$ changes the
second gradient to $x[B(M/l)-(\xi/\tau)N]$. Thus at every step the gradient
has the form $xP$ with $P$ symmetric and uniformly bounded. For any $x+D\in\mathcal C$,
$2\ip{xP}{D}=-\operatorname{tr}(PD^\top D)$ gives
\[
 J(x+D)-J(x)\ge\tfrac12(\rho-L_f-\norm{P}_{\rm op})\norm D^2.
\]
Hence every $x$-update is the unique global minimizer for large $\rho$.
The $z$-subproblem is strongly convex. From step two on,
$\norm{x^k-z^k}=2|p|>0$ and the phase advances by $2\delta$ at each step.\par
\emph{One loss for all penalties.}
For an ambient matrix $U$, let $(l_U,p_U,v_U,q_U)$ be the coordinates of
its orthogonal projection onto the matrix subspace above and put $s=\Re v_U$.
On the orbit, $s=32\tau^2$, so $l,L,H,\omega$ and $a=|q|^2$ depend only on $s$.
With primes denoting $d/ds$, set
\[
\begin{aligned}
 F(0)&=0,\qquad F'=\Re H+\Re(\bar L l')+\omega a'/2,\\
 \phi_+(U)/4&=F(s)+\Re[\bar L(l_U-l)]+(\Im H)\Im v_U
                  +\omega(|q_U|^2-a)/2 .
\end{aligned}
\]
Differentiating at $l_U=l$, $\Im v_U=0$, $|q_U|^2=a$ gives~\eqref{eq:st-orbit-gradient}.
On the first-step curve $s=d\tau+O(\tau^2)$ is analytically invertible.
Write $x^1=X_1(s)$. Since $x^1=x^0+\tau(\Sigma-x^0)+O(\tau^2)$, $G_1(0)=0$.
The function below has gradient $G_1(s)$ at $X_1(s)$.
\[
 \phi_1(U)=\int_0^s\ip{G_1(t)}{X_1'(t)}\,dt+\ip{G_1(s)}{U-X_1(s)}.
\]\par
For $r=\norm{U-x^0}$, $s/r$ tends to $d/4<0.47$ on the first-step curve
and to $16/\sqrt{1026}>0.49$ on the orbits. Blend the two functions near
$x^0$ by $\phi=\phi_1+\chi(s/r)(\phi_+-\phi_1)$, where $\chi$ is smooth,
zero below $0.47$ and one above $0.49$. Set $\phi(x^0)=0$.
Use $\phi_1$ alone where $\chi=0$. On the support of $\chi$, $s\asymp r$. The expansions in $\sqrt s$
give $(L,H,\omega)=O(s^{3/2})$ and $(l-1,a)=O(s^2)$, with each derivative
lowering the power by one. Thus for $j=0,1,2$,
$\nabla^j\phi_+=O(r^{5/2-j})$, $\nabla^j\phi_1=O(r^{2-j})$ and
$\nabla^j\chi(s/r)=O(r^{-j})$. Thus $\nabla\phi$ extends continuously by zero at $x^0$.
Bounding the Hessian along segments on either side of $x^0$ gives Lipschitz continuity.
A smooth cutoff equal to one near $x^0$ extends the loss to a global $C^{1,1}$ function.\par
\emph{Failure of~\conceptref{eq:eb}.}
At $\bar x=x^0$, $\nabla f(\bar x)=-\Sigma$ and $\Sigma\in\partial h(\bar x)$,
so $(\bar x,0,\bar x,\Sigma)$ is a KKT graph point.
Lifted nondegeneracy also fails, since $[B_1;0]$ belongs to both
$\parr\partial h(\bar x)$ and $N_{\mathcal C}(\bar x)$.
Take $w=e_1-e_2$ and $x_t=[(I-t^2ww^\top)^{1/2};\,te_1w^\top]\in\mathcal C$.
Zeroing entries $(1,2),(2,1)$ gives $z_t$ with $\Sigma\in\partial h(z_t)$
and $\norm{x_t-z_t}=O(t^2)$ for $t\downarrow0$. Any exponent $\alpha>1/2$ would give a correction of
$(x_t,0,z_t,\Sigma)$ of size $O(t^{2\alpha})=o(t)$ into $\Gamma\cap\mathcal E$.
The two entries must stay zero since their multipliers remain in $(-1,1)$.
The first two corrected columns would have inner product $-t^2+o(t^2)$,
contradicting orthogonality.
\end{proof}
\section{Sharpness of the Subtransversality Exponent}
\label{app:cone-reducibility-counterexample}
\begin{proof}[Proof of Proposition~\ref{prop:cone-reducibility-counterexample}]
A logarithmic singularity at the poles couples tangent and normal directions.
It preserves~\conceptref{eq:holder-st} for all $0<\alpha<1$ but keeps iterates away from the north pole.\par
\emph{Construction.}
For $x=(u,s,v)\in\R^3$, take $A=I$, $\zeta=(u,v)^\top$, $\varepsilon=1/100$, and
\[
 \mathcal C=\{(u,s,0):u^2+s^2=1\},\qquad f(x)=-s/8,\qquad
 h(x)=h_0(u,v)+j(s)+(-s-1/2)_+,
\]
where $j(s)=s^2/2$ for $|s|\le2$ and $j(s)=2|s|-2$ otherwise.
For $0<r=\norm{\zeta}\le2$, set
\[
 L(r)=\sqrt{1+\varepsilon\log(2/r)},\qquad
 H(r)=\begin{pmatrix}1&\sqrt{L(r)}/2\\ \sqrt{L(r)}/2&L(r)\end{pmatrix},
 \qquad h_0(\zeta)=\tfrac12\zeta^\top H(r)\zeta,
\]
with $h_0(0)=0$. We have $I/2\preceq H\preceq 3LI/2$ and
$r\norm{H'},r^2\norm{H''}\le\varepsilon$ by differentiating
$rL'=-\varepsilon/(2L)$ and $r(\sqrt L)'=-\varepsilon/(4L^{3/2})$.
Thus
\[
 \nabla h_0(\zeta)=(H+\gamma I)\zeta,\quad
 \gamma=\frac{\zeta^\top H'\zeta}{2r},\qquad
 \norm{\nabla^2 h_0-H}\le\tfrac52r\norm{H'}+\tfrac12r^2\norm{H''}\le3\varepsilon .
\]
Here $|\gamma|\le\varepsilon/2$ and $\gamma\to0$ as $r\downarrow0$.
Since $rL(r)$ increases from zero to $2$, $\nabla h_0$ extends continuously
by zero and has norm at most $3+\varepsilon$. Integration along segments
gives $0.47$-strong convexity on the disk. Taking the supremum of its
tangent planes extends $h_0$ to a convex $(3+\varepsilon)$-Lipschitz
function on $\R^2$, proving Assumption~\ref{ass:standing}.\par
\emph{Graph bounds.}
On $\mathcal C$, $f+h=1/2-s/8+(-s-1/2)_+$ has strictly negative slopes in $s$,
so the KKT points are precisely $\pm e_s$. On the circle,
$\parr\partial h(x)=\{0\}$ unless $s=-1/2$. There $u\ne0$, so
$\parr\partial h(x)=\R e_s$ intersects
$N_{\mathcal C}(x)=\operatorname{span}\{x,e_v\}$ trivially.
Thus~\eqref{eq:lifted-cnd} holds for every $x\in\mathcal C$. By
Lemma~\ref{lem:lifted-cnd}, this gives~\conceptref{eq:cnd} at $(x,h(x))$.
Near either pole, for $d=\norm{x-z}>0$,
\[
 \dist((x,n,z,\lambda),\Gamma\cap\mathcal E)
 \le\norm{x-z}+\norm{\nabla h(x)-\nabla h(z)}
 =O(dL(d))=O(d^\alpha)\qquad(0<\alpha<1),
\]
using the correction $(x,n,x,\nabla h(x))$. Indeed, if the smaller
$(u,v)$-radius is at most $2d$, both are at most $3d$ and the gradient
bound follows from monotonicity of $rL(r)$. Otherwise the segment stays
at radius at least $d$, so the Hessian bound applies.
Let $\bar x=e_s$, $z_t=\bar x+te_v$ and $p_t=(\bar x,-7e_s/8,z_t,\nabla h(z_t))\in\Gamma$.
Then $p_t\to p_0\in\Gamma_\star$. Since $h_0(u,0)=u^2/2$,
$\Gamma\cap\mathcal E$ lies in the hyperplane $\lambda_u=x_u$. The distance to this hyperplane gives
\[
 \dist(p_t,\Gamma\cap\mathcal E)\ge
 \frac{|\partial_u h(z_t)|}{\sqrt2}
 =\frac{t\sqrt{L(t)}}{2\sqrt2},\qquad \norm{\bar x-z_t}=t,
\]
which rules out~\conceptref{eq:eb} at $p_0$. Near either pole, $h$ is $C^1$,
so $G_h(z,\tau):=h(z)-\tau$ reduces $\epi h$ to $\R_-$.
At the north pole, a $C^{1,1}$ reduction of $\epi h$ would imply~\conceptref{eq:mr}
and hence~\conceptref{eq:eb} by Proposition~\ref{prop:cone-equivalence},
since $\mathcal C$ is smooth and~\conceptref{eq:cnd} holds there.\par
\emph{Exact updates.}
Take $\rho\ge4$, $x^0=z^0=e_u$, $\lambda^0=0$.
For $k\ge1$, write $w^k=x^k+\lambda^{k-1}/\rho=(U_k,S_k,V_k)$ and
$y_k=(U_k,V_k)^\top$. With $k$ omitted and $+$ denoting the next step,~\eqref{eq:algorithm} gives
\[
 z=\prox_{h/\rho}(w),\quad \lambda=\rho(w-z),\quad
 x^+=\Proj_{\mathcal C}(2z-w+e_s/(8\rho)),\quad w^+=x^++w-z .
\]
Normalizing $e_u+e_s/(8\rho)$ gives $w^1=x^1$.
If $0<S\le1+1/\rho$, then $z_s=\rho S/(\rho+1)\in(0,1]$.
The projection input has second coordinate
$B=(\rho-1)S/(\rho+1)+1/(8\rho)>0$. Thus the projection is unique and
$0<S^+=x_s^++S/(\rho+1)\le1+1/\rho$. Strong convexity of the $z$-subproblem then gives uniqueness at every step by induction.
Lipschitz continuity of $h$ bounds the multipliers and hence the iterates. In particular,
$\zeta=(z_u,z_v)^\top$ satisfies
$\norm{\zeta}\le\norm y\le1+(3+\varepsilon)/\rho<2$ by nonexpansiveness
of $\prox_{h_0/\rho}$ and the bound on the $(u,v)$-multipliers.\par
For $y\ne0$, $\zeta\ne0$ since $\nabla h_0(0)=0$. With $r=\norm{\zeta}$,
proximal optimality gives $\zeta=Py$, where
\[
 P=\left(I+(H(r)+\gamma I)/\rho\right)^{-1}
 =\begin{pmatrix}a&b\\ b&d\end{pmatrix},\qquad
 W=(2a-1)U+2bV,\qquad \beta=(W^2+B^2)^{-1/2}.
\]
The projection gives $x^+=(\beta W,\beta B,0)$, so the update for $y$ becomes
\begin{equation}\label{eq:fixed-three-map}
 y^+=Ty,\qquad
 T=\begin{pmatrix}1-a+\beta(2a-1)&(2\beta-1)b\\-b&1-d\end{pmatrix}.
\end{equation}
Since $0\prec P\preceq\rho I/(\rho+0.49)$ and
$a\ge\rho/(\rho+1+\varepsilon/2)>1/2$ by inversion,
\[
 \det T=\det(I-P)+\beta\bigl((2a-1)(1-d)+2b^2\bigr)
 \ge \bigl(0.49/(\rho+0.49)\bigr)^2 .
\]
For fixed $\rho$, the determinant estimate and $\beta\le8\rho$ give uniform bounds on $T$ and $T^{-1}$.
Since $y_1\ne0$, we have $y_k\ne0$ and
$\norm{y_{k+1}}\asymp_\rho\norm{y_k}$ for every $k$.\par
\emph{Excluding the north pole.}
Along any subsequence with $y_k\to0$, the two-sided bound gives
$y_{k+j}\to0$ for each fixed integer $j$. Thus $W_{k+j}\to0$ and
$x_s^{k+j}\to1$ since $B\ge1/(8\rho)$. Iterating the recursion for $S_k$
backwards $m$ steps leaves a remainder at most $(1+1/\rho)(\rho+1)^{-m}$.
First taking the subsequence limit and then letting $m\to\infty$ gives
$S_k\to1+1/\rho$ and $\beta_k\to\beta_*=\rho/(\rho-7/8)$.\par
Put $t=L(r)^{-1/2}$. Since $r\le\norm y\le(1+2L(r)/\rho)r$,
$\log(2/\norm y)\sim\log(2/r)$, so $t^+/t\to1$.
With $F=\rho+t^{-2}+\gamma$ and $a_*=\rho/(\rho+3/4)$, the inverse formula gives
\[
 a=\frac{\rho}{\rho+1+\gamma-1/(4t^2F)}\to a_*,
 \quad b=-\frac{a}{2tF}\sim-\frac{a_*t}{2},\quad
 d=\frac{\rho}{F}+\frac{a}{4t^2F^2}\sim(\rho+1)a_*t^2 .
\]
The diagonal entries of $T$ tend to $g=1+\rho/[8(\rho+3/4)(\rho-7/8)]>1$
and $1$. To cancel the leading $tV$ term in $X^+$, set $X=U-DtV$, where
$D=(2\beta_*-1)a_*/[2(g-1)]=4\rho+7/2$. Substituting $U=X+DtV$ in~\eqref{eq:fixed-three-map}
and using $a_*(D/2-\rho-1)=\rho$ gives
\[
 X^+=(g+o(1))X+o(t)V,\qquad
 V^+=(a_*/2+o(1))tX+\bigl(1+(\rho+o(1))t^2\bigr)V .
\]
For $E=X^2+V^2$, these expansions give
\begin{equation}\label{eq:fixed-three-growth}
 E^+-E=(X,tV)\left[\begin{pmatrix}g^2-1&a_*/2\\a_*/2&2\rho\end{pmatrix}
 +o(1)\right]\binom{X}{tV}>0
\end{equation}
eventually along this subsequence, since $2\rho(g^2-1)>4\rho(g-1)>1/2>a_*^2/4$.
Since $t\le1$, $E_k\asymp_\rho\norm{y_k}^2$. If $\inf_k E_k=0$, take
a subsequence with $E_k<\min_{1\le j<k}E_j$ and $E_k\to0$.
Then $y_k,y_{k-1}\to0$ by the two-sided bound, contradicting
$E_k>E_{k-1}$ from~\eqref{eq:fixed-three-growth} at $k-1$.\par
Finally, if $x^k-z^k\to0$ along a subsequence, then
$\lambda^k-\lambda^{k-1}\to0$. Strong convexity of $h$ on the region
$\norm{(z_u,z_v)}<2$, $0<z_s\le1$ gives $z^k-z^{k-1}\to0$ there.
Passing to a convergent subsequence in
$0\in\nabla f(x^k)+\lambda^{k-1}+\rho(x^k-z^{k-1})+N_{\mathcal C}(x^k)$
and $\lambda^k\in\partial h(z^k)$ gives a KKT point with $s\ge0$.
At this point $x=e_s$ and $\lambda=\nabla h(e_s)=e_s$, forcing $y_k\to0$.
This contradicts $\inf_k E_k>0$ and proves the claim.
\end{proof}
\section{Failure Without Local Initialization}
\label{app:initialization-two-cycle}
For the full-splitting ADMM with $A=I$, consider
\begin{equation}\label{eq:cycle-model-data}
\mathcal C=\mathbb S^1\subset\R^2,\qquad
f(x)=\tfrac12 x_1^2,\qquad
h(x)=|x_1|+|x_2|.
\end{equation}
Assumptions~\ref{ass:standing}
and~\ref{ass:eb} hold with $r_{\mathcal C}=1$ (Proposition~\ref{prop:dpcp} verifies~\conceptref{eq:eb}
independently of $f$). In the proof of Lemma~\ref{lem:multiplier-bounded},
$\delta_A<r_{\mathcal C}=1$ gives $\beta_A=\delta_A/2<1/2$. The initialization
below violates~\eqref{eq:copy-basin} since $\norm{\gamma^0}/\rho>4/5>1/2>\beta_A$.\par
\begin{proposition}[An exact non-KKT two-cycle]\label{prop:cycle}
The data~\eqref{eq:cycle-model-data} satisfy Assumptions~\ref{ass:standing}
and~\ref{ass:eb}. For every fixed $\rho>\sqrt{10}+5/4$, there exists a
parameter-dependent finite initialization for which the full splitting (with $e^{k+1}=0$ in~\eqref{eq:algorithm})
produces an exact non-KKT two-cycle with unique global subproblem solutions,
nonzero split residuals, and neither $y$-state in $\mathcal S$.
\end{proposition}
\begin{proof}
\emph{Step 1: Parameterization and algebraic identities.}
For $0<a<1/\sqrt{10}$, set
\[
b=\sqrt{1-a^2},\quad
\omega=1+\frac{1}{a},\quad
\rho=\frac{1}{4}\bigl(5\omega-3/b\bigr),\quad
p=\frac{3b}{5}+\frac{6}{5\rho},\quad
q=\frac{3b}{5}-\frac{4}{5\rho},
\]
and for each sign $s=\pm 1$ define the corresponding state
\[
y_s=(a,sb),\quad x_s=(a,-sp),\quad z_s=(a,-sq),\quad
\lambda_s=(1,-s),\quad \gamma_s=-\omega y_s.
\]
Since $a^2<1/10$, we have $b>3a$, $\omega b>3$, $\rho-\omega=(\omega-3/b)/4>0$,
$\rho b>3$, $q>b/3>0$, and $p-2/\rho=q>0$. Direct substitution gives
\begin{equation}\label{eq:cycle-identities}
\begin{gathered}
p-q=2/\rho,\qquad \rho(p+b)=2\omega b,\qquad \omega a=1+a,\\
2\rho p-\bigl[\rho(b-q)+1+\omega b\bigr]=(4\rho b+3-5\omega b)/5=0.
\end{gathered}
\end{equation}\par
\emph{Step 2: Exact two-cycle updates.}
Starting from the sign-$s$ state, the $x$-subproblem has Hessian
$\operatorname{diag}(1+2\rho,2\rho)$ and linear right-hand side
$\rho(z_s+y_s)-\lambda_s-\gamma_s=((1+2\rho)a,\,2\rho sp)$
by~\eqref{eq:cycle-identities}, so its unique minimizer is $x_{-s}$.
Coordinatewise soft thresholding at $1/\rho$ \citep[Section~4.4.3]{BoydEtAl2011}
maps $x_{-s}+\lambda_s/\rho=(a+1/\rho,\,s(p-1/\rho))$ to $(a,sq)=z_{-s}$ since
$a>0$ and $p>2/\rho$. Next, $x_{-s}+\gamma_s/\rho=(1-\omega/\rho)y_{-s}$ with
$1-\omega/\rho>0$, whose unique projection onto $\mathbb S^1$ is $y_{-s}$.
Finally,~\eqref{eq:cycle-identities} gives
$\lambda_s+\rho(x_{-s}-z_{-s})=\lambda_{-s}$ and
$\gamma_s+\rho(x_{-s}-y_{-s})=\gamma_{-s}$.\par
\emph{Step 3: Non-KKT property and penalty range.}
Both split residuals are nonzero ($p-q>0$ and $p+b>0$). Because $a,b>0$, $f+h$
is smooth near $y_s$ with directional derivative $a-b(a+1)<0$ along the unit
tangent $(-b,sa)$, so $y_s\notin\mathcal S$. Finally,
since $\rho'(a)=-5/(4a^2)-3a/(4b^3)<0$, $\rho(a)$ decreases
from $+\infty$ to $\sqrt{10}+5/4$ as $a$ increases from $0$ to $1/\sqrt{10}$.
Moreover, $\norm{\gamma_s}/\rho=4\omega/(5\omega-3/b)>4/5>\beta_A$.
\end{proof}
Hence no single penalty threshold guarantees convergence
of the full splitting from all finite initializations for this fixed
problem (leaving open whether each fixed initialization admits its own
threshold), whereas Theorem~\ref{thm:main-admm}\textup{(a)} guarantees
convergence of the partial splitting with stationary
$x$-updates from every finite initialization.\par
\end{document}